\documentclass[11pt,a4paper]{article}
\usepackage[T1]{fontenc}
\usepackage{iftex}
\ifPDFTeX
  \usepackage[utf8]{inputenc}
\fi
\usepackage{lmodern}
\usepackage[a4paper,margin=1in]{geometry}
\usepackage{amsmath,amssymb,amsthm}
\usepackage{mathtools}
\usepackage{authblk}
\usepackage[numbers,sort&compress]{natbib}
\usepackage{xcolor}
\usepackage{enumitem}
\usepackage{booktabs}
\usepackage{graphicx}
\usepackage{array,longtable}
\usepackage{microtype}
\usepackage[hidelinks]{hyperref}

\theoremstyle{plain}
\newtheorem{theorem}{Theorem}[section]
\newtheorem{lemma}[theorem]{Lemma}
\newtheorem{proposition}[theorem]{Proposition}

\theoremstyle{definition}
\newtheorem{definition}[theorem]{Definition}
\newtheorem{assumption}[theorem]{Assumption}

\theoremstyle{remark}
\newtheorem{remark}[theorem]{Remark}

\newcommand{\R}{\mathbb{R}}
\newcommand{\E}{\mathbb{E}}
\newcommand{\Prob}{\mathbb{P}}
\newcommand{\norm}[1]{\left\| #1 \right\|}
\newcommand{\diff}{\,\mathrm{d}}
\newcommand{\score}{\mathbf{s}}
\newcommand{\guide}{\mathbf{g}}

\newcommand{\Ccl}{\mathcal{C}^{\cch}_{\calM}}
\newcommand{\Ucl}{\mathcal{C}^{\uch}_{\calM}}
\newcommand{\epsapp}{\epsilon_{\mathrm{app}}}
\newcommand{\ehat}{\widehat{\varepsilon}}
\newcommand{\Lc}{\mathcal{L}_{\cch}}
\newcommand{\Lu}{\mathcal{L}_{\uch}}

\newcommand{\Tr}{\operatorname{Tr}}
\newcommand{\Cov}{\operatorname{Cov}}
\newcommand{\Dv}{\operatorname{Div}}

\newcommand{\cch}{\mathrm{c}}
\newcommand{\uch}{\mathrm{u}}
\newcommand{\calM}{\mathcal{M}}
\newcommand{\bbP}{\mathbb{P}}
\newcommand{\bbQ}{\mathbb{Q}}

\def\kl{\mathrm{KL}}
\mathtoolsset{showonlyrefs}

\title{Classifier-Free Guidance by Direct Conditional Denoising Regression and Its Guidance Scale}

\author[1]{Yi Xu\thanks{Corresponding author.}}
\author[1]{Mingzhe Huang}
\author[2]{Liqun Su}
\author[2]{Zhanhua Liu}
\author[2]{Wenjie Wang}
\author[3]{Juntao You}
\author[1]{Junwei Liu}

\affil[1]{School of Mathematics and Statistics, Wuhan University, Wuhan, China.\protect\\
\texttt{yixu.math@whu.edu.cn} (Y.~Xu),
\texttt{2025202010028@whu.edu.cn} (M.~Huang),\quad
\texttt{liujunweimath@whu.edu.cn} (J.~Liu).}
\affil[2]{Theory Lab, Central Research Institute, 2012 Labs, Huawei Technologies Co., Ltd., Hong Kong, China.\protect\\
\texttt{su.liqun@huawei.com} (L.~Su),\quad
\texttt{ken.lau314@huawei.com} (C.~Lau),\quad
\texttt{wang.wenjie@huawei.com} (W.~Wang).}
\affil[3]{School of Artificial Intelligence, Hubei Center for Applied Math, Wuhan University, Wuhan, China.\protect\\
\texttt{youjuntao@whu.edu.cn} (J.~You).}
\date{}
\hypersetup{
  pdftitle={Classifier-Free Guidance by Direct Conditional Denoising Regression and Its Guidance Scale},
  pdfauthor={Yi Xu, Mingzhe Huang, Liqun Su, Zhanhua Liu, Wenjie Wang, Juntao You, Junwei Liu}
}

\begin{document}
\maketitle

\begin{abstract}
Classifier-free guidance (CFG) is used to strengthen conditional alignment in diffusion models, while its guidance scale also affects the generated distribution and sample diversity. This paper studies CFG with continuous conditioning, using ordinary conditional sampling as a reference. Based on conditional and marginal denoising regression, we establish nonasymptotic total-variation bounds that separate estimation and sampling errors from the effect of guidance. At the conditional scale, the learned sampler converges to the conditional data distribution; over a bounded scale interval, it approximates the corresponding population CFG distributions. We also derive an exact covariance formula for the response of feature spread to the guidance scale. The same conditional-information quantity bounds both the deviation from conditional sampling and the change in feature spread. The learned sampler approximates the feature-spread change at the statistical rate. Experiments on marker-template generation and text-to-image synthesis examine reconstruction, prompt alignment, and diversity.
\end{abstract}

\section{Introduction}
\label{sec:intro}

Conditional generation aims to learn the distribution of data given a prescribed condition, such as a class label, a text prompt, or an image template. Diffusion models provide an effective approach to generative modeling \cite{sohldickstein2015deep,ho2020denoising,song2021scorebased} and have been widely used for conditional image synthesis \cite{nichol2022glide,rombach2022highresolution}. To strengthen the influence of the condition during sampling, classifier guidance uses an auxiliary classifier \cite{dhariwal2021diffusion}, whereas classifier-free guidance (CFG) combines conditional and unconditional predictions \cite{ho2022classifier}. The guidance scale controls the relative contribution of these predictions. Under our convention, $s=1$ corresponds to ordinary conditional sampling, while $s>1$ strengthens guidance.

Stronger guidance often improves agreement with the condition while reducing the diversity of generated samples \cite{ho2022classifier,nichol2022glide}. For example, generated images may better match a text prompt while exhibiting less variation in composition and appearance. Changing the guidance scale modifies the sampling dynamics even when the conditional and unconditional scores are known exactly \cite{bradley2024classifier}. In a learned sampler, the generated distribution also depends on score-estimation and numerical sampling errors. An analysis of its distributional accuracy must therefore distinguish these errors from the effect of guidance itself.

Nonasymptotic analyses of diffusion sampling quantify how score-estimation and discretization errors affect the generated distribution \cite{lee2022convergence,chen2023sampling,li2024nonasymptotic,benton2024nearly}. From a statistical perspective, nearly minimax-optimal rates for distribution estimation with diffusion models are established in \cite{oko2023diffusion}, while sharp statistical guarantees for conditional diffusion models are obtained in \cite{fu2024unveil}. In CFG, both the conditional and unconditional estimation errors enter the sampling error.

The distribution induced by the guided dynamics is a separate object of study. CFG has been interpreted as a predictor--corrector procedure, with its relation to power-tilted conditional densities analyzed in \cite{bradley2024classifier}. The discrepancy between standard CFG and sampling from a tilted target distribution is further studied in \cite{moufad2025conditional}, where a Gibbs-like alternative is developed. Related approaches to conditional sampling and inference-time alignment use Doob's $h$-transform \cite{denker2024deft,chang2026doobs}.

The effects of guidance have also been studied through properties of generated samples. For Gaussian mixture models, changes in classification confidence and differential entropy are characterized in \cite{wu2024theoretical}. Concentration near support boundaries is examined in \cite{chidambaram2024what}, while the dependence of overshoot and variance shrinkage on dimension is analyzed in \cite{pavasovic2025cfg}. Feature enhancement and suppression are studied in a simplified linear diffusion model \cite{li2025mechanisms}, and the evolution of mode diversity and within-mode variability is analyzed for multimodal conditionals \cite{jin2026stagewise}. For general distributions with discrete conditioning, improvement in a classifier-based sample-quality criterion is established in \cite{li2025guidance}.

Guidance-scale selection has been studied through weight schedules \cite{wang2024analysis}, guidance restricted to selected noise levels \cite{kynkaanniemi2024applying}, and learned weights that reduce distributional mismatch \cite{galashov2026learn}. Bounds on conditional--unconditional score discrepancies have also been used to design time-dependent guidance \cite{gao2026c2fg}.

In this paper, we study CFG with continuous conditioning by separating the accuracy of its implementation from the effect of guidance. The learned sampler is compared with the population CFG law at the same scale, while the departure induced by guidance is measured relative to ordinary conditional sampling at $s=1$. We further study how the population CFG family changes the spread of generated features. An integrated conditional--marginal score discrepancy, which admits an information-theoretic interpretation, controls both the distributional departure and the change in feature spread. The distributional guarantee for the learned sampler then transfers the feature-spread changes to its output.

\paragraph{Main contributions.}
\begin{enumerate}[label=\textbf{(\arabic*)}, leftmargin=*, itemsep=0.3em]
  \item We establish nonasymptotic total-variation bounds for learned CFG with continuous conditioning. At $s=1$, the sampler converges to the conditional data distribution at the minimax-optimal rate up to logarithmic factors. For $s>1$, an additional term bounds the distributional effect of guidance (Theorem~\ref{thm:tv}).
  \item The expected total-variation error between the learned sampler and the population CFG distribution admits a common bound for all guidance scales in a fixed bounded interval. The scale affects the constants but not the statistical convergence-rate exponent (Theorem~\ref{thm:dial}).
  \item For any bounded feature map, we characterize the response of feature spread to the guidance scale through an exact covariance identity. The magnitude of the resulting change is bounded by the same conditional-information quantity that controls the distributional departure from ordinary conditional generation. The learned sampler approximates these feature-spread changes at the statistical rate (Theorem~\ref{thm:responses} and Proposition~\ref{prop:learned-response}).
\end{enumerate}

Numerical experiments on marker-template generation and text-to-image synthesis examine these effects. In the marker-template task, ordinary conditional sampling gives the lowest FID, LPIPS, and MSE among the tested guidance scales. In text-to-image synthesis, increasing the guidance scale improves average prompt alignment while reducing measured feature variation over the tested range.

\paragraph{Organization.}
Section~\ref{sec:method} introduces the conditional generation model, denoising estimators, and CFG sampler. Sections~\ref{sec:conv} and~\ref{sec:tradeoff} present the distributional guarantees and feature-spread analysis, respectively. Numerical experiments are given in Section~\ref{sec:exp}, followed by the conclusion in Section~\ref{sec:conclusion}. Proofs are deferred to the appendices.

\section{Conditional Denoising Regression and CFG Sampling}
\label{sec:method}

\subsection{Response diffusion and the guidance field}
\label{sec:method:background}

Let $X\in[-1,1]^{d_x}$ be a covariate with distribution $P_X$ and let $Y_0\in[-1,1]^{d_y}$ have conditional density $p_0(\cdot\mid x)$, as specified in Assumption~\ref{asm:density}. The aim of conditional generation is to sample from $p_0(\cdot\mid x)$ at a prescribed $x$. We diffuse the response $Y_0$. Conditionally on $X = x$, the Ornstein--Uhlenbeck (OU)
forward process
\begin{equation}
\label{eq:ou-forward}
  \diff Y_t \;=\; -\,Y_t\,\diff t \;+\; \sqrt{2}\,\diff W_t,
  \qquad t \in [0, T],
\end{equation}
is started at $Y_0 \sim p_0(\cdot\mid x)$, with the Brownian motion independent of
$(X, Y_0)$; its time-$t$ value is the Gaussian smoothing
$Y_t = \alpha_t Y_0 + \sigma_t Z$, $Z \sim \gamma_{d_y} := \mathcal{N}(0, I_{d_y})$,
$Z \perp (X, Y_0)$, with the closed-form signal and noise scales
\begin{equation}
\label{eq:ou-scales}
  \alpha_t \;=\; e^{-t},
  \qquad
  \sigma_t^2 \;=\; 1 - e^{-2t} \;=\; 1 - \alpha_t^2 .
\end{equation}
We write $p_t(\cdot\mid x)$ for the conditional time-$t$
marginal and $p_t(\cdot) = \E_{X}\,p_t(\cdot\mid X)$ for the unconditional one; both are
strictly positive and smooth for every $t > 0$
(Lemma~\ref{pf:lem:scorederiv}, Appendix~\ref{app:sketch:thm2}). Sampling integrates the
reverse SDE, whose drift is built from the score $\nabla_y \log p_t$~\cite{anderson1982reverse,song2021scorebased}. We work in the
noise-prediction ($\varepsilon$) parameterization, related to the score by Tweedie's
identity~\cite{efron2011tweedie}
\begin{equation}
\label{eq:score-eps}
  \nabla_y \log p_t(y) =-\frac{1}{\sigma_t}\,\varepsilon^{\star}(y,t),\qquad \varepsilon^{\star}(y,t):=\E[\,Z \mid Y_t = y\,].
\end{equation}
The conditional counterpart is $\nabla_y \log p_t(y\mid x) = -\sigma_t^{-1}\varepsilon^{\star}(y,t\mid x)$, where $\varepsilon^{\star}(y,t\mid x) = \E[Z \mid Y_t = y,\, X = x]$. The two noise predictors are conditional expectations and can be estimated by denoising regression~\cite{vincent2011connection}.

The guidance field is the difference between the conditional and marginal scores:
\begin{equation}
\label{eq:g-def}
  \guide_t(y,x) \;\coloneqq\; \nabla_y \log p_t(y\mid x) - \nabla_y \log p_t(y) \;=\; \frac{1}{\sigma_t}\Bigl(\varepsilon^{\star}(y,t) - \varepsilon^{\star}(y,t\mid x)\Bigr).
\end{equation}

\subsection{Denoising regression and classifier-free guidance}
\label{sec:method:cfg}

Classifier-free guidance \cite{ho2022classifier} combines conditional and unconditional denoising predictions. We consider two separately fitted estimators $\ehat(y,t\mid x)$ and $\ehat(y,t)$, while standard implementations use a shared network with condition dropout. At inference, the predictions are combined with a scale $s\ge0$:
\begin{equation}
\label{eq:cfg-drift}
  \ehat_{\mathrm{CFG},s}(y,t\mid x) \coloneqq \ehat(y,t) + s\bigl(\ehat(y,t\mid x) - \ehat(y,t)\bigr) = (1-s)\,\ehat(y,t) + s\,\ehat(y,t\mid x),
\end{equation}
driving the reverse SDE with
$\hat\score_{\mathrm{CFG},s} = -\sigma_t^{-1}\ehat_{\mathrm{CFG},s}$. The cases $s=0$ and $s=1$ give the unconditional and conditional estimates, respectively, while $s>1$ extrapolates beyond the conditional estimate. By \eqref{eq:g-def}, the population counterpart is
\begin{equation}
\label{eq:cfg-star}
  \score^{\star}_{\mathrm{CFG},s}(y,t\mid x)
  \;=\; \nabla_y\log p_t(y\mid x) + (s-1)\,\guide_t(y,x).
\end{equation}

The predictors are estimated by weighted denoising regression on a time interval $[T_0,T]$ with $0<T_0<T$. Write $P_X\otimes p_0(\cdot\mid\cdot)$ for the joint measure $P_X(\diff x)p_0(y\mid x)\diff y$. Given the i.i.d.\ pairs $\mathcal D = \{(X_i, Y_i)\}_{i=1}^n \sim P_X \otimes
p_0(\cdot\mid\cdot)$ and a shared Monte Carlo panel $\{(t_j, Z_j)\}_{j=1}^{m}$ with
$t_j \sim \mathcal U[T_0, T]$ and $Z_j \sim \gamma_{d_y}$, all independent, define the estimators over the classes $\Ccl$ and $\Ucl$ of Assumption~\ref{asm:class}, with inputs $(y,t,x)$ and $(y,t)$, respectively, by
\begin{subequations}
\label{eq:dsm}
\begin{align}
  \ehat(\cdot,\cdot\mid\cdot)
  \;&\in\; \arg\min_{\varepsilon \in \Ccl}\;
    \frac{1}{n}\sum_{i=1}^{n}\;\frac{1}{m}\sum_{j=1}^{m}
    \sigma_{t_j}^{-2}
    \times\bigl\|\varepsilon\bigl(\alpha_{t_j} Y_i + \sigma_{t_j} Z_j,\;
     t_j \bigm|\; X_i\bigr) - Z_j\bigr\|^{2},
  \label{eq:dsm-c}
  \\
  \ehat(\cdot,\cdot)
  \;&\in\; \arg\min_{\varepsilon \in \Ucl}\;
    \frac{1}{n}\sum_{i=1}^{n}\;\frac{1}{m}\sum_{j=1}^{m}
    \sigma_{t_j}^{-2}
    \times\bigl\|\varepsilon\bigl(\alpha_{t_j} Y_i + \sigma_{t_j} Z_j,\;
     t_j\bigr) - Z_j\bigr\|^{2}.
  \label{eq:dsm-u}
\end{align}
\end{subequations}
Both fits use all $n$ responses and the same $(t_j,Z_j)$ panel. The weight $\sigma_t^{-2}$ makes their population excess risks equal to the time-averaged score errors in \eqref{eq:eps-err-def} (Lemma~\ref{pf:lem:pythag}). The population minimisers over measurable functions are
\begin{subequations}
\label{eq:star-def}
\begin{align}
  \varepsilon^{\star}(y,t\mid x) \;&:=\; \E[Z \mid Y_t = y,\, X = x],
  \label{eq:star-def-c}
  \\
  \varepsilon^{\star}(y,t) \;&:=\; \E[Z \mid Y_t = y] .
  \label{eq:star-def-u}
\end{align}
\end{subequations}
For the estimation errors of the two predictors, write
\begin{equation}
\label{eq:delta-def}
  \delta(y,t\mid x) \coloneqq \ehat(y,t\mid x) - \varepsilon^{\star}(y,t\mid x),\qquad \delta(y,t) \coloneqq \ehat(y,t) - \varepsilon^{\star}(y,t),
\end{equation}
so the CFG estimation error satisfies
\begin{equation}
\label{eq:cfg-eps-error}
  \bigl[\ehat_{\mathrm{CFG},s} - \varepsilon^{\star}_{\mathrm{CFG},s}\bigr](y,t\mid x)
  = (1-s)\,\delta(y,t) + s\,\delta(y,t\mid x),
\end{equation}
which yields the scale-dependent estimation term in \eqref{eq:master-budget}.

\subsection{Population and learned samplers}
\label{sec:method:sampling}

\paragraph{Population sampler.}
Fix a covariate value $x$. In generation time $\tau=T-t$, the population CFG process at scale $s$ starts from $p_T(\cdot\mid x)$ and satisfies
\begin{equation}
\label{eq:guided-sde-body}
  \diff Y_\tau \;=\; \Bigl[Y_\tau + 2\,\score^{\star}_{\mathrm{CFG},s}\bigl(Y_\tau, T{-}\tau\bigm| x\bigr)\Bigr] \diff\tau + \sqrt{2}\,\diff B_\tau ,
\end{equation}
where the score component is
$\score^{\star}_{\mathrm{CFG},s} = -\sigma_t^{-1}\varepsilon^{\star}_{\mathrm{CFG},s}
= \nabla_y\log p_t(\cdot\mid x) + (s-1)\,\guide_t(\cdot,x)
= (1-s)\nabla_y\log p_t + s\,\nabla_y\log p_t(\cdot\mid x)$, by \eqref{eq:g-def}. At $s=1$, this is the conditional reverse SDE, and $\operatorname{law}(Y_{T-t})=p_t(\cdot\mid x)$ for every $t\in[T_0,T]$ by time reversal. Denote the path law of the scale-$s$ process on $[0,T-T_0]$ by $\bbP^{s,x}$ and write $\bbP^x:=\bbP^{1,x}$. Let $P^{s,x}_{T\to T_0}$ be the transition kernel of \eqref{eq:guided-sde-body} from time $T$
to time $T_0$ and
\begin{equation}
\label{eq:qbar-def}
  \bar q_{s,x} \;:=\; p_T(\cdot\mid x)\, P^{s,x}_{T\to T_0},
\end{equation}
the early-stopped population guided law, with $\bar q_{1,x}=p_{T_0}(\cdot\mid x)$.

\paragraph{Learned sampler.}
The learned sampler starts from $\gamma_{d_y}$ and uses the exponential integrator in the form of~\cite[Eq.~(4)]{benton2024nearly} with score $\hat\score_{\mathrm{CFG},s}=-\sigma_t^{-1}\ehat_{\mathrm{CFG},s}(\cdot,\cdot\mid x)$. Let $h=(T-T_0)/K$, $\tau_k=kh$, and $t_k=T-kh$. On each interval $[\tau_k,\tau_{k+1})$, the linear drift is integrated exactly and the network score is evaluated at the state and time $(\widehat Y_{\tau_k},t_k)$. The output law is $\hat q_{s,n,K}(\cdot\mid x):=\operatorname{law}(\widehat Y_{T-T_0})$. The step-size conditions are given in Section~\ref{sec:conv}.

We next compare the learned sampler with the conditional data law and with the population CFG law at the same guidance scale.

\section{Distributional Guarantees}
\label{sec:conv}

We first establish an error bound for the two denoising regressions and then derive total-variation guarantees for the sampler. The sampling analysis accounts for score estimation, time discretisation, initialisation, early stopping, and the guidance scale.

\subsection{Assumptions}
\label{sec:conv:assumptions}

Fix $d_x,d_y\in\mathbb N$, $0<T_0\le1\le T$, $T_0<T$, and a scale interval $\mathcal S=[1,s_{\max}]$ with $s_{\max}\ge1$. Write $L_s:=|1-s|+|s|$, $L_{\max}:=2s_{\max}-1$, and
\begin{equation*}
  D \;:=\; d_x + d_y,
  \qquad
  \rho \;:=\; C_u/C_l \;\ge\; 1 .
\end{equation*}
Fix an approximation index $\alpha\ge1$, which is also the H\"older smoothness order in Assumption~\ref{asm:holder}. This regularity is used in the early-stopping estimate of Lemma~\ref{lem:early-stop}.

\begin{assumption}
\label{asm:density}
The covariate $X$ takes values in $[-1,1]^{d_x}$ with an arbitrary Borel law $P_X$. For
every $x \in [-1,1]^{d_x}$, the conditional law of the response $Y_0$ given $X = x$ has a
density $p_0(\cdot \mid x)$ such that $(y,x)\mapsto p_0(y\mid x)$ is jointly Borel
measurable. The density is supported on $[-1,1]^{d_y}$ and bounded there above and below,
uniformly in $x$:
\begin{equation}
\label{eq:density-bounds}
  0 \;<\; C_l \;\le\; p_0(y \mid x) \;\le\; C_u \;<\; \infty,\qquad y \in [-1,1]^{d_y},\qquad x \in [-1,1]^{d_x} .
\end{equation}
\end{assumption}

Assumption~\ref{asm:density} implies $\norm{Y_0}_\infty\le1$, $\E\norm{Y_0}^2\le d_y$, and $C_l\le p_0\le C_u$ on the response box.

The two channels satisfy a uniform density-ratio bound.

\begin{lemma}
\label{lem:ratio}
Let Assumption~\ref{asm:density} hold and set $\rho := C_u/C_l \ge 1$. Then for every
$t \in [0, T]$, every $x \in [-1,1]^{d_x}$ and every $y \in \R^{d_y}$,
\begin{equation*}
  \rho^{-1}\, p_t(y)
  \;\le\; p_t(y \mid x)
  \;\le\; \rho\; p_t(y) .
\end{equation*}
\end{lemma}

\begin{proof}
For $t > 0$, write $\phi_{\sigma_t}$ for the $\mathcal N(0,\sigma_t^2 I_{d_y})$ density
and $\iota_t(y) := \int_{[-1,1]^{d_y}} \phi_{\sigma_t}(y - \alpha_t u)\,\diff u > 0$. By
Gaussian smoothing and $C_l \le p_0(\cdot\mid x') \le C_u$ on the box,
\begin{equation*}
  p_t(y\mid x') \;=\; \int_{[-1,1]^{d_y}} \phi_{\sigma_t}(y - \alpha_t u)\, p_0(u\mid x')\,\diff u \;\in\; \bigl[\,C_l\,\iota_t(y),\; C_u\,\iota_t(y)\,\bigr] \qquad\text{for every } x' ,
\end{equation*}
hence also $p_t(y) = \E_{X}\,p_t(y\mid X) \in [C_l\,\iota_t(y),\, C_u\,\iota_t(y)]$.
Taking ratios yields the bounds for $t>0$. At $t=0$ they follow from Assumption~\ref{asm:density} on the common support and hold trivially outside it.
\end{proof}

\begin{assumption}
\label{asm:holder}
For the approximation index $\alpha\ge1$ fixed above, the map
$(y, x) \mapsto p_0(y \mid x)$ belongs to
$\mathcal H^{\alpha}([-1,1]^{d_y}\times[-1,1]^{d_x}, R_H)$ for some radius
$R_H > 0$.
\end{assumption}

Here, for a compact $K\subset\R^p$ and $R>0$, writing
$k:=\lceil\alpha\rceil-1$ and $\gamma:=\alpha-k\in(0,1]$, the H\"older ball is
\begin{align}
\mathcal H^{\alpha}(K,R)&:=\Bigl\{f:K\to\R:\;
 \max_{|\kappa|\le k}\,
   \norm{\partial^{\kappa}f}_{L^\infty(K)}\le R,\notag\\
 &\quad \max_{|\kappa|=k}\,\sup_{u\ne u'}
   \bigl|\partial^{\kappa}f(u)-\partial^{\kappa}f(u')\bigr|
   \big/\norm{u-u'}^{\gamma}\le R\Bigr\},
\label{eq:holder-ball}
\end{align}
with one-sided derivatives at the boundary.

Joint H\"older regularity of conditional densities is also used in \cite[Asm.~3.1]{fu2024unveil}; here it is imposed on the compact response--covariate box. The two score-approximation bounds are imposed separately in Assumption~\ref{asm:class}.

\paragraph{Error functionals.}
For any measurable candidate predictors $\varepsilon(\cdot,\cdot\mid\cdot)$ on
$(y,t,x)$ and $\varepsilon(\cdot,\cdot)$ on $(y,t)$ --- in particular the trained networks
\eqref{eq:dsm} --- define the time-integrated score-matching errors
\begin{subequations}
\label{eq:eps-err-def}
\begin{align}
\mathcal{E}_{\cch}^2(\varepsilon) &\;:=\; \int_{T_0}^{T} \E_{(X,\,Y_t)}\Bigl\|\frac{\varepsilon(Y_t,t\mid X)}{\sigma_t} + \nabla_y\log p_t(Y_t\mid X)\Bigr\|^2\,\diff t ,
  \label{eq:eps-err-def-c}
  \\
\mathcal{E}_{\uch}^2(\varepsilon) &\;:=\; \int_{T_0}^{T} \E_{Y_t \sim p_t}\Bigl\|\frac{\varepsilon(Y_t,t)}{\sigma_t} + \nabla_y\log p_t(Y_t)\Bigr\|^2\,\diff t ,
  \label{eq:eps-err-def-u}
\end{align}
\end{subequations}
where in \eqref{eq:eps-err-def-c} the pair $(X, Y_t) \sim P_X \otimes p_t(\cdot\mid\cdot)$
--- i.e.\ $X \sim P_X$ and $Y_t \sim p_t(\cdot\mid X)$ --- and in
\eqref{eq:eps-err-def-u} $Y_t$ follows the unconditional marginal $p_t$. By Tweedie's
identity \eqref{eq:score-eps} these are exactly the $\sigma_t^{-2}$-weighted $L^2$
distances to the true predictors,
\begin{equation}
\label{eq:eps-err-eps}
  \mathcal{E}_{\cch}^2(\varepsilon) = \int_{T_0}^{T}\!\sigma_t^{-2}\, \E_{(X,Y_t)}\bigl\|\varepsilon - \varepsilon^{\star}\bigr\|^2 (Y_t,t\mid X)\,\diff t , \qquad \mathcal{E}_{\uch}^2(\varepsilon) = \int_{T_0}^{T}\!\sigma_t^{-2}\, \E_{p_t}\bigl\|\varepsilon - \varepsilon^{\star}\bigr\|^2 (Y_t,t)\,\diff t ,
\end{equation}
and we abbreviate $\mathcal{E}_{\cch}^2 := \mathcal{E}_{\cch}^2(\ehat)$ and
$\mathcal{E}_{\uch}^2 := \mathcal{E}_{\uch}^2(\ehat)$ for the trained networks. The weight $\sigma_t^{-2}$ comes from \eqref{eq:score-eps}.

\begin{assumption}
\label{asm:class}
Fix a resolution $\calM \ge e$. \textup{(a) \textbf{Classes.}} The hypothesis class of the
conditional fit \eqref{eq:dsm-c} is the clipped sparse-ReLU class on the joint input
$(y, t, x)$,
\begin{align}
 &\Ccl := \Bigl\{ \varepsilon \in \mathrm{NN}(L, M, J, \varkappa) : L = \lceil C_1\log^4\calM\rceil,\quad M = \lceil C_2\,\calM^{D}\log^7\calM\rceil,\notag\\
 &J = \lceil C_3\,\calM^{D}\log^9\calM\rceil,\quad \varkappa = \exp\bigl(C_4\log^4\calM\bigr),\notag\\
 &\sup_{y\in\R^{d_y},\,t\in[T_0,T],\,x\in[-1,1]^{d_x}} \norm{\varepsilon(y,t\mid x)} \le K_n,\qquad \varepsilon(y,t\mid x) = \varepsilon\bigl(\Pi_{C_0\sqrt{\log\calM}}(y),\, t \bigm|\, x\bigr) \Bigr\},
\label{eq:classNN}
\end{align}
and the class of the unconditional fit \eqref{eq:dsm-u} is
\begin{align}
 &\Ucl := \Bigl\{ \varepsilon \in \mathrm{NN}(L, M^{\uch}, J^{\uch}, \varkappa) : M^{\uch} = \lceil C_2\,\calM^{d_y}\log^7\calM\rceil,\quad J^{\uch} = \lceil C_3\,\calM^{d_y}\log^9\calM\rceil,\notag\\
 &\sup_{y\in\R^{d_y},\,t\in[T_0,T]} \norm{\varepsilon(y,t)} \le K_n,\qquad \varepsilon(y,t) = \varepsilon\bigl(\Pi_{C_0\sqrt{\log\calM}}(y),\, t\bigr) \Bigr\}.
\label{eq:classNN-u}
\end{align}
The class $\Ucl$ has input $(y,t)$ and the same depth, weight bound, and clipping as $\Ccl$, with $d_y$ replacing $D$ in the width and sparsity. Both classes have the output bound
$K_n := C_5\sqrt{\log\calM}$, where
$C_5 := c_5\rho\sqrt{D+2\alpha+2}$ for a fixed numerical constant $c_5\ge4$;
$\mathrm{NN}(L,M,J,\varkappa)$ denotes ReLU
networks of depth $L$, width $M$, sparsity $J$ and weight magnitude $\varkappa$, and
$\Pi_r$ denotes the coordinatewise clip of the response argument to
$[-r,r]^{d_y}$.
\textup{(b) \textbf{Approximation.}} Assume there exist deterministic
$\bar\varepsilon_{\cch} \in \Ccl$ and
$\bar\varepsilon_{\uch} \in \Ucl$ which, in the time-averaged metric
\eqref{eq:eps-err-def}, approximate their respective targets \eqref{eq:star-def}
within a common budget:
\begin{subequations}
\label{eq:approx}
\begin{align}
\frac{1}{T - T_0}\int_{T_0}^{T}\!\sigma_t^{-2}\, \E_{(X,\,Y_t)}\bigl\|\bar\varepsilon_{\cch}(Y_t,t\mid X) - \varepsilon^{\star}(Y_t,t\mid X)\bigr\|^2\,\diff t &\;\le\; \epsapp^2 ,
  \label{eq:approx-c}
  \\
\frac{1}{T - T_0}\int_{T_0}^{T}\!\sigma_t^{-2}\, \E_{Y_t \sim p_t}\bigl\|\bar\varepsilon_{\uch}(Y_t,t) - \varepsilon^{\star}(Y_t,t)\bigr\|^2\,\diff t &\;\le\; \epsapp^2 ,
  \label{eq:approx-u}
\end{align}
\end{subequations}
with the shared approximation budget
\begin{equation}
\label{eq:approx-budget}
  \epsapp^2 \;:=\; C_{\mathrm{app}}\,\calM^{-2\alpha}\,(\log\calM)\; \bar w,
  \qquad
  \bar w := \frac{w(T_0,T)}{T-T_0},
\end{equation}
where $w(T_0,T) := \int_{T_0}^{T}\sigma_t^{-2}\diff t$ is the window mass and $\bar w$
its time average. Equivalently,
$\mathcal E^2_{\cch}(\bar\varepsilon_{\cch}) \vee
\mathcal E^2_{\uch}(\bar\varepsilon_{\uch}) \le (T-T_0)\,\epsapp^2 =
C_{\mathrm{app}}\calM^{-2\alpha}(\log\calM)\, w(T_0,T)$.
\end{assumption}

\begin{remark}
\label{rem:class-example}
The statistical analysis assumes both approximation inequalities \eqref{eq:approx}; the density and H\"older conditions specify the data class. Lemma~\ref{pf:lem:cover} bounds the covering numbers using \cite[Lem.~5.3]{CJLZ2022nonparametric}, and Lemma~\ref{pf:lem:env} gives the target envelopes. The architecture and approximation budget are motivated by \cite{oko2023diffusion,fu2024unveil}, whose approximation constructions use additional regularity. The conditions in \eqref{eq:approx} apply to the conditional and marginal predictors, respectively.
\end{remark}

\paragraph{OU scale identities.}
For \eqref{eq:ou-scales}, Lemma~\ref{pf:lem:sigma} gives $\sigma_t^2\ge\tfrac23\min\{t,1\}$ and
$w(T_0,T)=\tfrac12\log((e^{2T}-1)/(e^{2T_0}-1))\le\tfrac32(\log(1/T_0)+T)$.

\paragraph{Sampling step size.}
The sampler of Section~\ref{sec:method:sampling} uses a step size satisfying
\begin{equation}
\label{eq:stepsize}
  h \;\le\; \min\Bigl\{\tfrac14,\
  \frac{\sigma_{T_0}^{4}}{24L_{\max}\, d_y},\ h_n\Bigr\}.
\end{equation}
Here $h_n>0$ is a deterministic threshold for approximating the training- and covariate-averaged score errors by their Riemann sums, with error at most $\varepsilon_n^{\mathrm{grid}}:=n^{-2\alpha/(D+2\alpha)}(\log n)^{19}$. Its definition is given in Appendix~\ref{app:sketch:thm2}.

\subsection{Estimation rate of the noise predictors}
\label{sec:conv:thm1}

Let $\mathcal S_n,\mathcal S_n^{\uch}$ denote the statistical-error bounds for the conditional and marginal regressions, and let $\mathcal S_m^{\mathrm{mc}},\mathcal S_m^{\mathrm{mc},\uch}$ denote the corresponding Monte Carlo bounds. Their expressions are given in Appendix~\ref{app:sketch:thm1}.

\begin{lemma}
\label{thm:h-rate}
Let Assumptions~\ref{asm:density} and~\ref{asm:class} hold and $0 < T_0 \le 1 \le T$. The estimators in \eqref{eq:dsm} satisfy the following oracle inequalities, with expectation over the training randomness $(\mathcal D,\mathcal T,\mathcal Z)$:
\begin{subequations}
\label{eq:oracle-rate}
\begin{align}
  \frac{\E\,\mathcal{E}_{\cch}^2}{T-T_0}
  &\;\le\; 2\,\epsapp^2 \;+\; \mathcal S_n \;+\; 2\,\mathcal S^{\mathrm{mc}}_{m} ,
  \label{eq:oracle-rate-c}
  \\
  \frac{\E\,\mathcal{E}_{\uch}^2}{T-T_0}
  &\;\le\; 2\,\epsapp^2 \;+\; \mathcal S^{\uch}_n
   \;+\; 2\,\mathcal S^{\mathrm{mc},\uch}_{m} .
  \label{eq:oracle-rate-u}
\end{align}
\end{subequations}
In particular, for every fixed $c_T\ge1$ there is a finite deterministic threshold
$n_{\mathrm{stat}}$, depending only on $D,\alpha,\rho,c_T$ and the fixed class and
approximation constants, such that for every $n\ge n_{\mathrm{stat}}$, with the tuning
$\calM = \lceil n^{1/(D+2\alpha)}\rceil$, $T_0 \in [\calM^{-2\alpha}, 1]$,
$T \le c_T\log n$ and panel size $m \ge n^{(D+8\alpha)/(D+2\alpha)}$,
\begin{equation}
\label{eq:tuned-rate}
  \E\,\mathcal{E}_{\uch}^2 \,+\, \E\,\mathcal{E}_{\cch}^2
  \;\le\; C\, D\; n^{-\frac{2\alpha}{D+2\alpha}}\,(\log n)^{19} ,
\end{equation}
where $C$ depends only on $\alpha, \rho, c_T$ and the dimension-free class constants. The proof is given in Appendix~\ref{app:sketch:thm1}.
\end{lemma}

\subsection{Total-variation convergence of the generated distribution}
\label{sec:conv:thm2}

The guidance bias is governed by the conditional--marginal score energy
\begin{align}
\Gamma_x^2(a, b) &\;:=\; 2\int_{a}^{b} \E_{p_t(\cdot\mid x)}\bigl\|\guide_t(\cdot, x)\bigr\|^2\diff t ,\qquad I_x(t):=\kl\bigl(p_t(\cdot\mid x)\|p_t\bigr),\notag\\
\Gamma_x^2 &\;:=\; \Gamma_x^2(T_0,T) =2\bigl[I_x(T_0)-I_x(T)\bigr] \le2\log\rho .
\label{eq:Gamma-def}
\end{align}
The identity is proved in Proposition~\ref{prop:guidance-cost}; $\Gamma_x^2$ refers to the window $[T_0,T]$.

\paragraph{Tuning.}
Fix a numerical $c_6\in(0,1]$ and choose
\begin{align}
\calM&=\lceil n^{1/(D+2\alpha)}\rceil,\qquad T_0=\calM^{-2\alpha},\qquad T=c_T\log n,\qquad c_T\ge1,\notag\\
m&\in\mathbb N,\qquad m\ge\lceil n^{(D+8\alpha)/(D+2\alpha)}\rceil,\qquad K\in\mathbb N,\qquad h=(T-T_0)/K,\notag\\
h_{\mathrm{rate}}&:=c_6L_{\max}^{-2}d_y^{-3} n^{-8\alpha/(D+2\alpha)}(\log n)^{-1},\qquad h\le\min\Bigl\{\tfrac14,\, \tfrac{\sigma_{T_0}^{4}}{24L_{\max} d_y},\,h_n,\,h_{\mathrm{rate}}\Bigr\}.
\label{eq:tuning}
\end{align}
For the following results, let $n_0\ge n_{\mathrm{stat}}$ be a sufficiently large deterministic threshold depending on $D,\alpha,\rho,s_{\max},c_T,c_6$ and the fixed class and approximation constants. The early-stopping estimate below relates the terminal conditional law to the data law.

\begin{lemma}
\label{lem:early-stop}
Under Assumptions~\ref{asm:density} and~\ref{asm:holder} (so $\alpha\ge1$), there is a
constant $C_{\mathrm{es}}$, depending only on $d_y$, $C_u$, and $R_H$, such that for every
$T_0\in(0,\tfrac14]$,
\begin{equation}
\label{eq:earlystop-body}
 \E_X\,\mathrm{TV}\bigl(p_{T_0}(\cdot\mid X),p_0(\cdot\mid X)\bigr)\;\le\;C_{\mathrm{es}}\sqrt{T_0}.
\end{equation}
With $T_0=\calM^{-2\alpha}$, the bound is of order $n^{-\alpha/(D+2\alpha)}$. The proof in Appendix~\ref{app:sketch:thm2} controls the interior and boundary contributions at the same rate.
\end{lemma}

\begin{lemma}
\label{lem:energy-budgets}
Let Assumptions~\ref{asm:density} and~\ref{asm:class} hold, let $X\sim P_X$ be a fresh
covariate independent of training, and adopt the tuning \eqref{eq:tuning}. For $n\ge n_0$
and every $s\in\mathcal S$, let $\Delta_\tau$ denote the difference between $\hat\score_{\mathrm{CFG},s}(Y_{\tau_k},t_k\mid x)$ and $\nabla_y\log p_{T-\tau}(Y_\tau\mid x)$ along $Y\sim\bbP^x$, for $\tau\in[\tau_k,\tau_{k+1})$. Then, for a numerical constant $C_\diamond$, the Girsanov energy satisfies
\begin{align}
 \E\E_X\!\int_{T_0}^{T}\!\E_{\bbP^X}\bigl\|\Delta_{T-t}\bigr\|^2\diff t
 &\le C_\diamond\Bigl[(1-s)^2\E\mathcal E_{\uch}^2+s^2\E\mathcal E_{\cch}^2
 \notag\\
 &\quad+L_s^2\varepsilon_n^{\mathrm{grid}}
 +L_s^2d_y^3\sigma_{T_0}^{-6}(1+T)h+(s-1)^2\E_X\Gamma_X^2\Bigr].
 \label{eq:master-budget}
\end{align}
Combining this estimate with Pinsker's inequality, Jensen's inequality, and the initialisation bound $\kl(p_T(\cdot\mid X)\|\gamma_{d_y})\le d_ye^{-2T}$ from Lemma~\ref{pf:lem:init} gives
\begin{equation}
\label{eq:mainTV}
  \E\E_X\mathrm{TV}\bigl(\hat q_{s,n,K}(\cdot\mid X), p_{T_0}(\cdot\mid X)\bigr) \le\sqrt{\tfrac12\,\E\E_X\!\int_{T_0}^{T}\!\E_{\bbP^X}\bigl\|\Delta_{T-t}\bigr\|^2\diff t} +\sqrt{\tfrac12\,d_ye^{-2T}}.
\end{equation}

\end{lemma}

\begin{theorem}
\label{thm:tv}
Adopt the hypotheses of Lemma~\ref{lem:energy-budgets} and, in addition,
Assumption~\ref{asm:holder} (so $\alpha\ge1$). Let
$\gamma_n:=n^{-\alpha/(D+2\alpha)}(1+\log\rho)^{-1/2}$. For $n\ge n_0$:
\begin{enumerate}[label=\textup{(\alph*)}, leftmargin=1.9em, itemsep=0.35em, topsep=0.35em]
\item \textup{(Guidance bias at a fixed scale.)} For every fixed $s\in\mathcal S$, the
deviation of the guided sampler from the data law is controlled by the estimation rate plus
an explicit guidance bias:
\begin{equation}
\label{eq:biasTV}
  \E\E_X\mathrm{TV}\bigl(\hat q_{s,n,K}(\cdot\mid X), p_0(\cdot\mid X)\bigr) \le CD^{1/2}n^{-\frac{\alpha}{D+2\alpha}}(\log n)^{10} +\sqrt{C_\diamond/2}\,(s-1)(\E_X\Gamma_X^2)^{1/2}.
\end{equation}
The bias term is linear in $s-1$ and vanishes at $s=1$; for $s>1$ it bounds the
guidance contribution to the deviation from the data law.

\item \textup{(Convergence to the data law near $s=1$.)} Uniformly over $s\in\mathcal S$ with $|s-1|\le\gamma_n$,
\begin{equation}
\label{eq:rateTV}
  \E\E_X\mathrm{TV}\bigl(\hat q_{s,n,K}(\cdot\mid X), p_0(\cdot\mid X)\bigr) \le CD^{1/2}n^{-\frac{\alpha}{D+2\alpha}}(\log n)^{10}.
\end{equation}
At $s=1$ the bias vanishes exactly and this is convergence of the learned conditional
sampler to $p_0(\cdot\mid X)$; the exponent $\alpha/(D+2\alpha)$ tends to the parametric $\tfrac12$ as
$\alpha\to\infty$.
\end{enumerate}
The constant $C$ depends on $\alpha,\rho,s_{\max},c_T,c_6$, the fixed class and
approximation constants, and $d_y,C_u,R_H$ through $C_{\mathrm{es}}$.
The proof is in Appendix~\ref{app:sketch:thm2}.
\end{theorem}

\begin{remark}
\label{rem:s-role}
The comparison with the conditional data law includes a scale-dependent guidance-bias term. Comparison with the population CFG law at the same scale gives a uniform approximation bound over $\mathcal S$; see Theorem~\ref{thm:dial}.
\end{remark}

\begin{remark}
\label{rem:metrics}
The boundary discontinuity of the compactly supported density contributes an early-stopping error of order $\sqrt{T_0}$. The choice $T_0=\calM^{-2\alpha}$ makes this contribution of the same order in $n$ as the estimation error.
\end{remark}

Section~\ref{sec:tradeoff} relates the guidance energy $\Gamma_x^2$ to the change in feature spread.

\section{The Guidance Scale and Feature Spread}
\label{sec:tradeoff}

The guidance scale changes the population CFG law and, with it, the variation of generated features. We derive an exact covariance formula for the derivative of feature spread and bound its change from the conditional baseline by the guidance energy. A total-variation bound then controls the error in approximating the feature-spread changes by the learned sampler.

\subsection{Population CFG laws and guidance cost}
\label{sec:tradeoff:family}

Fix $x\in[-1,1]^{d_x}$. Recall the population path law $\bbP^{s,x}$ of \eqref{eq:guided-sde-body}, started from $p_T(\cdot\mid x)$, and its terminal law $\bar q_{s,x}$ in \eqref{eq:qbar-def}. Denote the initial state in generation time by $\xi:=Y_{\tau=0}\sim p_T(\cdot\mid x)$. For $s\in\mathbb R$, write
\begin{equation}
\begin{alignedat}[b]{2}
r_t(y,x)&:=\frac{p_t(y\mid x)}{p_t(y)}\in[\rho^{-1},\rho],\quad &\guide_t(y,x)&=\nabla_y\log r_t(y,x),\\
a(x)&:=\int_{T_0}^{T}
    \E_{p_t(\cdot\mid x)}\|\guide_t(\cdot,x)\|^2\,\diff t=\tfrac12\Gamma_x^2,\quad &e_x(s)&:=\int_0^{T-T_0}
    \E_{\bbP^{s,x}}\|\guide_{T-\tau}(Y_\tau,x)\|^2\,\diff\tau .
\end{alignedat}
\label{eq:family-defs}
\end{equation}
Under $\bbP^{1,x}$, the state $Y_{T-t}$ has density $p_t(\cdot\mid x)$, so $a(x)=e_x(1)$. The quantities $\bbP^{s,x}$, $\bar q_{s,x}$, $a(x)$, and $e_x(s)$ depend on the sampling window $[T_0,T]$. Under \eqref{eq:tuning}, this window depends on $n$, as does the averaged feature-spread change $\mathcal D_n$.

\begin{definition}
\label{def:instruments}
Fix $x\in[-1,1]^{d_x}$ and $s\in\mathbb R$.
\textup{(a)} The guidance cost at scale $s$ is the path divergence from the conditional flow,
\begin{equation}
\label{eq:fid-cost}
  A_x(s)\;:=\;\kl\bigl(\bbP^{1,x}\,\big\|\,\bbP^{s,x}\bigr).
\end{equation}
\textup{(b)} \textbf{Feature spread.} Fix
$d_\Phi\in\mathbb N$ and a measurable
$\Phi:\mathbb R^{d_y}\to\mathbb R^{d_\Phi}$ with
$\sup_y\|\Phi(y)\|\le B_\Phi<\infty$; for a Borel probability measure
$\varrho$, set
\begin{equation}
\label{eq:feature-spread}
  \Dv_\Phi(\varrho)
  :=\frac12\E_{Y,Y'\stackrel{\mathrm{iid}}{\sim}\varrho}
       \|\Phi(Y)-\Phi(Y')\|^2
  =\operatorname{Tr}\operatorname{Cov}(\Phi_\#\varrho),
\end{equation}
and write $\Dv_{\Phi,x}(s):=\Dv_\Phi(\bar q_{s,x})$, so
$\Dv_{\Phi,x}(1)=\Dv_\Phi(p_{T_0}(\cdot\mid x))$. For an $\ell_2$-normalised CLIP encoder, $B_\Phi=1$ and $\tfrac12\|\Phi(Y)-\Phi(Y')\|^2=1-\langle\Phi(Y),\Phi(Y')\rangle$. Thus $\Dv_\Phi$ is the expected pairwise cosine distance and lies in $[0,1]$, while each pairwise distance lies in $[0,2]$.
\end{definition}

\begin{proposition}
\label{prop:pathlik}
Let Assumption~\ref{asm:density} hold and fix $x$. For $s'\in\mathbb R$, along the
scale-$s'$ flow $\bbP^{s',x}$,
\begin{equation}
\label{eq:log-r-ito}
  \diff\log r_{T-\tau}(Y_\tau,x) =(2s'-1)\|\guide_{T-\tau}(Y_\tau,x)\|^2\diff\tau +\sqrt2\,\guide_{T-\tau}(Y_\tau,x)^\top\diff B_\tau^{s'}.
\end{equation}
For $v\in[0,T-T_0]$, define
\begin{equation*}
  Q_v:=\int_0^v\|\guide_{T-\tau}(Y_\tau,x)\|^2\diff\tau,\qquad R_v:=\frac{r_{T-v}(Y_v,x)}{r_T(\xi,x)} \in[\rho^{-2},\rho^2].
\end{equation*}
Then, for every $s,s'\in\mathbb R$, the exact likelihood ratio is
\begin{equation}
\label{eq:cfg-rn}
  \left.\frac{\diff\bbP^{s,x}}{\diff\bbP^{s',x}} \right|_{\mathcal F_v} =R_v^{\,s-s'} \times \exp\bigl\{-(s-s')(s+s'-1)Q_v\bigr\}.
\end{equation}
In particular, if $s\ge s'\ge\tfrac12$, then
\begin{equation}
\label{eq:cfg-one-sided}
 \left.\frac{\diff\bbP^{s,x}}{\diff\bbP^{s',x}}
 \right|_{\mathcal F_v}
 \le\rho^{2(s-s')}.
\end{equation}
Thus, for $s\ge1$, every nonnegative path functional $F$ satisfies
\begin{equation}
\label{eq:cfg-transfer}
  \E_{\bbP^{s,x}}F
  \le \rho^{2(s-1)}\E_{\bbP^{1,x}}F .
\end{equation}
\end{proposition}

\begin{proposition}
\label{prop:guidance-cost}
Under Assumption~\ref{asm:density}, for fixed $x$, every pair of exact population flows obeys
\begin{equation}
\begin{alignedat}[b]{2}
\kl(\bbP^{s',x}\|\bbP^{s,x})
 &=(s-s')^2e_x(s'),
 \qquad s,s'\in\mathbb R,\quad &\kl(\bbP^{1,x}\|\bbP^{s,x})
 &=(s-1)^2a(x),\\
\kl(\bbP^{s,x}\|\bbP^{1,x})
 &=(s-1)^2e_x(s),\quad &e_x(s)&\le\rho^{2(s-1)}a(x),
 \qquad s\ge1,
\end{alignedat}
\label{eq:cfg-fidelity}
\end{equation}
In particular, the second identity gives $A_x(s)=(s-1)^2a(x)$. With $I_x$ as in \eqref{eq:Gamma-def}, the coefficient $a(x)$ is the decrease in conditional--marginal information:
\begin{equation}
\label{eq:cfg-information}
  a(x)=I_x(T_0)-I_x(T) \le I_x(T_0)\le\log\rho.
\end{equation}

\end{proposition}

Writing $\bar a_n:=\E_Xa(X)=\tfrac12\E_X\Gamma_X^2$, the guidance term in \eqref{eq:master-budget} satisfies
\begin{equation}
\label{eq:bridge-identity}
 (s-1)^2\,\E_X\Gamma_X^2\;=\;2\,\E_X A_X(s)
\end{equation}
and $\E_XA_X(s)=(s-1)^2\bar a_n$.

\begin{lemma}
\label{lem:scale-lip}
Let Assumption~\ref{asm:density} hold, fix $x$, and let $\Phi$ be a bounded feature map with
$\sup_y\|\Phi(y)\|\le B_\Phi$ as in Definition~\ref{def:instruments}\textup{(b)}. For $s\in\mathcal S$, the terminal laws and feature spreads satisfy
\begin{align}
\mathrm{TV}\bigl(\bar q_{s,x},p_{T_0}(\cdot\mid x)\bigr)
  &\le (s-1)\sqrt{a(x)/2},
  \notag\\
  \bigl|\Dv_{\Phi,x}(s)-\Dv_{\Phi,x}(1)\bigr|
  &\le2\sqrt2\,B_\Phi^2\times(s-1)\sqrt{a(x)}.
\label{eq:cfg-feature-price}
\end{align}
For any $s,s'\in\mathcal S$,
\begin{equation}
\label{eq:cfg-scale-lip}
  \mathrm{TV}(\bar q_{s,x},\bar q_{s',x}) \le \rho^{s_{\max}-1}\sqrt{\frac{\log\rho}{2}} \times|s-s'|.
\end{equation}
Under Assumption~\ref{asm:class}, the learned sampler satisfies, for every $x$ and $s,s'\in\mathcal S$,
\begin{equation}
\label{eq:cfg-fitted-lip}
  \mathrm{TV}\bigl(\hat q_{s,n,K}(\cdot\mid x),\hat q_{s',n,K}(\cdot\mid x)\bigr) \le\sqrt2\,K_n\,\sigma_{T_0}^{-1}\sqrt{T-T_0}\,|s-s'|.
\end{equation}
The last bound follows from \eqref{pf:eq:qlip-kl} and Pinsker's inequality. Its constant depends on $K_n$ and the sampling window, whereas the population bound \eqref{eq:cfg-scale-lip} is uniform in the window.
\end{lemma}

\subsection{Response of feature spread}
\label{sec:tradeoff:response}

Let $Y^{(1)}$ and $Y^{(2)}$ be two independent paths with law $\bbP^{s,x}$. For copy $i$, write $Q^{(i)}:=Q_{T-T_0}^{(i)}$, $R^{(i)}:=R_{T-T_0}^{(i)}$, and $M^{s,(i)}:=\log R^{(i)}-(2s-1)Q^{(i)}$. By \eqref{eq:log-r-ito}, $M^{s,(i)}$ is the terminal value of the mean-zero guidance martingale. The pairwise feature discrepancy
\begin{equation*}
 H:=\tfrac12\bigl\|\Phi\bigl(Y^{(1)}_{T-T_0}\bigr)
 -\Phi\bigl(Y^{(2)}_{T-T_0}\bigr)\bigr\|^2\in[0,2B_\Phi^2]
\end{equation*}
has mean $\Dv_{\Phi,x}(s)=\E_{\bbP^{s,x}\otimes\bbP^{s,x}}H$.

\begin{theorem}
\label{thm:responses}
Let Assumption~\ref{asm:density} hold, fix $x$, and let $\Phi$ be a bounded feature map with $\sup_y\|\Phi(y)\|\le B_\Phi$.

\noindent\textup{(a) Local response.} The function $s\mapsto\Dv_{\Phi,x}(s)$ is $C^2$ on $\mathbb R$, with
\begin{align}
\Dv_{\Phi,x}'(s)
 &=\Cov_{\bbP^{s,x}\otimes\bbP^{s,x}}
 \bigl(H,\;M^{s,(1)}+M^{s,(2)}\bigr),\notag\\
 \Dv_{\Phi,x}''(s)
 &=\Cov_{\bbP^{s,x}\otimes\bbP^{s,x}}
 \bigl(H,\;W^{s}\bigr),
\label{eq:div-response}
\end{align}
where $W^{s}:=\bigl(M^{s,(1)}+M^{s,(2)}\bigr)^2-2\bigl(Q^{(1)}+Q^{(2)}\bigr)$ is centred.

\noindent\textup{(b) Accumulated change.} Relative to the conditional baseline $\bar q_{1,x}=p_{T_0}(\cdot\mid x)$,
\begin{equation}
\label{eq:div-integral}
  \Dv_{\Phi,x}(s)-\Dv_{\Phi,x}(1) =\int_1^s\Cov_{\bbP^{u,x}\otimes\bbP^{u,x}} \bigl(H,\,M^{u,(1)}+M^{u,(2)}\bigr)\,\diff u .
\end{equation}
The covariate average $\bar d_n(s):=\E_X\Dv_{\Phi,X}(s)$ is $C^2$ on
$\mathcal S$ with $\bar d_n'=\E_X\Dv_{\Phi,X}'$ and
$\bar d_n''=\E_X\Dv_{\Phi,X}''$; writing
$\Delta_x(s):=\Dv_\Phi(\bar q_{s,x})-\Dv_\Phi(p_{T_0}(\cdot\mid x))$ for the
covariate-wise change, its covariate average
$\mathcal D_n(s):=\bar d_n(s)-\bar d_n(1)=\E_X\Delta_X(s)$ vanishes at $s=1$, has
exact initial slope
\begin{equation}
\label{eq:div-slope}
 \mathcal D_n'(1)=\E_X\Cov_{\bbP^{1,X}\otimes\bbP^{1,X}}
 \bigl(H,\;M^{1,(1)}+M^{1,(2)}\bigr),
\end{equation}
and, for every $s\in\mathcal S$, satisfies
\begin{equation}
\label{eq:div-cap}
 \bigl|\mathcal D_n(s)\bigr|
 \;\le\;2\sqrt2\,B_\Phi^2\,(s-1)\,\E_X\sqrt{a(X)} .
\end{equation}

\end{theorem}

Substituting $M^{s,(i)}=\log R^{(i)}-(2s-1)Q^{(i)}$ into \eqref{eq:div-response} gives
\begin{equation}
\label{eq:div-decomp}
  \Dv_{\Phi,x}'(s) =\Cov_{\bbP^{s,x}\otimes\bbP^{s,x}} \bigl(H,\;\log R^{(1)}+\log R^{(2)}\bigr) -(2s-1)\, \Cov_{\bbP^{s,x}\otimes\bbP^{s,x}} \bigl(H,\;Q^{(1)}+Q^{(2)}\bigr).
\end{equation}
The two terms involve the endpoint log-density-ratio increments and the accumulated guidance energies, respectively.

\begin{remark}
\label{rem:tradeoff}
The sign of the covariance in \eqref{eq:div-response} depends on the distribution and feature map. The magnitude bound \eqref{eq:div-cap} depends on the conditional-information energy $\E_X\sqrt{a(X)}$. Under the parametrisation $s=1+w$ of \cite{ho2022classifier}, the bound is $2\sqrt2 B_\Phi^2w\E_X\sqrt{a(X)}$.
\end{remark}

\subsection{Approximation by the learned sampler}
\label{sec:tradeoff:learned}

The learned sampler approximates the population CFG law uniformly over $\mathcal S$. This follows by applying the likelihood-ratio bound \eqref{eq:cfg-transfer} to the estimation and discretisation errors.

\begin{theorem}
\label{thm:dial}
Let Assumptions~\ref{asm:density} and~\ref{asm:class} hold, let $X\sim P_X$ be independent of training, and adopt the tuning \eqref{eq:tuning}. For $n\ge n_0$, the maximal expected total-variation error
\begin{equation}
\label{eq:dial-rate}
 R_n:=\sup_{s\in\mathcal S}\;\E\,\E_X
 \mathrm{TV}\bigl(\hat q_{s,n,K}(\cdot\mid X),\bar q_{s,X}\bigr),
\end{equation}
satisfies
\begin{equation}
\label{eq:dial-rate-bound}
 R_n\le C\rho^{s_{\max}-1}s_{\max}D^{1/2}
 n^{-\frac{\alpha}{D+2\alpha}}(\log n)^{10}.
\end{equation}
Moreover, let $D^{s\to s}_\tau$ denote the difference between the fitted score at $(Y_{\tau_k},t_k)$ and the population scale-$s$ score at $(Y_\tau,T-\tau)$, as in \eqref{pf:eq:cell-gap}. For every $s\in\mathcal S$, the Girsanov energy is bounded by
\begin{align}
 \E\E_X\!\int_{T_0}^{T}\!\E_{\bbP^{s,X}}\bigl\|D^{s\to s}_{T-t}\bigr\|^2\diff t
 &\le C_\diamond\rho^{2(s_{\max}-1)}
 \Bigl[(s_{\max}-1)^2\E\mathcal E_{\uch}^2+s_{\max}^2\E\mathcal E_{\cch}^2
 \notag\\
 &\quad+L_{\max}^2\varepsilon_n^{\mathrm{grid}}
 +L_{\max}^2d_y^3\sigma_{T_0}^{-6}(1+T)h\Bigr]\;=:\;\mathsf B_n,
 \label{eq:dial-budget}
\end{align}
where $C_\diamond$ is a numerical constant. In particular,
$\E\E_X\mathrm{TV}(\hat q_{s,n,K}(\cdot\mid X),\bar q_{s,X})\le\sqrt{\mathsf B_n/2}+\sqrt{d_ye^{-2T}/2}$.
The supremum in \eqref{eq:dial-rate} is attained by the scale continuity of the population and fitted families. The proof is given in Appendix~\ref{app:tradeoff:dial}.
\end{theorem}

\begin{proposition}
\label{prop:learned-response}
Under the hypotheses of Theorem~\ref{thm:responses}, Assumption~\ref{asm:class}, and the tuning \eqref{eq:tuning}, let $n\ge n_0$ and define $\widehat{\mathcal D}_n(s):=\E_X[\Dv_\Phi(\hat q_{s,n,K}(\cdot\mid X))-\Dv_\Phi(p_{T_0}(\cdot\mid X))]$. For every fixed $s\in\mathcal S$,
\begin{equation}
\label{eq:bridge-divhat}
  \E\bigl|\widehat{\mathcal D}_n(s)-\mathcal D_n(s)\bigr| \le C\,B_\Phi^2\,\rho^{s_{\max}-1}s_{\max}D^{1/2} \times n^{-\frac{\alpha}{D+2\alpha}}(\log n)^{10},
\end{equation}
where $D=d_x+d_y$ and $C$ has the same dependence as in Theorem~\ref{thm:tv}.
\end{proposition}

Averaging \eqref{eq:div-integral} over $X$ gives
\begin{equation}
\label{eq:div-avg-integral}
 \mathcal D_n(s)
 \;=\;\int_1^s\E_X\Cov_{\bbP^{u,X}\otimes\bbP^{u,X}}
 \bigl(H,\,M^{u,(1)}+M^{u,(2)}\bigr)\,\diff u .
\end{equation}
By \eqref{eq:bridge-divhat}, the learned feature-spread change approximates this integral at the same rate. The bound \eqref{eq:div-cap} holds for $\E_X|\Delta_X(s)|$; see Lemma~\ref{pf:lem:budgets}. Proofs are given in Appendix~\ref{app:tradeoff:responses}.

\section{Experiments}
\label{sec:exp}

We study CFG on a capacitive-screen marker-template benchmark and text-to-image generation at several guidance scales. Marker reconstruction is evaluated by FID \cite{heusel2017gans}, LPIPS \cite{zhang2018unreasonable}, and pixel MSE; the text-to-image task measures prompt alignment and feature diversity.

\subsection{Marker-template generation}
\label{sec:exp:setup}

\paragraph{Setup.}

Training and validation pairs come from two AprilTag families (16h5, 36h11)~\cite{olson2011tags}
processed by the capacitive-screen simulator and paired as
($128 \times 128$ template, $32 \times 32$ blob); we sample $N = 10{,}000$ pairs
from the validation set with \texttt{random\_state = 42}. The CFG model is a template-conditional U-Net~\cite{ronneberger2015unet} trained for $300$ epochs with a DDPM objective~\cite{ho2020denoising}, using $1000$ diffusion steps and a linear variance schedule from $10^{-4}$ to $2\cdot10^{-2}$. Sampling uses $50$ reverse-SDE steps and $x_0$-clamp reparametrisation. The
cGAN baseline is a Pix2Pix-style U-Net generator with a PatchGAN discriminator~\cite{isola2017imagetoimage}
and $\mathrm{GAN} + 100 \cdot L^1$ loss, trained for matched compute. All three
metrics are computed on the $10{,}000$ pairs; MSE is per-pixel in the $[-1, 1]$
training normalisation.

\paragraph{Guidance-scale comparison.}
\label{sec:exp:main}

Table~\ref{tab:main} shows that CFG at $s=1$ reduces FID, LPIPS, and MSE relative to cGAN by $50.77\%$, $25.17\%$, and $34.94\%$, respectively. All three metrics attain their minimum at $s=1$ among the tested CFG scales.

\begin{table}[tbp]
\centering
\caption{Main $32 \times 32$ comparison on $10{,}000$ validation samples. Lower is better
for all three metrics; bold marks the best CFG configuration in the reported sweep.
The tested scales are $s\in\{0.9,1.0,1.2\}$.}
\label{tab:main}
\begin{tabular}{l c c c}
\toprule
Method & FID $\downarrow$ & LPIPS $\downarrow$ & MSE $\downarrow$ ($\times 10^{-3}$) \\
\midrule
cGAN baseline  & $29.33$ & $0.0751$ & $7.241$ \\
CFG, $s = 0.9$ & $20.04$ & $0.0676$ & $5.425$ \\
\textbf{CFG, $s = 1.0$} & $\mathbf{14.44}$ & $\mathbf{0.0562}$ & $\mathbf{4.711}$ \\
CFG, $s = 1.2$ & $18.51$ & $0.0638$ & $6.634$ \\
\midrule
Relative reduction for CFG $s{=}1$ & $50.77\%$ & $25.17\%$ & $34.94\%$ \\
\bottomrule
\end{tabular}
\end{table}

\begin{figure}[tbp]
\centering
\setlength{\tabcolsep}{2pt}
\begin{tabular}{cccc}
\includegraphics[width=0.15\linewidth]{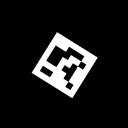} &
\includegraphics[width=0.15\linewidth]{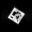} &
\includegraphics[width=0.15\linewidth]{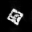} &
\includegraphics[width=0.15\linewidth]{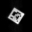} \\
\includegraphics[width=0.15\linewidth]{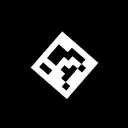} &
\includegraphics[width=0.15\linewidth]{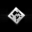} &
\includegraphics[width=0.15\linewidth]{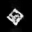} &
\includegraphics[width=0.15\linewidth]{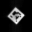} \\
\includegraphics[width=0.15\linewidth]{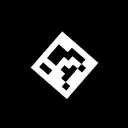} &
\includegraphics[width=0.15\linewidth]{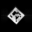} &
\includegraphics[width=0.15\linewidth]{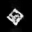} &
\includegraphics[width=0.15\linewidth]{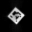} \\
\includegraphics[width=0.15\linewidth]{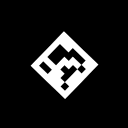} &
\includegraphics[width=0.15\linewidth]{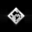} &
\includegraphics[width=0.15\linewidth]{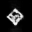} &
\includegraphics[width=0.15\linewidth]{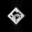} \\
\makebox[0.15\linewidth][c]{\scriptsize template} &
\makebox[0.15\linewidth][c]{\scriptsize target} &
\makebox[0.15\linewidth][c]{\scriptsize cGAN} &
\makebox[0.15\linewidth][c]{\scriptsize CFG} \\
\end{tabular}
\caption{Sample-level comparison for four representative templates (rows);
columns: condition template ($128{\times}128$), real target ($32{\times}32$),
cGAN output, CFG output at $s = 1.0$ (all $32{\times}32$).
The four rows illustrate the geometric differences summarised by the aggregate
metrics in Table~\ref{tab:main}.}
\label{fig:qual}
\end{figure}

\paragraph{Qualitative comparison.}
\label{sec:exp:qualitative}
Figure~\ref{fig:qual} compares the generated outputs for four marker templates. The CFG outputs at $s=1$ follow the target geometry more closely in these examples.

\subsection{Guidance scale, prompt alignment, and feature diversity}
\label{sec:exp:adtradeoff}

For the text-to-image experiment, Stable Diffusion v1.5, based on latent diffusion~\cite{rombach2022highresolution}, generates $20$ images per prompt for each $s\in\{1,2,3,4\}$, across ten prompts ($N=800$). Sampling uses $30$ reverse-SDE steps with $\texttt{random\_state}=42$.

\paragraph{Metrics.}
Prompt alignment is measured by CLIP Score, the unscaled cosine similarity between CLIP image and text embeddings~\cite{radford2021learning}. Diversity is measured by (1)~SSIM Distance, a pairwise image dissimilarity based on structural similarity~\cite{wang2004image}, and (2)~CLIP Feature Distance,
which records variation in CLIP embedding space. Both
metrics are averaged over all pairwise
comparisons within each $(\text{prompt}, s)$ group, then further averaged
across the ten prompts.

\begin{figure}[tbp]
    \centering
    \includegraphics[width=0.82\linewidth]{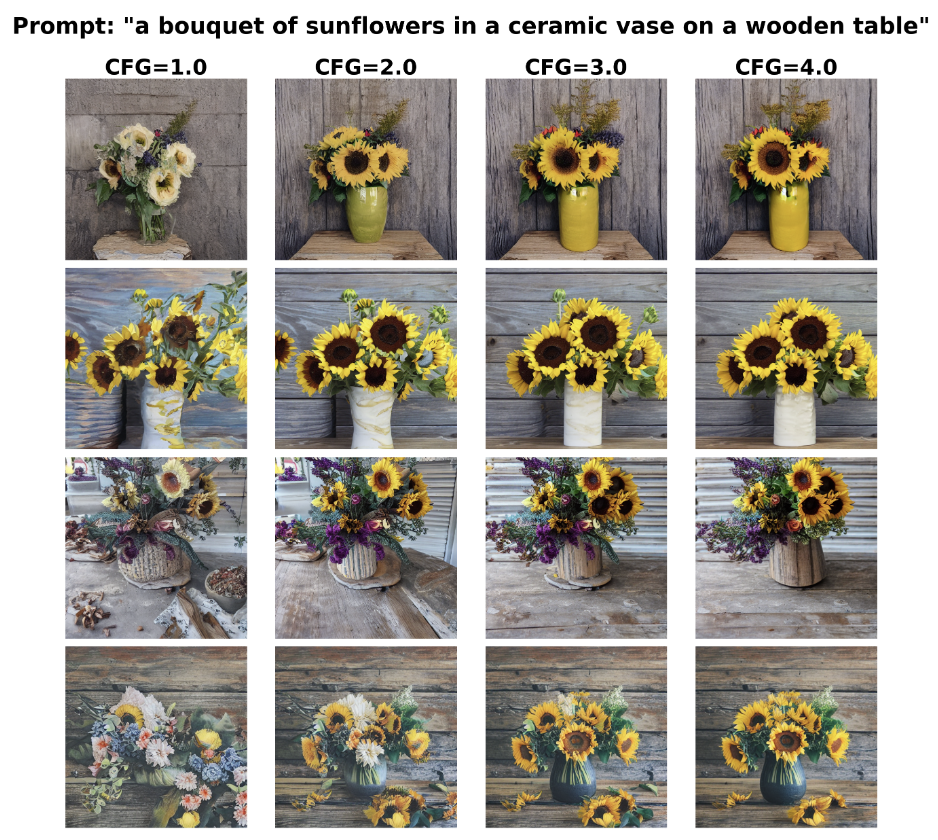}
    \caption{Generated images for the prompt \textit{``a bouquet of sunflowers in
    a ceramic vase on a wooden table''} across guidance coefficients
    $s\in\{1,2,3,4\}$ (columns) and four random seeds (rows).}
    \label{fig:cfg_tradeoff_grid}
\end{figure}

\begin{figure}[tbp]
    \centering
    \includegraphics[width=0.82\linewidth]{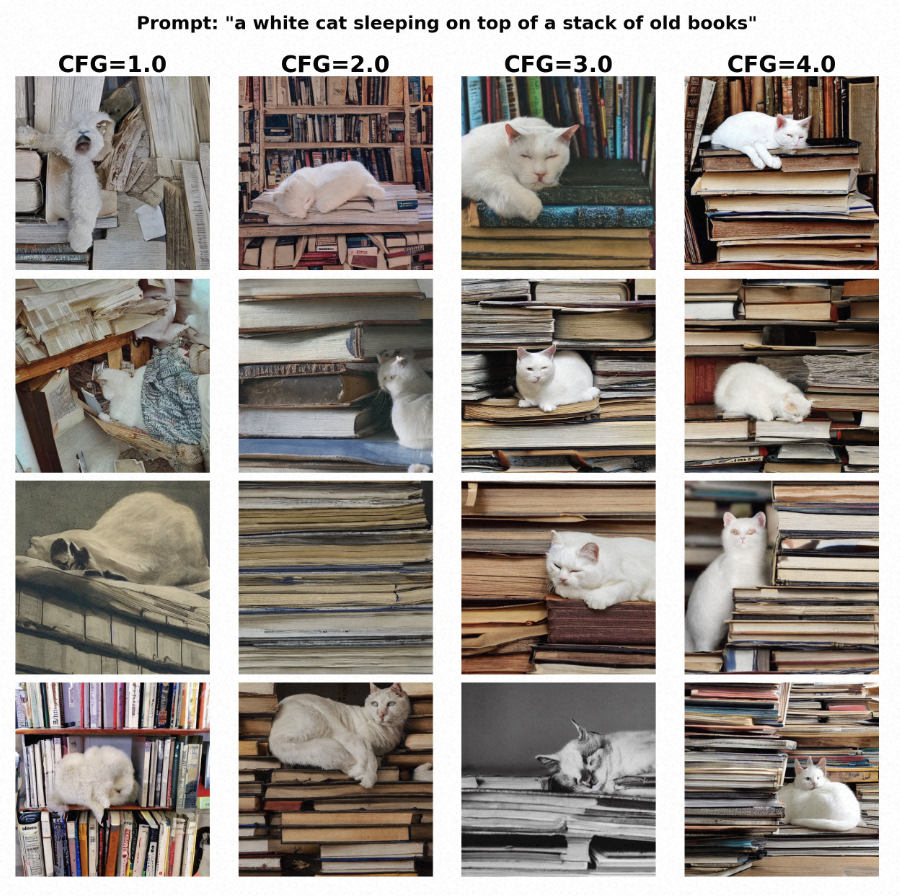}
    \caption{Generated images for the prompt \textit{``a white cat sleeping on
    top of a stack of old books''} across $s \in \{1,2,3,4\}$ (columns) and
    four seeds (rows).}
    \label{fig:cfg_cat}
\end{figure}

\begin{figure}[tbp]
    \centering
    \includegraphics[width=0.82\linewidth]{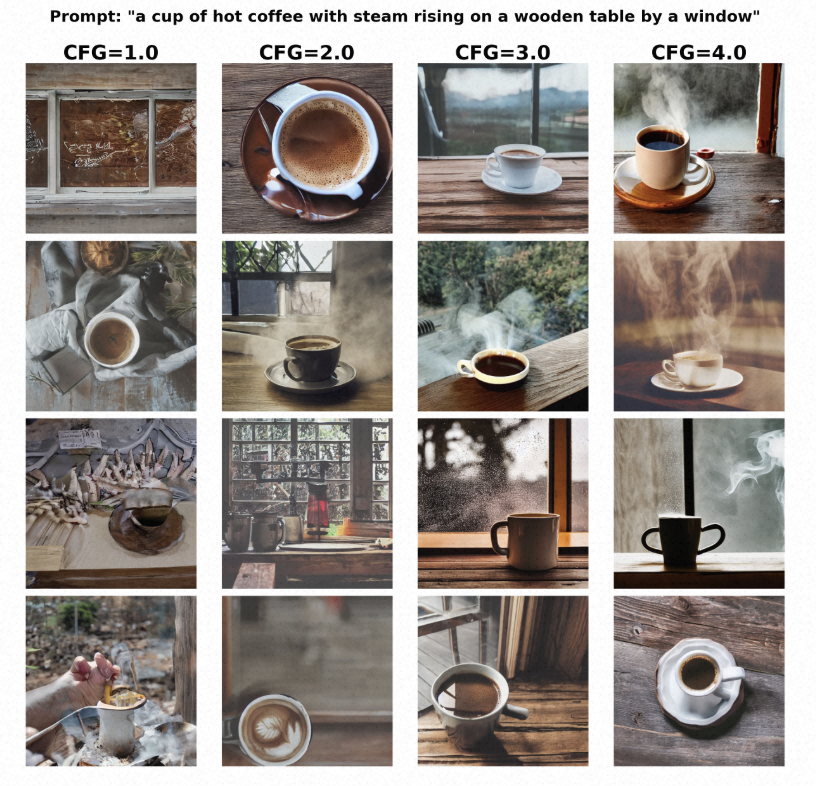}
    \caption{Generated images for the prompt \textit{``a cup of hot coffee with
    steam rising on a wooden table by a window''} across $s \in \{1,2,3,4\}$
    (columns) and four seeds (rows).}
    \label{fig:cfg_coffee}
\end{figure}

\paragraph{Results.}
Figure~\ref{fig:cfg_tradeoff_grid} shows the outputs for the sunflower prompt.
At $s = 1$, the four generated images exhibit substantial
variation in composition, colour palette, and style, while some appear to omit a
specified attribute (for example, the vase). In the displayed $s=4$ column the
specified attributes appear more consistently and the four outputs are more similar.
Figures~\ref{fig:cfg_cat} and~\ref{fig:cfg_coffee} show two further prompts with
multi-attribute constraints: at $s = 1$, the cat
prompt sometimes places the cat beside rather than on top of the books, and the coffee
prompt sometimes omits the steam or window; in the displayed $s=4$ columns these
attributes appear more consistently and inter-seed variation is lower.

Table~\ref{tab:cfg_metrics} summarises the quantitative results. CLIP Score
increases monotonically from $0.2821$ at $s = 1$ to $0.3222$ at $s = 4$,
reflecting improved text--image alignment. Both diversity metrics
decrease: SSIM Distance drops from $0.8602$ to $0.7970$, and CLIP Feature
Distance declines from $0.2558$ to $0.1412$. The decrease in feature distance becomes smaller as $s$ increases. 

\begin{table}[tbp]
    \centering
    \small
    \caption{Prompt-alignment and diversity metrics averaged over $10$ prompts at
    different guidance coefficients $s$, with $20$ images per prompt per $s$.
    Higher CLIP Score indicates stronger prompt alignment, while lower SSIM and feature distances indicate less measured diversity.}
    \label{tab:cfg_metrics}
    \begin{tabular}{cccc}
        \toprule
        $s$ & CLIP Score $\uparrow$ & SSIM Dist. & Feat.\ Dist. \\
        \midrule
        1.0 & 0.2821 & 0.8602 & 0.2558 \\
        2.0 & 0.3131 & 0.8199 & 0.1840 \\
        3.0 & 0.3189 & 0.8032 & 0.1604 \\
        4.0 & 0.3222 & 0.7970 & 0.1412 \\
        \bottomrule
    \end{tabular}
\end{table}

\paragraph{Discussion.}
For normalised CLIP embeddings, the pairwise feature distance satisfies $\tfrac12\|\Phi(y)-\Phi(y')\|^2=1-\langle\Phi(y),\Phi(y')\rangle$ and agrees with the integrand of \eqref{eq:feature-spread}. The covariance formula \eqref{eq:div-decomp} describes the corresponding population response to the guidance scale.

\subsection{Additional marker-template evaluations}
\label{sec:exp:additional}

\subsubsection{Multi-resolution evaluation}
\label{sec:exp:multires}

\begin{figure}[tbp]
\centering
\includegraphics[width=0.85\linewidth]{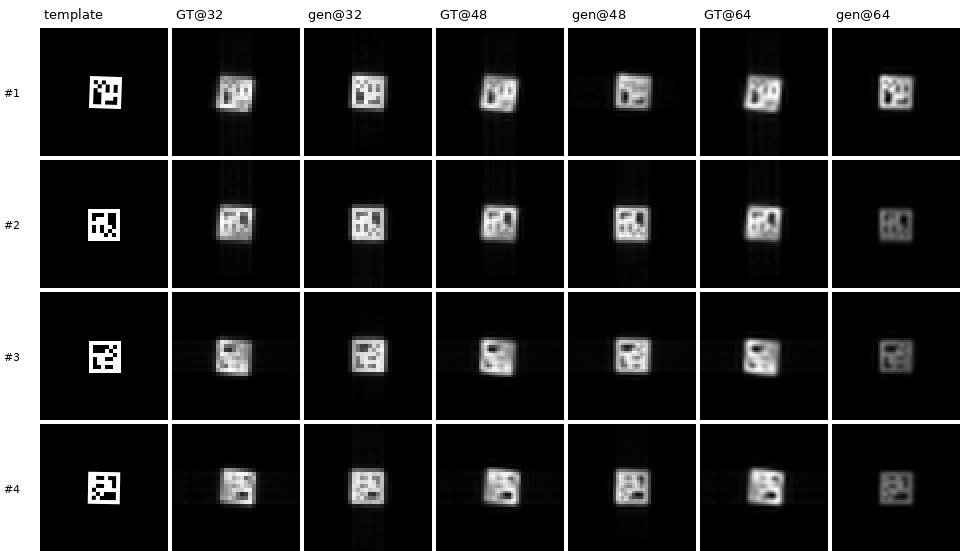}
\caption{Sample comparison at $R \in \{32,48,64\}$ (rows); columns show condition
template, cGAN output, and CFG output. In the displayed samples, the cGAN outputs appear
to lose marker structure more rapidly as $R$ grows (Table~\ref{tab:multires}).}
\label{fig:multires}
\end{figure}

We evaluate resolution dependence by retraining at $R\in\{32,48,64\}$. The
$R=48$ and $R=64$ targets are obtained by Lanczos upsampling of the measured
$32\times32$ ground truth, so these rows evaluate reconstruction of smoothed targets.
Table~\ref{tab:multires} and Figure~\ref{fig:multires} report the results. The $R\in\{32,48\}$ runs use $50$ sampling steps with $s=1$; the $R=64$ run uses $250$ steps with $s=2$. Each resolution is trained and evaluated separately. The $R=32$ row uses a different checkpoint and evaluation split from those in Table~\ref{tab:main}.

\begin{table}[tbp]
\centering
\caption{Reconstruction metrics at resolutions $R\in\{32,48,64\}$. Lower is better; bold indicates the smaller value at each resolution.}
\label{tab:multires}
\begin{tabular}{c l c c c}
\toprule
$R$ (px) & Method & FID $\downarrow$ & LPIPS $\downarrow$ & MSE $\downarrow$ ($\times 10^{-3}$) \\
\midrule
$32$ & cGAN  & $38.41$ & $0.0628$ & $3.565$ \\
$32$ & CFG  & $\mathbf{17.35}$ & $\mathbf{0.0496}$ & $\mathbf{3.425}$ \\
\midrule
$48$ & cGAN  & $132.83$ & $0.1936$ & $3.758$ \\
$48$ & CFG  & $\mathbf{25.08}$ & $\mathbf{0.0981}$ & $\mathbf{3.297}$ \\
\midrule
$64$ & cGAN  & $195.03$ & $0.2231$ & $\mathbf{4.915}$ \\
$64$ & CFG  & $\mathbf{66.85}$ & $\mathbf{0.1783}$ & $7.019$ \\
\bottomrule
\end{tabular}
\end{table}

Across the three evaluation runs, FID increases from $38.41$ to $195.03$ for cGAN and from $17.35$ to $66.85$ for CFG. The relative FID reductions of CFG are $54.8\%$, $81.1\%$, and $65.7\%$, respectively. At $R=64$, CFG has lower FID and LPIPS but higher MSE than cGAN.

\subsubsection{Folding-screen distribution shift}
\label{sec:exp:folding}

\begin{figure}[tbp]
\centering
\setlength{\tabcolsep}{2pt}
\begin{tabular}{cccc}
\includegraphics[width=0.19\linewidth]{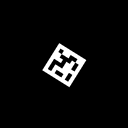} &
\includegraphics[width=0.19\linewidth]{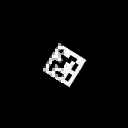} &
\includegraphics[width=0.19\linewidth]{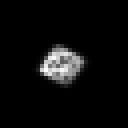} &
\includegraphics[width=0.19\linewidth]{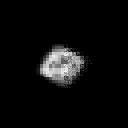} \\
\includegraphics[width=0.19\linewidth]{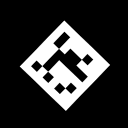} &
\includegraphics[width=0.19\linewidth]{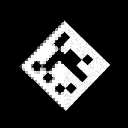} &
\includegraphics[width=0.19\linewidth]{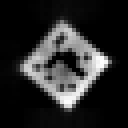} &
\includegraphics[width=0.19\linewidth]{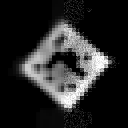} \\
\makebox[0.19\linewidth][c]{\scriptsize input} &
\makebox[0.19\linewidth][c]{\scriptsize input, cr.} &
\makebox[0.19\linewidth][c]{\scriptsize target} &
\makebox[0.19\linewidth][c]{\scriptsize target, cr.} \\
\end{tabular}
\caption{Folding-screen distribution shift. Two representative samples (rows):
columns show the marker input template and target blob, in clean form then after
the crease deformation (``cr.''). The deformation changes both the conditioning
template and target.}
\label{fig:folding}
\end{figure}

To evaluate performance under folding-screen deformation, we apply a fixed crease transformation to the conditioning templates and target responses and re-evaluate both methods on $10{,}000$ deformed samples. Figure~\ref{fig:folding} shows the deformation, and Table~\ref{tab:folding} reports FID and LPIPS.

\begin{table}[tbp]
\centering
\caption{Folding-screen evaluation on $10{,}000$ samples deformed by a fixed crease
transformation.}
\label{tab:folding}
\begin{tabular}{l c c}
\toprule
Method & FID $\downarrow$ & LPIPS $\downarrow$ \\
\midrule
cGAN                & $99.84$ & $0.1301$ \\
\textbf{CFG (ours)} & $\mathbf{69.90}$ & $\mathbf{0.1123}$ \\
\midrule
Relative reduction  & $29.99\%$ & $13.68\%$ \\
\bottomrule
\end{tabular}
\end{table}

Under the crease deformation, CFG has lower FID and LPIPS than cGAN
($69.90$ vs.\ $99.84$ and $0.1123$ vs.\ $0.1301$, respectively).
Relative to Table~\ref{tab:main}, FID increases by factors of $3.4$ for cGAN
($29.33\to99.84$) and $4.8$ for CFG ($14.44\to69.90$).

\section{Conclusion}
\label{sec:conclusion}

The analysis provides nonasymptotic total-variation guarantees for CFG with continuous conditioning, based on conditional and marginal denoising regression. The bounds distinguish estimation and sampling errors from the effect of guidance. For $s\in[1,1+\gamma_n]\cap\mathcal S$, including the conditional baseline $s=1$, the learned sampler converges to the conditional data law at rate
\begin{equation*}
  \E\E_X\mathrm{TV}\!\left( \hat q_{s,n,K}(\cdot\mid X),p_0(\cdot\mid X)\right) \lesssim D^{1/2}n^{-\alpha/(D+2\alpha)}(\log n)^{10}.
\end{equation*}
Over any fixed interval $\mathcal S=[1,s_{\max}]$, it approximates the corresponding population CFG distributions at the same statistical rate, up to scale-dependent constants.

The derivative of feature spread is a covariance involving the guidance martingale. The accumulated change is bounded by the same conditional-information energy $a(x)$ that controls the distributional effect of guidance. The learned sampler approximates these feature-spread changes up to its distributional estimation error. The marker-template and text-to-image experiments illustrate the effects of guidance on reconstruction, prompt alignment, and diversity.

\subsection*{Further directions}

Future work includes approximation guarantees for shared-parameter denoisers and data-driven selection of the guidance scale.

\bibliographystyle{siamplain}
\bibliography{reference}

\appendix
\section{Notation}
\label{app:notation}
\begingroup\small
\begin{longtable}{@{}p{0.32\linewidth}p{\dimexpr0.68\linewidth-2\tabcolsep\relax}@{}}
\toprule
Symbol & Meaning \\
\midrule
\endfirsthead
\toprule
Symbol & Meaning \\
\midrule
\endhead
$P_X;\ p_0(\cdot\mid x),p_0$ & covariate law; conditional and marginal response densities on the response box \\
$d_x,d_y;\ D$ & covariate and response dimensions; joint dimension $D=d_x+d_y$ used in rate exponents \\
$\alpha,R_H;\ \alpha_t,\sigma_t$ & approximation index (and H\"older order when Assumption~\ref{asm:holder} is imposed), H\"older radius; OU scales $\alpha_t=e^{-t}$ and $\sigma_t^2=1-e^{-2t}$ \eqref{eq:ou-scales} \\
$p_t(\cdot\mid x),p_t$ & conditional and marginal OU forward laws \eqref{eq:ou-forward} \\
$C_l,C_u;\ \rho$ & density bounds in Assumption~\ref{asm:density}; ratio constant $\rho=C_u/C_l$ of Lemma~\ref{lem:ratio} \\
$\varepsilon^\star(\cdot,\cdot\mid x),\varepsilon^\star$ & population conditional and marginal noise predictors \eqref{eq:star-def} \\
$\ehat(\cdot,\cdot\mid x),\ehat$;\newline $\delta(y,t\mid x),\delta(y,t)$ & fitted predictors \eqref{eq:dsm} and their residuals \eqref{eq:delta-def} \\
$\Ccl,\Ucl;\ \calM,K_n,\epsapp$ & sparse-ReLU classes, resolution, output bound, and the assumed approximation budget \eqref{eq:classNN}--\eqref{eq:approx-budget} \\
$\mathcal E_{\cch}^2,\mathcal E_{\uch}^2$ & integrated conditional and marginal score-estimation errors \eqref{eq:eps-err-def} \\
$\guide_t(y,x)$ & population guidance field $\nabla\log p_t(\cdot\mid x)-\nabla\log p_t$ \eqref{eq:g-def} \\
$s;\ \mathcal S,L_s$ & guidance scale; fixed scale interval $\mathcal S=[1,s_{\max}]$ and coefficient $L_s=|1-s|+|s|$ \\
$T_0,T;\ K,h,h_n$ & early stop, horizon, step count, step size $h=(T-T_0)/K$, and deterministic Riemann threshold \\
$\bbP^x,\bbP^{s,x},\bbQ^{s,x}$ & exact conditional, exact population-CFG, and learned-sampler path laws \\
$\bar q_{s,x},\hat q_{s,n,K}$ & terminal laws of $\bbP^{s,x}$ and $\bbQ^{s,x}$; $\bar q_{1,x}=p_{T_0}(\cdot\mid x)$ \\
$\Gamma_x^2;\ a(x),e_x(s)$ & conditional-path guidance energy \eqref{eq:Gamma-def}; forward and reverse path-KL energy coefficients \eqref{eq:family-defs} \\
$A_x(s)$ & guidance cost $\kl(\bbP^{1,x}\|\bbP^{s,x})=(s-1)^2a(x)$, Definition~\ref{def:instruments}\textup{(a)} and \eqref{eq:cfg-fidelity} \\
$r_t(y,x)$ & conditional-to-marginal density ratio; It\^o and path identities \eqref{eq:log-r-ito}, \eqref{eq:cfg-rn} \\
$\mathcal D_n(s)$ & covariate-averaged feature-spread change $\bar d_n(s)-\bar d_n(1)$ over the conditional baseline, initial slope \eqref{eq:div-slope} and magnitude bound \eqref{eq:div-cap} \\
$\bar d_n(s)$ & covariate-averaged feature-spread curve $\E_X\Dv_\Phi(\bar q_{s,X})$, Theorem~\ref{thm:responses} \\
$H;\ M^{s,(i)},W^s$ & pairwise feature discrepancy and the guidance martingale / centred second-order multiplier on two independent flows \eqref{eq:div-response} \\
$\bar a_n$ & average guidance energy $\E_Xa(X)=\tfrac12\E_X\Gamma_X^2$, the guidance term in \eqref{eq:master-budget} \\
$R_n$ & maximum expected TV error over the guidance scale \eqref{eq:dial-rate} \\
$\Phi,B_\Phi;\ \Dv_\Phi$ & bounded feature map and its feature-spread functional \eqref{eq:feature-spread} \\
$n,m$ & training-pair count and shared time--noise-panel size \\
\bottomrule
\end{longtable}
\endgroup

\paragraph{Symbol conventions.}
We distinguish the approximation index $\alpha$ from the OU scale $\alpha_t$, the step size $h$ from its grid threshold $h_n$, and the joint dimension $D$ from the feature-spread operator $\Dv_\Phi$. The symbol $\rho=C_u/C_l$ denotes the density ratio and $\varrho$ a generic probability measure.

\providecommand{\Cov}{\operatorname{Cov}}
\providecommand{\kl}{\mathrm{KL}}
\providecommand{\Tr}{\operatorname{Tr}}
\providecommand{\Var}{\operatorname{Var}}
\section{Proof of the Score-Estimation Rate}
\label{app:sketch:thm1}

We prove the oracle inequalities for the conditional and marginal denoising regressions using the excess-risk identity, a variance-offset Bernstein bound, covering numbers, and a Monte Carlo panel bound. We use the empirical-process argument in \cite{chang2026doobs,oko2023diffusion}. We first treat the conditional estimator; Section~\ref{app:uncond-reduction} gives the marginal case. Throughout, $\E$ denotes expectation over training data and the shared time--noise panel unless a subscript specifies otherwise.

\paragraph{Statistical complexities.}
Recall the window mass $w = w(T_0,T) = \int_{T_0}^T\sigma_t^{-2}\diff t \le
C_w(\log(1/T_0) + T)$, $C_w = \tfrac32$ (Lemma~\ref{pf:lem:sigma}), its time average
$\bar w = w/(T-T_0)$, the approximation budget $\epsapp^2 =
C_{\mathrm{app}}\,\calM^{-2\alpha}(\log\calM)\,\bar w$ \eqref{eq:approx-budget}, and the
channel-envelope constant $K_\star := 5\rho$ of Lemma~\ref{pf:lem:env}. Write
\begin{equation*}
  \mathbb H_n \;:=\; C_{\mathcal N}\,\calM^{D}\log^{13}\!\calM \times\bigl(\log^4\calM + D\log\calM + \log n + \log(1\vee T)\bigr)
\end{equation*}
for a sup-norm metric-entropy bound for $\Ccl$ at scale $1/n$ (Lemma~\ref{pf:lem:cover},
cited from \cite[Lem.~5.3]{CJLZ2022nonparametric}), and $\mathbb H^{\uch}_n\le\mathbb H_n$
its $\Ucl$ analogue ($D$ replaced by $d_y$). Set $\Lambda_n:=3(K_n^2+d_y)^{1/2}\bar w$ and $\Theta_n:=136(K_n^2+K_\star^2d_y)\bar w$, and define the statistical-error bounds
\begin{equation*}
  \mathcal S_n \;:=\; \frac{3\,\Lambda_n + \Theta_n\bigl(\mathbb H_n + 1\bigr)}{n}, \qquad \mathcal S^{\uch}_n \;:=\; \frac{3\,\Lambda_n + \Theta_n\bigl(\mathbb H^{\uch}_n + 1\bigr)}{n},
\end{equation*}
and, for the shared Monte Carlo panel of size $m \ge 1$, with
$\mathbb H_m$, $\mathbb H^{\uch}_m$ the same entropies at scale $1/m$,
\begin{equation*}
  \mathcal S^{\mathrm{mc}}_{m} \;:=\; \frac{2\,\sigma_{T_0}^{-2}\bigl(K_n^{2}+4\,d_y\log m\bigr)}{\sqrt{2m}} \bigl(\sqrt{\mathbb H_{m}}+1\bigr) + \frac{4\,\sigma_{T_0}^{-2}\bigl(K_n+2\sqrt{d_y\log m}\bigr)}{m} +\frac{4\,d_y^{3/2}\bigl(K_n^{2}+2\bigr)\,\bar w}{m},
\end{equation*}
with $\mathcal S^{\mathrm{mc},\uch}_{m}$ the same expression at $\mathbb H^{\uch}_m$.

\paragraph{Set-up and notation.}
The data are the $n$ i.i.d.\ covariate--response pairs
\begin{equation}
\label{pf:eq:popdef}
  \mathcal D = \{V_i\}_{i=1}^{n},
  \qquad
  V_i = (X_i, Y_i) \;\sim\; \pi \;:=\; P_X \otimes p_0(\cdot\mid\cdot),
\end{equation}
$X_i \in [-1,1]^{d_x}$, $Y_i \in [-1,1]^{d_y}$, and the shared Monte Carlo panel
$\mathcal T = \{t_j\}_{j=1}^{m}$, $t_j \overset{\mathrm{iid}}{\sim} \mathcal U[T_0,T]$,
$\mathcal Z = \{Z_j\}_{j=1}^{m}$, $Z_j \overset{\mathrm{iid}}{\sim} \gamma_{d_y}$, with
$\mathcal T, \mathcal Z, \mathcal D$ jointly independent. For $y_0\in[-1,1]^{d_y}$ abbreviate the noising channel
$Y^{y_0}_t := \alpha_t y_0 + \sigma_t Z$, $Z \sim \gamma_{d_y} = \mathcal N(0, I_{d_y})$, and
write, for a class member $\varepsilon \in \Ccl$ (evaluated as $\varepsilon(y,t\mid x)$) and
a data point $v = (x, y_0)$, the integrated and Monte Carlo losses
\begin{align}
  \ell_\varepsilon(v) \; &:=\; \frac{1}{T-T_0}\int_{T_0}^{T} \sigma_t^{-2}\, \E_{Z}\bigl\|\varepsilon\bigl(Y^{y_0}_t, t \bigm| x\bigr) - Z\bigr\|^2 \diff t \;=\; \E_{t,Z}\bigl[h_\varepsilon(t, Z; v)\bigr],
  \label{pf:eq:lossdef} \\
  \widehat\ell_\varepsilon(v) \; &:=\; \frac{1}{m}\sum_{j=1}^{m} h_\varepsilon(t_j, Z_j; v), \qquad h_\varepsilon(t, z; v) := \sigma_t^{-2}\, \bigl\|\varepsilon\bigl(\alpha_t y_0 + \sigma_t z,\, t \bigm| x\bigr) - z\bigr\|^2 ,
  \label{pf:eq:mc-loss}
\end{align}
and the three risks
\begin{equation}
\label{pf:eq:riskdef}
  \Lc(\varepsilon) := \E_{V \sim \pi}\bigl[\ell_\varepsilon(V)\bigr],
  \qquad
  \overline{\mathcal L}_{\mathcal D,\cch}(\varepsilon)
  := \frac1n \sum_{i=1}^{n} \ell_\varepsilon(V_i),
  \qquad
  \widehat{\mathcal L}_{\mathcal D,\mathcal T,\mathcal Z,\cch}(\varepsilon)
  := \frac1n \sum_{i=1}^{n} \widehat\ell_\varepsilon(V_i)
\end{equation}
(population, exact empirical, and Monte Carlo empirical risk). Their unconditional analogues replace $v=(x,y_0)$ by $y_0$ and use $\varepsilon\in\Ucl$. The Monte Carlo empirical risk is the objective in \eqref{eq:dsm-c}.
Since $t$ is uniform on $[T_0,T]$,
$\E_{t \sim \mathcal U[T_0,T]}\bigl[g(t)\bigr]
 = \frac{1}{T-T_0}\int_{T_0}^{T} g(t)\diff t$. Hence, for every fixed $\varepsilon$ and $v$,
\begin{equation}
\label{pf:eq:mc-unbiased}
  \E_{\mathcal T,\mathcal Z}\bigl[\widehat\ell_\varepsilon(v)\bigr]
  = \ell_\varepsilon(v),
  \qquad\text{hence}\qquad
  \E_{\mathcal D,\mathcal T,\mathcal Z}
  \bigl[\widehat{\mathcal L}_{\mathcal D,\mathcal T,\mathcal Z,\cch}(\varepsilon)\bigr]
  = \Lc(\varepsilon)
\end{equation}
We apply this identity to the deterministic approximant in \eqref{eq:approx-c}. Lemma~\ref{pf:lem:mc} bounds the Monte Carlo error at the fitted network. The trained
conditional predictor is the Monte Carlo empirical risk minimiser of \eqref{eq:dsm-c},
\begin{equation}
\label{pf:eq:erm}
  \ehat(\cdot,\cdot\mid\cdot) \in
  \arg\min_{\varepsilon \in \Ccl}
  \widehat{\mathcal L}_{\mathcal D,\mathcal T,\mathcal Z,\cch}(\varepsilon) .
\end{equation}
Measurable ERM selections exist by compactness of the bounded parameter sets and continuity of the loss. The integrand of \eqref{pf:eq:lossdef} is jointly measurable and
non-negative, so $\ell_\varepsilon(v)$ is well defined in $[0,\infty]$ by Tonelli's theorem, and
finite on $\Ccl$ by \eqref{pf:eq:lossenv} below; suprema over $\Ccl$ are measurable by the
pointwise separability recorded in Lemma~\ref{pf:lem:cover}. Throughout this appendix
$0 < T_0 \le 1 \le T$ (the standing horizon convention of \S\ref{sec:conv:assumptions}).

\paragraph{Denoising regression and the excess-risk identity.}
Fix $t \in [T_0,T]$. Under the joint law of
$(V, Z) \sim \pi \otimes \gamma_{d_y}$ set $Y_t := \alpha_t Y_0 + \sigma_t Z$; the inner
minimisation of the population risk is, over $u \in \R^{d_y}$ and for each value of the
conditioning pair,
\begin{equation}
\label{pf:eq:proj}
  \arg\min_{u}\,\E\bigl[\|u - Z\|^2 \,\big|\, Y_t = y,\, X = x\bigr]
  = \E[Z \mid Y_t = y,\, X = x] = \varepsilon^{\star}(y, t\mid x),
\end{equation}
the conditional predictor of \eqref{eq:star-def-c}. Conditioning only on $Y_t=y$ gives \eqref{eq:star-def-u}. The projection identity follows because
$\E\bigl[\|u-Z\|^2 \mid \cdot\bigr] = \|u - \E[Z \mid \cdot]\|^2 +
\E\bigl[\|Z - \E[Z\mid \cdot]\|^2 \mid \cdot\bigr]$ is minimised at the conditional mean. Thus the
population minimiser of $\Lc$ over all measurable functions is
$\varepsilon^{\star}(\cdot,\cdot\mid\cdot)$. The
score follows from the Gaussian convolution
$p_t(y \mid x) = \int \phi(y;\alpha_t y_0,\sigma_t^2 I_{d_y})\,p_0(y_0 \mid x)\diff y_0$:
the compact support and smooth Gaussian kernel justify differentiation under the integral by dominated convergence. Since $\nabla_y\phi=\sigma_t^{-2}(\alpha_t y_0-y)\phi$, we obtain
\begin{align}
  \nabla_y\log p_t(y \mid x) &= \frac{\nabla_y p_t(y \mid x)}{p_t(y \mid x)} \notag \\
   &= \sigma_t^{-2}\bigl(\alpha_t\,\E[Y_0\mid Y_t = y, X = x] - y\bigr) = -\sigma_t^{-1}\,\E[Z\mid Y_t = y, X = x],
  \label{pf:eq:tweedie1}
\end{align}
using $Z = (Y_t - \alpha_t Y_0)/\sigma_t$; this is \eqref{eq:score-eps} (and the identical
computation for the marginal $p_t(y) = \int p_t(y\mid x)\diff P_X(x)$ gives
$\nabla_y\log p_t(y) = -\sigma_t^{-1}\varepsilon^{\star}(y,t)$). So
$\score^{\star} = -\sigma_t^{-1}\varepsilon^{\star}$, the denoising estimator
$\hat\score := -\sigma_t^{-1}\ehat$ targets $\score^{\star}$, and,
pointwise,
\begin{equation}
\label{pf:eq:score-eps-id}
  \bigl\|\hat\score - \score^{\star}\bigr\|^2
  = \sigma_t^{-2}\,\bigl\|\ehat - \varepsilon^{\star}\bigr\|^2 .
\end{equation}
Integrating \eqref{pf:eq:score-eps-id} against the joint $(X,Y_t)$-law of
\eqref{eq:eps-err-def-c} and over $t$ gives
\begin{equation}
\label{pf:eq:E-is-score}
  \mathcal E_{\cch}^2(\ehat)
  = \int_{T_0}^{T}\sigma_t^{-2}\,
    \E_{(X,Y_t)}\bigl\|\ehat - \varepsilon^{\star}\bigr\|^2(Y_t,t\mid X)\diff t
  = \int_{T_0}^{T}\E_{(X,Y_t)}
    \bigl\|\hat\score - \score^{\star}\bigr\|^2(Y_t,t\mid X)\diff t .
\end{equation}
Thus $\mathcal E_{\cch}^2$ is the integrated squared score error under the joint law of $(X,Y_t)$.

The forward noising map sends $\pi\otimes\gamma_{d_y}$ to the joint law of $(X,Y_t)$. Thus, for measurable $g\ge0$,
\begin{equation}
\label{pf:eq:push}
  \E_{V \sim \pi}\,\E_{Z}\bigl[g\bigl(\alpha_t Y_0 + \sigma_t Z,\, X\bigr)\bigr]
  \;=\; \E_X\,\E_{Y_t \sim p_t(\cdot\mid X)}\bigl[g(Y_t, X)\bigr]
  \;=\; \E_{(X,Y_t)}\bigl[g(Y_t, X)\bigr] .
\end{equation}
The excess risk satisfies the following Pythagoras identity.

\begin{lemma}
\label{pf:lem:pythag}
Let Assumption~\ref{asm:density} hold and let $\varepsilon(\cdot,\cdot\mid\cdot)$ be
measurable with $\Lc(\varepsilon) < \infty$. Then
\begin{equation}
\label{pf:eq:pythag}
  \Lc(\varepsilon) - \Lc(\varepsilon^{\star})
  \;=\; \frac{1}{T-T_0}\int_{T_0}^{T}\sigma_t^{-2}\,\E_{(X,Y_t)}
        \bigl\|\varepsilon - \varepsilon^{\star}\bigr\|^2\diff t
  \;=\; \frac{\mathcal E^2_{\cch}(\varepsilon)}{T-T_0} \;\ge\; 0 .
\end{equation}
In particular $\Lc(\varepsilon^{\star}) \le d_y\,\bar w < \infty$ with
$\bar w = w(T_0,T)/(T-T_0)$ the averaged window mass defined in
\eqref{pf:eq:wdef} below (bounded via Lemma~\ref{pf:lem:sigma}(b)), and the
population excess loss
$\ell(\varepsilon, v) := \ell_\varepsilon(v) - \ell_{\varepsilon^{\star}}(v)$ satisfies
$\E_{V\sim\pi}\bigl[\ell(\varepsilon,V)\bigr] = \mathcal E^2_{\cch}(\varepsilon)/(T-T_0)$.

\end{lemma}

\begin{proof}
For a.e.\ $t$, the finite-risk assumption and $\E\|Z\|^2=d_y$ give
$\varepsilon(Y_t,t\mid X)\in L^2$. The conditional mean
$\varepsilon^\star(Y_t,t\mid X)=\E[Z\mid Y_t,X]$ is the $L^2$ projection of $Z$,
so its residual is orthogonal to
$\varepsilon(Y_t,t\mid X)-\varepsilon^\star(Y_t,t\mid X)$. Hence
\begin{equation}
\label{pf:eq:pythag-t}
  \E\|\varepsilon(Y_t,t\mid X)-Z\|^2
  =\E\|\varepsilon(Y_t,t\mid X)-\varepsilon^\star(Y_t,t\mid X)\|^2
    +\E\|\varepsilon^\star(Y_t,t\mid X)-Z\|^2.
\end{equation}
Multiply by $\sigma_t^{-2}/(T-T_0)$ and integrate. Tonelli applies to each
nonnegative term; the assumed finite risk makes the resulting subtraction
well defined. The push-forward identity \eqref{pf:eq:push} then gives
\eqref{pf:eq:pythag}. Projection also gives
$\E\|\varepsilon^\star(Y_t,t\mid X)-Z\|^2\le d_y$, and thus
$\Lc(\varepsilon^\star)\le d_y\bar w$. The final assertion follows from the
definition of $\ell(\varepsilon,v)$.
\end{proof}

\paragraph{Window integrals and envelopes.}
All constants of the statistical analysis are expressed through the window mass and its
time average,
\begin{equation}
\label{pf:eq:wdef}
  w \;=\; w(T_0,T) \;:=\; \int_{T_0}^{T}\sigma_t^{-2}\,\diff t,
  \qquad
  \bar w \;:=\; \frac{w(T_0,T)}{T - T_0}
  \;\in\; \bigl[1,\; \sigma_{T_0}^{-2}\bigr]
\end{equation}
($\bar w \ge 1$ because $\sigma_t^{-2} \ge 1$; $\bar w \le \sigma_{T_0}^{-2}$ because
$t \mapsto \sigma_t^{-2}$ is decreasing), which the next lemma controls in closed form.

\begin{lemma}
\label{pf:lem:sigma}
For the OU scales $\alpha_t = e^{-t}$, $\sigma_t^2 = 1 - e^{-2t}$ of \eqref{eq:ou-scales}:
\begin{enumerate}[label=\textup{(\alph*)}, leftmargin=1.6em, itemsep=0.2em, topsep=0.2em]
\item for every $t > 0$,
$\displaystyle \tfrac23\min\{t,\, 1\} \;\le\; \sigma_t^{2} \;\le\; \min\{2t,\, 1\}$;
\item $w(T_0,T) = \tfrac12\log\bigl((e^{2T}-1)/(e^{2T_0}-1)\bigr)$ exactly, and if
$0 < T_0 \le 1 \le T$ then
$\displaystyle w(T_0,T) \;\le\; C_w\bigl(\log(1/T_0) + T\bigr)$ with
$C_w := \tfrac32$, and
$\displaystyle \sigma_{T_0}^{-2} \;\le\; \tfrac32\,T_0^{-1}$.
\end{enumerate}
\end{lemma}

\begin{proof}
(a) The map $t \mapsto 1 - e^{-2t}$ is concave with value $0$ at $0$ and
$1 - e^{-2}$ at $1$, hence lies above its chord on $[0,1]$:
$1 - e^{-2t} \ge (1 - e^{-2})\,t \ge \tfrac23 t$ for $t \le 1$; for $t > 1$,
$1 - e^{-2t} \ge 1 - e^{-2} \ge \tfrac23$. Both cases combine to
$\sigma_t^2 \ge \tfrac23\min\{t, 1\}$. The upper bound is $1 - e^{-u} \le u$ at $u = 2t$,
together with $\sigma_t^2 \le 1$.

(b) The exact formula is the antiderivative
$\frac{\diff}{\diff t}\,\tfrac12\log(e^{2t}-1) = e^{2t}/(e^{2t}-1) = \sigma_t^{-2}$. For the
bound, (a) gives $\sigma_t^{-2} \le \tfrac32\max\{t^{-1},\, 1\}$, so
\begin{align*}
  w(T_0,T)
  \;\le\; \tfrac32\int_{T_0}^{1}\frac{\diff t}{t} + \tfrac32\,(T - 1)
  \;=\; \tfrac32\log\frac1{T_0} + \tfrac32\,(T-1)
  \;\le\; C_w\bigl(\log(1/T_0) + T\bigr),
\end{align*}
with $C_w = \tfrac32$ (valid since $T_0 \le 1 \le T$); and
$\sigma_{T_0}^{-2} \le \tfrac32\max\{T_0^{-1}, 1\} = \tfrac32\,T_0^{-1}$ using $T_0 \le 1$.

\end{proof}

\begin{lemma}
\label{pf:lem:env}
Let Assumption~\ref{asm:density} hold, $t \in (0,T]$, and recall
$\rho = C_u/C_l$. Then, for every $y \in \R^{d_y}$, every $x \in [-1,1]^{d_x}$, and every
coordinate $i$,
\begin{equation}
\label{pf:eq:env-coord}
  \bigl|\varepsilon^{\star}_{i}(y,t\mid x)\bigr|
  \;=\; \bigl|\E[Z_i \mid Y_t = y,\, X = x]\bigr|
  \;\le\; \rho\,\Bigl(4 + \frac{(|y_i| - \alpha_t)_+}{\sigma_t}\Bigr),
\end{equation}
and the same bound holds for the unconditional predictor
$\varepsilon^{\star}_{i}(y,t) = \E[Z_i \mid Y_t = y]$. Along the noising channel of any
response point $y_0 \in [-1,1]^{d_y}$,
\begin{align}
  \E_{Z}\bigl\|\varepsilon^{\star}\bigl(\alpha_t y_0 + \sigma_t Z,\, t \bigm| x\bigr)\bigr\|^2 \; &\le\; K_\star^2\, d_y \quad\text{and} \notag \\
  \E_{Z}\bigl\|\varepsilon^{\star}\bigl(\alpha_t y_0 + \sigma_t Z,\, t\bigr)\bigr\|^2 \; &\le\; K_\star^2\, d_y, \qquad K_\star := 5\,\rho .
  \label{pf:eq:env-channel}
\end{align}
\end{lemma}

\begin{proof}
For either channel, let $q_0$ denote respectively $p_0(\cdot\mid x)$ at an arbitrary
fixed $x$ or the marginal density $p_0$; all conditional-channel bounds below are
uniform in $x$. Both densities obey the two-sided bound
$C_l \le q_0 \le C_u$ on $[-1,1]^{d_y}$ (Assumption~\ref{asm:density}; for the
marginal, average the mixture $p_0 = \int p_0(\cdot\mid x)\,\diff P_X(x)$ over
$P_X$). Fix $y$. Conditionally on the available information
($\{Y_t = y, X = x\}$ resp.\ $\{Y_t = y\}$) the noise is the deterministic function
$Z = (y - \alpha_t Y_0)/\sigma_t$ of $Y_0$, and the change of variables
$y_0 = (y - \sigma_t z)/\alpha_t$ (constant Jacobian, which cancels) shows that the conditional
law of $Z$ has density proportional to
\begin{equation*}
  z \;\longmapsto\; e^{-\norm z^2/2}\;
  q_0\Bigl(\frac{y - \sigma_t z}{\alpha_t}\Bigr)\,
  \mathbf 1\Bigl\{\frac{y - \sigma_t z}{\alpha_t} \in [-1,1]^{d_y}\Bigr\},
\end{equation*}
whose support constraint is the product region
$R := \prod_{i=1}^{d_y} I_i$, $I_i := \bigl[\tfrac{y_i - \alpha_t}{\sigma_t},\,
\tfrac{y_i + \alpha_t}{\sigma_t}\bigr]$, an interval of length $2\alpha_t/\sigma_t$. Let $\varrho$
be the standard Gaussian conditioned on $R$; it is a product measure, whose $i$-th marginal is
the one-dimensional standard Gaussian truncated to $I_i$. Since
$C_l \le q_0 \le C_u$ on the box,
\begin{align*}
  \bigl|\E[Z_i \mid Y_t = y,\, \cdot\,]\bigr|
  \;&=\; \frac{\bigl|\int_{R} z_i\, q_0\bigl(\tfrac{y-\sigma_t z}{\alpha_t}\bigr)\,
        e^{-\norm z^2/2}\diff z\bigr|}
       {\int_{R} q_0\bigl(\tfrac{y-\sigma_t z}{\alpha_t}\bigr)\,
        e^{-\norm z^2/2}\diff z}
  \;\le\; \frac{C_u \int_{R} |z_i|\, e^{-\norm z^2/2}\diff z}
       {C_l \int_{R} e^{-\norm z^2/2}\diff z}
  \;=\; \rho\;\E_{\varrho}|Z_i| ,
\end{align*}
and by the product structure $\E_\varrho|Z_i|$ is a one-dimensional truncated-Gaussian first
absolute moment on $I_i = [a_i, b_i]$, $b_i - a_i = 2\alpha_t/\sigma_t$. We claim
\begin{equation}
\label{pf:eq:trunc}
  \E_\varrho|Z_i| \;\le\; 4 + \frac{(|y_i| - \alpha_t)_+}{\sigma_t} .
\end{equation}
Case $0 \in I_i$ (i.e.\ $|y_i| \le \alpha_t$; the right-hand side of \eqref{pf:eq:trunc}
is $4$). If $\alpha_t \ge \sigma_t$: at least one of $[0, b_i]$, $[a_i, 0]$ has length
$\ge \alpha_t/\sigma_t \ge 1$, so $I_i \supseteq [0,1]$ or $[-1,0]$ and
$\gamma_1(I_i) \ge \Phi(1) - \Phi(0) > \tfrac14$, while
$\int_{I_i}|z|\,\gamma_1(\diff z) \le \E|N(0,1)| = \sqrt{2/\pi} < 1$; the ratio is below $4$. If
$\alpha_t < \sigma_t$: then $|a_i|, |b_i| \le (|y_i| + \alpha_t)/\sigma_t
\le 2\alpha_t/\sigma_t =: c < 2$, so $I_i \subseteq [-c, c]$, and for any interval
$J \subseteq [-c,c]$ one has $\int_J |z|\gamma_1 \le c\,\gamma_1(J)$; the ratio is at most
$c \le 4$. Case $0 \notin I_i$, say $a_i > 0$ (the case $b_i < 0$ is symmetric): here
$a_i = (y_i - \alpha_t)/\sigma_t = (|y_i| - \alpha_t)_+/\sigma_t$, upper truncation only lowers
the mean --- $b \mapsto \E[Z_i \mid a_i \le Z_i \le b]$ is nondecreasing, since its derivative
in $b$ is $\phi(b)\bigl(b - \E[Z_i \mid a_i \le Z_i \le b]\bigr)/\gamma_1([a_i,b]) \ge 0$, and
its $b \to \infty$ limit is $\E[Z_i \mid Z_i \ge a_i]$ --- and Mills' ratio gives
\begin{equation*}
  \E_\varrho|Z_i| \;=\; \E[\,Z_i \mid a_i \le Z_i \le b_i\,]
  \;\le\; \E[\,Z_i \mid Z_i \ge a_i\,]
  \;=\; \frac{\phi(a_i)}{1 - \Phi(a_i)}
  \;\le\; a_i + 3 ,
\end{equation*}
For the last inequality, consider two cases: for $a_i \ge \tfrac13$, the Gaussian tail bound
$1 - \Phi(a) \ge a\,\phi(a)/(1+a^2)$ gives $\phi(a_i)/(1-\Phi(a_i)) \le a_i + 1/a_i \le
a_i + 3$; for $a_i \in (0, \tfrac13)$, monotonicity of the numerator and the denominator
separately gives $\phi(a_i)/(1-\Phi(a_i)) \le \phi(0)/(1-\Phi(1)) < 2.6 \le a_i + 3$
(the denominator is evaluated at the endpoint $1$, which is valid since
$a_i \le \tfrac13 < 1$).
This proves \eqref{pf:eq:trunc}, hence \eqref{pf:eq:env-coord}. On the channel
$y = \alpha_t y_0 + \sigma_t Z$ with $\norm {y_0}_\infty \le 1$,
$(|y_i| - \alpha_t)_+ \le (\alpha_t|y_{0,i}| + \sigma_t|Z_i| - \alpha_t)_+ \le \sigma_t|Z_i|$, so
\eqref{pf:eq:env-coord} gives $|\varepsilon^{\star}_{i}| \le \rho(4 + |Z_i|)$ for either
predictor and
\begin{equation*}
  \E_Z\bigl\|\varepsilon^{\star}(\alpha_t y_0 + \sigma_t Z, t \mid x)\bigr\|^2
  \;\le\; \rho^2 \sum_{i=1}^{d_y}\E\bigl(4 + |Z_i|\bigr)^2
  \;\le\; 25\,\rho^2\,d_y,
\end{equation*}
where $(\E(4+|Z_i|)^2)^{1/2}\le4+(\E Z_i^2)^{1/2}=5$.
This proves \eqref{pf:eq:env-channel}. 
\end{proof}

\begin{lemma}
\label{pf:lem:cover}
For the class $\Ccl$ of \eqref{eq:classNN} and every $\delta \in (0,1]$, the
internal $\delta$-covering number in the sup-norm over
$\R^{d_y} \times [T_0,T] \times [-1,1]^{d_x}$ obeys
\begin{align}
  \log\mathcal N_\delta \; &\lesssim\; J L \log\Bigl( \frac{L M \varkappa\,(1 \vee C_0\sqrt{\log\calM} \vee T)}{\delta}\Bigr) \notag \\
   &\lesssim\; \calM^{D}\log^{13}\!\calM\, \Bigl(\log^4\calM + D\log\calM + \log\frac1\delta + \log(1\vee T)\Bigr) ,
  \label{pf:eq:cover}
\end{align}
with an absolute implied constant. In particular
$\log\mathcal N_{1/q} \le \mathbb H_q := C_{\mathcal N}\,\calM^{D}\log^{13}\!\calM\,
(\log^4\calM + D\log\calM + \log q + \log(1\vee T))$ for every integer $q \ge 1$,
with $C_{\mathcal N}$ an absolute constant. The class $\Ucl$ of
\eqref{eq:classNN-u} obeys the same displays with $D$ replaced by $d_y$ in both the
exponent and the bracket (input dimension
$d_y + 1$, sparsity $J^{\uch} = C_3\calM^{d_y}\log^9\calM$); write
$\mathbb H^{\uch}_q$ for the resulting entropy bound, so
$\mathbb H^{\uch}_q \le \mathbb H_q$.
\end{lemma}

\begin{proof}
By the input clipping in \eqref{eq:classNN}, the sup-norm over
$\R^{d_y} \times [T_0,T] \times [-1,1]^{d_x}$ equals the sup-norm over the compact set
$[-C_0\sqrt{\log\calM},\, C_0\sqrt{\log\calM}]^{d_y} \times [T_0,T] \times [-1,1]^{d_x}$, on which
the covering bound of \cite[Lem.~5.3]{CJLZ2022nonparametric} for sparse ReLU
networks applies in the form
$\log\mathcal N_\delta \lesssim J L \log(L M \varkappa B/\delta)$ for a class of
depth $L$, width $M$, sparsity $J$, weight magnitude $\varkappa$, on a compact
input set of radius $B$, with an absolute implied constant. Substituting the
parameters of \eqref{eq:classNN} gives
\[
 JL\le C\calM^D\log^{13}\calM,\qquad
 \log(LM\varkappa B/\delta)
 \le C\bigl(\log^4\calM+D\log\calM+\log(1/\delta)+\log(1\vee T)\bigr).
\]
Here $B=1\vee C_0\sqrt{\log\calM}\vee T$, and $C$ is independent of $D$.
The term $D\log\calM$ comes from $\log M$ and must be retained for this
independence. This proves \eqref{pf:eq:cover}; substituting the architecture
in \eqref{eq:classNN-u} gives the bound with $D$ replaced by $d_y$.
To obtain an internal cover, apply the cited bound at radius $\delta/2$. For every external
$\delta/2$-ball that intersects the class, choose one class element in that
ball. The triangle inequality shows that these choices form an internal
$\delta$-cover, changing only the absolute constant in \eqref{pf:eq:cover}.
Finally, for each of the
finitely many sparsity patterns, the network map is continuous from its bounded
finite-dimensional parameter set into the sup-norm space on the compact input set.
Its image, and every metric subspace such as the output-bounded class used here, is
separable. Hence the empirical-process suprema below have measurable separable versions.

\end{proof}

The class bound and $\E\|Z\|^2=d_y$ give
\begin{equation}
\label{pf:eq:lossenv}
  0\le\ell_\varepsilon(v)\le2(K_n^2+d_y)\bar w,
  \qquad \varepsilon\in\Ccl,\quad v\in\operatorname{supp}\pi.
\end{equation}
Conditional Jensen gives
\begin{equation}
\label{pf:eq:starmoment}
  \E_{(X,Y_t)}\|\varepsilon^\star(Y_t,t\mid X)\|^2
  =\E\|\E[Z\mid Y_t,X]\|^2\le d_y.
\end{equation}
Consequently, for either regression,
\begin{equation}
\label{pf:eq:Efinite}
  \mathcal E^2_{\cch}(\varepsilon)\le2(K_n^2+d_y)w<\infty,
  \qquad \varepsilon\in\Ccl,
\end{equation}
with the corresponding bound for $\mathcal E^2_{\uch}$ on $\Ucl$.
For the excess loss, difference of squares and Cauchy--Schwarz with respect to
$\sigma_t^{-2}\diff t\otimes\gamma_{d_y}/(T-T_0)$ give
\begin{align}
  |\ell(\varepsilon,v)|
  &\le\Bigl(\frac1{T-T_0}\int_{T_0}^T\sigma_t^{-2}
        \E_Z\|\varepsilon-\varepsilon^\star\|^2\diff t\Bigr)^{1/2}
       \Bigl(\frac1{T-T_0}\int_{T_0}^T\sigma_t^{-2}
        \E_Z\|\varepsilon+\varepsilon^\star-2Z\|^2\diff t\Bigr)^{1/2}\notag\\
  &\le\sqrt{30}(K_n^2+K_\star^2d_y)\bar w\le B_n,
\label{pf:eq:excessenv}
\end{align}
where the functions inside both integrals are evaluated at
$(Y_t^{y_0},t\mid x)$, and
\begin{equation}
\label{pf:eq:Bn}
 B_n:=6(K_n^2+K_\star^2d_y)\bar w.
\end{equation}
Indeed, the class bound, \eqref{pf:eq:env-channel}, and $K_\star\ge1$ give
\begin{align}
 \frac1{T-T_0}\int_{T_0}^T\sigma_t^{-2}
       \E_Z\|\varepsilon-\varepsilon^\star\|^2\diff t
 &\le2(K_n^2+K_\star^2d_y)\bar w,
 \label{pf:eq:factor1}\\
 \frac1{T-T_0}\int_{T_0}^T\sigma_t^{-2}
       \E_Z\|\varepsilon+\varepsilon^\star-2Z\|^2\diff t
 &\le15(K_n^2+K_\star^2d_y)\bar w.
 \label{pf:eq:factor2}
\end{align}
The second estimate uses $\|a+b+c\|^2\le3(\|a\|^2+\|b\|^2+\|c\|^2)$
with $c=-2Z$. These bounds hold uniformly over $v\in\operatorname{supp}\pi$.

\paragraph{Lipschitz continuity of the loss.}
For $\varepsilon_1,\varepsilon_2\in\Ccl$, the same difference-of-squares
factorisation and Cauchy--Schwarz give
\begin{align}
 |\ell_{\varepsilon_1}(v)-\ell_{\varepsilon_2}(v)|
 &\le\|\varepsilon_1-\varepsilon_2\|_\infty
   \frac1{T-T_0}\int_{T_0}^T\sigma_t^{-2}
     \bigl(\E_Z\|\varepsilon_1+\varepsilon_2-2Z\|^2\bigr)^{1/2}\diff t\notag\\
 &\le2\sqrt2(K_n^2+d_y)^{1/2}\bar w\,
     \|\varepsilon_1-\varepsilon_2\|_\infty
 \le\Lambda_n\|\varepsilon_1-\varepsilon_2\|_\infty,
 \label{pf:eq:liploss}
\end{align}
where $\|\varepsilon_1+\varepsilon_2\|\le2K_n$ and
$\E_Z\|Z\|^2=d_y$. Here the sup-norm is that of Lemma~\ref{pf:lem:cover}, and
\begin{equation}
\label{pf:eq:Lambdan}
 \Lambda_n:=3(K_n^2+d_y)^{1/2}\bar w.
\end{equation}
The reference loss cancels when two excess losses are subtracted, so
\eqref{pf:eq:liploss} also holds for the excess loss. The definition
\eqref{pf:eq:Gdef} therefore gives
\begin{equation}
\label{pf:eq:Glip}
 |\mathcal G(\varepsilon_1,v)-\mathcal G(\varepsilon_2,v)|
 \le3\Lambda_n\|\varepsilon_1-\varepsilon_2\|_\infty.
\end{equation}

\paragraph{Variance bound.}
The variance-offset bound below follows by combining Cauchy--Schwarz in \eqref{pf:eq:excessenv} with the push-forward identity \eqref{pf:eq:push} and Lemma~\ref{pf:lem:pythag}.

\begin{lemma}
\label{pf:lem:varoffset}
Let Assumptions~\ref{asm:density} and~\ref{asm:class} hold. Then for every
$\varepsilon \in \Ccl$,
\begin{align}
  \E_{V \sim \pi}\bigl[\ell(\varepsilon, V)^2\bigr] \; &\le\; C_V^2\;\E_{V \sim \pi}\bigl[\ell(\varepsilon, V)\bigr] \;=\; C_V^2\,\bigl(\Lc(\varepsilon) - \Lc(\varepsilon^{\star})\bigr),  \notag \\
  C_V^2 \; &:=\; 15\bigl(K_n^2 + K_\star^2 d_y\bigr)\, \bar w .
  \label{pf:eq:varoffset}
\end{align}
In particular $\Var\bigl(\ell(\varepsilon,V)\bigr) \le C_V^2\,\E\bigl[\ell(\varepsilon,V)\bigr]$
and $\E\bigl[\ell(\varepsilon,V)\bigr] \ge \Var\bigl(\ell(\varepsilon,V)\bigr)/C_V^2 \ge 0$.
\end{lemma}

\begin{proof}
Square the Cauchy--Schwarz estimate in \eqref{pf:eq:excessenv} and apply
\eqref{pf:eq:factor2} to its second factor. For every
$v=(x,y_0)\in\operatorname{supp}\pi$,
\begin{equation}
\label{pf:eq:varoffset-2}
 \ell(\varepsilon,v)^2
 \le\frac{C_V^2}{T-T_0}\int_{T_0}^T\sigma_t^{-2}
    \E_Z\|\varepsilon-\varepsilon^\star\|^2(Y_t^{y_0},t\mid x)\diff t.
\end{equation}
Average over $V$. By Tonelli, \eqref{pf:eq:push}, and
\eqref{pf:eq:pythag}, the expectation of the integral divided by $T-T_0$
is $\Lc(\varepsilon)-\Lc(\varepsilon^\star)$. This proves
\eqref{pf:eq:varoffset}; the variance bound follows from
$\Var(\ell)\le\E\ell^2$.
\end{proof}

\paragraph{First statistical term.}
Applying Bernstein's inequality \cite[Cor.~2.11]{boucheron2013concentration} to the centered variables $\mu-\xi_i$ gives the following one-sided bound.

\begin{lemma}
\label{pf:lem:bernstein}
Let $\xi, \xi_1, \dots, \xi_n$ be i.i.d.\ real random variables with mean $\mu$, variance
$V^2$, and $|\xi - \mu| \le M$ almost surely. Then for every $\psi > 0$,
\begin{equation}
\label{pf:eq:bernstein}
  \Prob\Bigl(\mu - \frac1n\sum_{i=1}^{n}\xi_i > \psi\Bigr)
  \;\le\; \exp\Bigl(-\,\frac{n\psi^2}{2V^2 + \tfrac23 M\psi}\Bigr).
\end{equation}
\end{lemma}

Let $\mathcal D' = \{V_i'\}_{i=1}^{n}$ be an independent copy of the data sample. Define
the offset functional
\begin{equation}
\label{pf:eq:Gdef}
  \mathcal G(\varepsilon, v)
  \;:=\; \E_{V' \sim \pi}\bigl[\ell(\varepsilon, V')\bigr] \;-\; 2\,\ell(\varepsilon, v),
  \qquad \varepsilon \in \Ccl .
\end{equation}
Evaluating $\mathcal G$ at the fitted network and averaging over the sample reproduces the offset
risk exactly:
\begin{align}
  \frac1n\sum_{i=1}^{n} \mathcal G(\ehat, V_i) \; &=\; \E_{\mathcal D'}\Bigl[\frac1n\sum_{i=1}^{n}\ell(\ehat, V_i')\Bigr] \;-\; \frac2n\sum_{i=1}^{n}\ell(\ehat, V_i) \notag \\
   &=\; \bigl(\Lc(\ehat) - \Lc(\varepsilon^{\star})\bigr) \;-\; 2\,\bigl(\overline{\mathcal L}_{\mathcal D,\cch}(\ehat) - \overline{\mathcal L}_{\mathcal D,\cch}(\varepsilon^{\star})\bigr),
  \label{pf:eq:Gident}
\end{align}
and, taking the expectation over $(\mathcal D, \mathcal T, \mathcal Z)$ and using
$\E\bigl[\overline{\mathcal L}_{\mathcal D,\cch}(\varepsilon^{\star})\bigr] =
\Lc(\varepsilon^{\star})$ ($\varepsilon^{\star}$ is a fixed function),
\begin{equation}
\label{pf:eq:Gident2}
  \E\Bigl[\frac1n\sum_{i=1}^{n} \mathcal G(\ehat, V_i)\Bigr]
  \;=\; \E\Bigl[\Lc(\ehat)
   - 2\,\overline{\mathcal L}_{\mathcal D,\cch}(\ehat)
   + \Lc(\varepsilon^{\star})\Bigr]
  \;=\; \E\,\mathrm{I}_{\cch} ,
\end{equation}
the first statistical term of the oracle decomposition \eqref{pf:eq:excess-decomp} below. The inclusion $\ehat\in\Ccl$ bounds the fitted-network functional by $\sup_{\varepsilon\in\Ccl}\frac1n\sum_i\mathcal G(\varepsilon,V_i)$, a measurable function of $\mathcal D$ by Lemma~\ref{pf:lem:cover}. Let
$\mathcal C_\delta \subseteq \Ccl$ be a $\delta$-cover of $(\Ccl,
\norm{\cdot}_\infty)$ with centres in $\Ccl$ and minimal cardinality $\mathcal
N_\delta$; by Lemma~\ref{pf:lem:cover}, $\log\mathcal N_\delta \le \mathbb H_{1/\delta}$ for
$\delta \in (0,1]$. For each $\varepsilon \in \Ccl$ fix $\varepsilon_\delta \in
\mathcal C_\delta$ with $\norm{\varepsilon - \varepsilon_\delta}_\infty \le \delta$; then, by
\eqref{pf:eq:Glip}, for every $v$,
\begin{equation}
\label{pf:eq:Gcover}
  \mathcal G(\varepsilon, v) \;\le\; \mathcal G(\varepsilon_\delta, v) + 3\,\Lambda_n\,\delta .
\end{equation}
Now fix a centre $\varepsilon_\delta \in \mathcal C_\delta$ and abbreviate
\begin{align*}
  \mu_\delta &:=\E_V\ell(\varepsilon_\delta,V)\ge0 \quad\text{(Lemma~\ref{pf:lem:pythag})}, \qquad S_\delta:=\frac1n\sum_{i=1}^n\ell(\varepsilon_\delta,V_i), \\
  V_\delta^2 &:=\Var\bigl(\ell(\varepsilon_\delta,V)\bigr) \le C_V^2\mu_\delta \quad\text{(Lemma~\ref{pf:lem:varoffset})}.
\end{align*}
The excess loss at a covering centre obeys
$|\ell(\varepsilon_\delta, V_i)| \le B_n$ almost surely by \eqref{pf:eq:excessenv} (here
$\varepsilon_\delta \in \Ccl$  and
$V_i \in \operatorname{supp}\pi$ a.s.), hence
$|\ell(\varepsilon_\delta, V_i) - \mu_\delta| \le 2B_n$. For every $u > 0$,
\begin{align}
  \Prob\Bigl(\frac1n\sum_{i=1}^{n} \mathcal G(\varepsilon_\delta, V_i) > u\Bigr) \; &=\; \Prob\bigl(\mu_\delta - 2 S_\delta > u\bigr) =\; \Prob\Bigl(\mu_\delta - S_\delta > \frac u2 + \frac{\mu_\delta}2\Bigr) \notag \\
   &\le\; \Prob\Bigl(\mu_\delta - S_\delta > \underbrace{\frac u2 + \frac{V_\delta^2}{2 C_V^2}}_{=:\;\psi}\Bigr) \le\; \exp\Bigl(-\,\frac{n\psi^2}{2V_\delta^2 + \tfrac43 B_n \psi}\Bigr) \notag \\
   &\le\; \exp\Bigl(-\,\frac{n\psi^2}{\bigl(4C_V^2 + \tfrac43 B_n\bigr)\psi}\Bigr) \;=\; \exp\Bigl(-\,\frac{n\psi}{4C_V^2 + \tfrac43 B_n}\Bigr) \notag \\
   &\le\; \exp\Bigl(-\,\frac{n u}{\Theta_n}\Bigr),
  \label{pf:eq:offsetprob}
\end{align}
The inequalities use Lemma~\ref{pf:lem:varoffset}, Bernstein's inequality, and $2V_\delta^2\le4C_V^2\psi$ with $\psi\ge u/2$, where
\begin{equation}
\label{pf:eq:Thetan}
  \Theta_n \;:=\; 8\,C_V^2 + \tfrac83\,B_n
  \;=\; 136\,\bigl(K_n^2 + K_\star^2 d_y\bigr)\, \bar w
\end{equation}
Consequently, for every
$u > 3\Lambda_n\delta$,
\begin{align}
  \Prob\Bigl(\frac1n\sum_{i=1}^{n} \mathcal G(\ehat, V_i) > u\Bigr) \; &\le\; \Prob\Bigl(\sup_{\varepsilon \in \Ccl}\frac1n\sum_{i=1}^{n} \mathcal G(\varepsilon, V_i) > u\Bigr) \le\; \Prob\Bigl(\max_{\varepsilon_\delta \in \mathcal C_\delta} \frac1n\sum_{i=1}^{n} \mathcal G(\varepsilon_\delta, V_i) > u - 3\Lambda_n\delta\Bigr) \notag \\
   &\le\; \mathcal N_\delta \max_{\varepsilon_\delta \in \mathcal C_\delta} \Prob\Bigl(\frac1n\sum_{i=1}^{n} \mathcal G(\varepsilon_\delta, V_i) > u - 3\Lambda_n\delta\Bigr) \notag \\
   &\le\; \mathcal N_\delta\, \exp\Bigl(-\,\frac{n\bigl(u - 3\Lambda_n\delta\bigr)}{\Theta_n}\Bigr) .
  \label{pf:eq:union}
\end{align}
Here the first step uses $\ehat\in\Ccl$, followed by \eqref{pf:eq:Gcover}, the union bound, and \eqref{pf:eq:offsetprob}.
Integrating the tail --- with $a_0 := 3\Lambda_n\delta + \tfrac{\Theta_n}{n}\log\mathcal N_\delta$
--- and using $\E X \le \E[X_+] = \int_0^\infty \Prob(X > u)\diff u$ (valid here: the integral is
finite by \eqref{pf:eq:union}),
\begin{align}
  \E\Bigl[\frac1n\sum_{i=1}^{n} \mathcal G(\ehat, V_i)\Bigr] \; &\le\; \int_0^{\infty} \Prob\Bigl(\frac1n\sum_{i=1}^{n} \mathcal G(\ehat, V_i) > u\Bigr)\diff u \le\; a_0 \;+\; \mathcal N_\delta \int_{a_0}^{\infty} \exp\Bigl(-\,\frac{n\bigl(u - 3\Lambda_n\delta\bigr)}{\Theta_n}\Bigr)\diff u \notag \\
   &=\; a_0 \;+\; \mathcal N_\delta\,\frac{\Theta_n}{n}\, \exp\Bigl(-\,\frac{n\bigl(a_0 - 3\Lambda_n\delta\bigr)}{\Theta_n}\Bigr) \;=\; 3\,\Lambda_n\,\delta \;+\; \frac{\Theta_n}{n}\bigl(\log\mathcal N_\delta + 1\bigr),
  \label{pf:eq:tailint}
\end{align}
Choosing $\delta=1/n$ and applying Lemma~\ref{pf:lem:cover} gives
\begin{equation}
\label{pf:eq:offsetfinal}
  \E\,\mathrm{I}_{\cch}
  \;=\; \E\Bigl[\Lc(\ehat)
   - 2\,\overline{\mathcal L}_{\mathcal D,\cch}(\ehat)
   + \Lc(\varepsilon^{\star})\Bigr]
  \;\le\; \frac{3\,\Lambda_n + \Theta_n\bigl(\mathbb H_n + 1\bigr)}{n}
  \;=:\; \mathcal S_n .
\end{equation}

\paragraph{Monte Carlo error.}
For the fitted network $\ehat$, we bound the gap
$\mathrm{II}_{\cch} := \overline{\mathcal L}_{\mathcal D,\cch}(\ehat)
- \widehat{\mathcal L}_{\mathcal D,\mathcal T,\mathcal Z,\cch}(\ehat)$ uniformly over $\Ccl$. Truncation, a covering argument, and Hoeffding's inequality give the bound
\begin{align}
  \mathcal S^{\mathrm{mc}}_{m} &:=\; \frac{2\,\sigma_{T_0}^{-2}\bigl(K_n^{2}+4\,d_y\log m\bigr)\bigl(\sqrt{\mathbb H_{m}}+1\bigr)} {\sqrt{2m}} \notag \\
  &\quad +\; \frac{4\,\sigma_{T_0}^{-2}\bigl(K_n+2\sqrt{d_y\log m}\bigr) + 4\,d_y^{3/2}\bigl(K_n^{2}+2\bigr)\,\bar w}{m}, \qquad m \ge 1 .
  \label{pf:eq:Smc}
\end{align}

\begin{lemma}
\label{pf:lem:mc}
Let Assumptions~\ref{asm:density} and~\ref{asm:class} hold, $0 < T_0 \le 1 \le T$, and
$m \ge 1$. Then
\begin{equation}
\label{pf:eq:mc-final}
  \E\,\mathrm{II}_{\cch}
  \;=\;
  \E_{\mathcal D,\mathcal T,\mathcal Z}
  \Bigl[\overline{\mathcal L}_{\mathcal D,\cch}(\ehat)
  - \widehat{\mathcal L}_{\mathcal D,\mathcal T,\mathcal Z,\cch}(\ehat)\Bigr]
  \;\le\; \mathcal S^{\mathrm{mc}}_{m} .
\end{equation}
\end{lemma}

\begin{proof}
For $m=1$, the loss bound \eqref{pf:eq:lossenv} and nonnegativity of the empirical loss give, pathwise,
\begin{equation*}
 \mathrm{II}_{\cch}\le2(K_n^2+d_y)\bar w
 \le4d_y^{3/2}(K_n^2+2)\bar w\le\mathcal S_1^{\mathrm{mc}},
\end{equation*}
since $d_y\ge1$. In the remainder of the proof let $m\ge2$.
Recall the integrand $h_\varepsilon(t,z;v)$ of \eqref{pf:eq:mc-loss}. For $r > 0$ define the
truncated integrand and the truncated losses
\begin{align}
  h^{\mathrm{tr}}_\varepsilon(t,z;v) &:= h_\varepsilon(t,z;v)\,\mathbf 1\{\norm z_\infty \le r\}, \qquad \ell^{\mathrm{tr}}_\varepsilon(v) := \E_{t,Z}\bigl[h^{\mathrm{tr}}_\varepsilon(t,Z;v)\bigr], \notag \\
  \widehat\ell^{\mathrm{tr}}_\varepsilon(v) &:= \frac1m\sum_{j=1}^{m} h^{\mathrm{tr}}_\varepsilon(t_j, Z_j; v),
  \label{pf:eq:hdef}
\end{align}
and split, for the fitted network,
\begin{align}
  \frac1n\sum_{i=1}^{n}\bigl(\ell_{\ehat}(V_i) - \widehat\ell_{\ehat}(V_i)\bigr) \; &=\; \underbrace{\frac1n\sum_{i=1}^{n}\bigl(\ell_{\ehat}(V_i) - \ell^{\mathrm{tr}}_{\ehat}(V_i)\bigr)}_{(A)} \;+\; \underbrace{\frac1n\sum_{i=1}^{n}\bigl(\ell^{\mathrm{tr}}_{\ehat}(V_i) - \widehat\ell^{\mathrm{tr}}_{\ehat}(V_i)\bigr)}_{(B)} \notag \\
  &\quad +\; \underbrace{\frac1n\sum_{i=1}^{n}\bigl(\widehat\ell^{\mathrm{tr}}_{\ehat}(V_i) - \widehat\ell_{\ehat}(V_i)\bigr)}_{(C)} .
  \label{pf:eq:ABC}
\end{align}
We estimate the three terms separately.

\noindent\textbf{Term $(C)$.}
The truncation in \eqref{pf:eq:hdef} only decreases the empirical loss, so
$(C)\le0$.

\noindent\textbf{Term $(A)$.} For every $f \in \Ccl$ and every $v$ on the support, the pointwise bound $h_f(t,z;v) \le \sigma_t^{-2}\cdot 2(K_n^2 + \norm z^2)$ (class bound
\eqref{eq:classNN} and $\norm{a-b}^2 \le 2\norm a^2 + 2\norm b^2$) gives, uniformly over
$f \in \Ccl$ --- hence at the random $\ehat$ --- and deterministically in
$\mathcal D$,
\begin{align}
  (A) \; &=\; \frac1n\sum_{i=1}^{n} \E_{t,Z}\bigl[h_{\ehat}(t,Z;V_i)\, \mathbf 1\{\norm Z_\infty > r\}\bigr] \le\; 2\,\E_{t}\bigl[\sigma_t^{-2}\bigr]\, \E_Z\bigl[\bigl(K_n^2 + \norm Z^2\bigr)\,\mathbf 1\{\norm Z_\infty > r\}\bigr] \notag \\
   &=\; 2\,\bar w\,\Bigl[K_n^2\,\Prob\bigl(\norm Z_\infty > r\bigr) + \E\bigl(\norm Z^2\,\mathbf 1\{\norm Z_\infty > r\}\bigr)\Bigr] \notag \\
   &\le\; 2\,\bar w\,\Bigl[K_n^2\cdot 2d_y\,e^{-r^2/2} + \bigl(\E\norm Z^4\bigr)^{1/2} \Prob\bigl(\norm Z_\infty > r\bigr)^{1/2}\Bigr] \notag \\
   &\le\; 2\,\bar w\,\Bigl[2\,d_y K_n^2\,e^{-r^2/2} + \sqrt3\, d_y\,\bigl(2d_y\bigr)^{1/2}\,e^{-r^2/4}\Bigr] \le\; 4\,d_y^{3/2}\bigl(K_n^2 + 2\bigr)\,\bar w\; e^{-r^2/4},
  \label{pf:eq:A-bound}
\end{align}
using $\Prob(|Z_i| > r) \le 2e^{-r^2/2}$ per coordinate,
$\E\norm Z^4 = d_y^2 + 2d_y \le 3d_y^2$, $e^{-r^2/2} \le e^{-r^2/4}$, $d_y \le d_y^{3/2}$, and
$4K_n^2 + 2\sqrt6 \le 4(K_n^2 + 2)$.

\noindent\textbf{Term $(B)$.} Pathwise, since $\ehat \in \Ccl$,
\begin{equation*}
  (B) \;\le\; \frac1n\sum_{i=1}^{n}\,
  \sup_{f \in \Ccl}\bigl[\ell^{\mathrm{tr}}_f(V_i)
   - \widehat\ell^{\mathrm{tr}}_f(V_i)\bigr] ,
\end{equation*}
and the following estimates control this supremum. On $\{\norm z_\infty \le r\}$,
$\norm z^2 \le d_y r^2$, so the truncated
integrand obeys, for every $f \in \Ccl$,
\begin{equation}
\label{pf:eq:EMr}
  0 \;\le\; h^{\mathrm{tr}}_f(t,z;v)
  \;\le\; \sigma_{T_0}^{-2}\cdot 2\bigl(K_n^2 + d_y r^2\bigr)
  \;=:\; E_{T_0}(r),
\end{equation}
and, for $f, g \in \Ccl$ with $\norm{f - g}_\infty \le \delta_1$, the difference-of-squares
factorisation and $\norm{f + g - 2z} \le 2K_n + 2\sqrt{d_y}\,r$ on the truncation event give
\begin{align}
  \bigl|h^{\mathrm{tr}}_f(t,z;v) - h^{\mathrm{tr}}_g(t,z;v)\bigr|
  &\le \sigma_{T_0}^{-2}\,\norm{f-g}_\infty\,
  \bigl(2K_n + 2\sqrt{d_y}\,r\bigr)
  \notag\\
  &\le 2\,\sigma_{T_0}^{-2}\bigl(K_n + \sqrt{d_y}\,r\bigr)\,\delta_1
  \;=:\; \tfrac b2\, ,
\label{pf:eq:h-lip-mc}
\end{align}
so that both $|\ell^{\mathrm{tr}}_f(v) - \ell^{\mathrm{tr}}_g(v)| \le b/2$ and
$|\widehat\ell^{\mathrm{tr}}_f(v) - \widehat\ell^{\mathrm{tr}}_g(v)| \le b/2$. Fix
$i \in \{1,\dots,n\}$ and condition on $\mathcal D$, so that $V_i$ is a fixed point of the
support. Using $\ehat\in\Ccl$ and the $\delta_1$-net
$\mathcal C_{\delta_1}$ of Lemma~\ref{pf:lem:cover} gives
\begin{equation*}
\begin{aligned}
  \ell^{\mathrm{tr}}_{\ehat}(V_i)
  - \widehat\ell^{\mathrm{tr}}_{\ehat}(V_i)
  \;\le\;
  \sup_{f \in \Ccl}\Bigl[\ell^{\mathrm{tr}}_{f}(V_i)
  - \widehat\ell^{\mathrm{tr}}_{f}(V_i)\Bigr]
  \;\le\;
  \max_{f_{\delta_1} \in \mathcal C_{\delta_1}}
  \Bigl[\ell^{\mathrm{tr}}_{f_{\delta_1}}(V_i)
  - \widehat\ell^{\mathrm{tr}}_{f_{\delta_1}}(V_i)\Bigr] \;+\; b .
\end{aligned}
\end{equation*}
For a fixed centre $f_{\delta_1}$, conditionally on $\mathcal D$, the summands
$h^{\mathrm{tr}}_{f_{\delta_1}}(t_j, Z_j; V_i)$, $j = 1, \dots, m$, are i.i.d., take values in
$[0, E_{T_0}(r)]$ by \eqref{pf:eq:EMr}, and have mean $\ell^{\mathrm{tr}}_{f_{\delta_1}}(V_i)$
by \eqref{pf:eq:hdef}; Hoeffding's inequality and the union bound over the net therefore give,
for every $u > b$,
\begin{align}
  \Prob_{\mathcal T,\mathcal Z}\Bigl( \sup_{f \in \Ccl}\Bigl[\ell^{\mathrm{tr}}_{f}(V_i) - \widehat\ell^{\mathrm{tr}}_{f}(V_i)\Bigr] > u \;\Big|\; \mathcal D\Bigr) \; &\le\; \Prob_{\mathcal T,\mathcal Z}\Bigl( \max_{f_{\delta_1} \in \mathcal C_{\delta_1}} \Bigl[\ell^{\mathrm{tr}}_{f_{\delta_1}}(V_i) - \widehat\ell^{\mathrm{tr}}_{f_{\delta_1}}(V_i)\Bigr] > u - b \;\Big|\; \mathcal D\Bigr) \notag \\
   &\le\; \mathcal N_{\delta_1}\, \max_{f_{\delta_1} \in \mathcal C_{\delta_1}} \Prob_{\mathcal T,\mathcal Z}\Bigl( \ell^{\mathrm{tr}}_{f_{\delta_1}}(V_i) - \widehat\ell^{\mathrm{tr}}_{f_{\delta_1}}(V_i) > u - b \;\Big|\; \mathcal D\Bigr) \notag \\
   &\le\; \mathcal N_{\delta_1}\, \exp\Bigl(-\,\frac{2m\,(u - b)^2}{E_{T_0}(r)^2}\Bigr).
  \label{pf:eq:hoeffding-mc}
\end{align}
Abbreviating $E := E_{T_0}(r)$ and integrating this tail --- for any $c_0 > 0$, with the
substitution $s = u - b$ and the Gaussian-tail estimate
$\int_{c_0}^{\infty} e^{-2ms^2/E^2}\diff s \le e^{-2mc_0^2/E^2}\cdot\tfrac{\sqrt\pi}2\,
\tfrac{E}{\sqrt{2m}}$ ---
\begin{align}
  \E_{\mathcal T,\mathcal Z}\Bigl[ \sup_{f \in \Ccl}\bigl(\ell^{\mathrm{tr}}_{f} - \widehat\ell^{\mathrm{tr}}_{f}\bigr)(V_i) \;\Big|\; \mathcal D\Bigr] \; &\le\; \int_0^{\infty} \Prob_{\mathcal T,\mathcal Z}\Bigl(\sup_{f}\bigl(\ell^{\mathrm{tr}}_f - \widehat\ell^{\mathrm{tr}}_f\bigr)(V_i) > u \,\Big|\, \mathcal D\Bigr)\diff u \notag \\
   &\le\; b + c_0 + \mathcal N_{\delta_1}\int_{c_0}^{\infty} \exp\Bigl(-\,\frac{2m s^2}{E^2}\Bigr)\diff s \notag \\
   &\le\; b + c_0 + \frac{\sqrt\pi}{2}\,\mathcal N_{\delta_1}\, \exp\Bigl(-\,\frac{2m c_0^2}{E^2}\Bigr)\,\frac{E}{\sqrt{2m}} \notag \\
   &\le\; b + E\,\frac{\sqrt{\log\mathcal N_{\delta_1}} + 1}{\sqrt{2m}}\,,
  \label{pf:eq:B-tail}
\end{align}
the last step by the choice $c_0 := E\sqrt{\log\mathcal N_{\delta_1}/(2m)}$, which makes
$\mathcal N_{\delta_1}\exp(-2mc_0^2/E^2) = 1$, together with $\tfrac{\sqrt\pi}2 \le 1$. The bound
\eqref{pf:eq:B-tail} is uniform over the fixed data point $V_i$ on the support, so averaging over
$i$, taking $\E_{\mathcal D}$, and using the tower property,
\begin{equation*}
  \E\,(B)
  \;=\; \frac1n\sum_{i=1}^{n}\E_{\mathcal D}\Bigl[
  \E_{\mathcal T,\mathcal Z}\bigl[\bigl(\ell^{\mathrm{tr}}_{\ehat}
  - \widehat\ell^{\mathrm{tr}}_{\ehat}\bigr)(V_i)\,\big|\,\mathcal D\bigr]\Bigr]
  \;\le\; b + E_{T_0}(r)\,\frac{\sqrt{\log\mathcal N_{\delta_1}} + 1}{\sqrt{2m}}\, .
\end{equation*}
Finally set $r := 2\sqrt{\log m}$ and $\delta_1 := 1/m$, so that $e^{-r^2/4} = 1/m$,
$E_{T_0}(r) = 2\sigma_{T_0}^{-2}(K_n^2 + 4d_y\log m)$,
$b = 4\sigma_{T_0}^{-2}(K_n + 2\sqrt{d_y\log m})/m$, and
$\log\mathcal N_{1/m} \le \mathbb H_m$ (Lemma~\ref{pf:lem:cover}); collecting
\eqref{pf:eq:A-bound}, \eqref{pf:eq:B-tail} and $(C) \le 0$,
\begin{align*}
  \E\,\mathrm{II}_{\cch} \; &\le\; \E\,(A) + \E\,(B) + 0 \le\; \frac{4\,d_y^{3/2}\bigl(K_n^2 + 2\bigr)\,\bar w}{m} \;+\; \frac{4\,\sigma_{T_0}^{-2}\bigl(K_n + 2\sqrt{d_y\log m}\bigr)}{m} \\
  &\quad +\; \frac{2\,\sigma_{T_0}^{-2}\bigl(K_n^2 + 4d_y\log m\bigr) \bigl(\sqrt{\mathbb H_m} + 1\bigr)}{\sqrt{2m}} \;=\; \mathcal S^{\mathrm{mc}}_{m}\,,
\end{align*}
which is \eqref{pf:eq:mc-final}. 
\end{proof}

\paragraph{Oracle inequality.}

\begin{proposition}
\label{pf:prop:oracle}
Let Assumptions~\ref{asm:density} and~\ref{asm:class} hold, $0 < T_0 \le 1 \le T$,
$m \ge 1$, and let $\ehat$ be the Monte Carlo empirical risk minimiser
\eqref{pf:eq:erm}. Then, in expectation over
$(\mathcal D, \mathcal T, \mathcal Z)$,
\begin{equation}
\label{pf:eq:oracle}
  \frac{\E\bigl[\mathcal E^2_{\cch}(\ehat)\bigr]}{T-T_0}
  \;\le\; 2\,\epsapp^2
   \;+\; \mathcal S_n
   \;+\; 2\,\mathcal S^{\mathrm{mc}}_{m},
\end{equation}
with $\mathcal S_n = \frac{3\Lambda_n + \Theta_n(\mathbb H_n + 1)}{n}$ as in
\eqref{pf:eq:offsetfinal} and $\mathcal S^{\mathrm{mc}}_{m}$ as in \eqref{pf:eq:Smc}; this
is the conditional oracle inequality \eqref{eq:oracle-rate-c}.
\end{proposition}

\begin{proof}
Let $\bar\varepsilon_{\cch} \in \Ccl$ be the approximant of \eqref{eq:approx-c}, a
deterministic element of the class (fixed by the assumption, independent of
$(\mathcal D, \mathcal T, \mathcal Z)$). Starting from the Pythagoras identity
(Lemma~\ref{pf:lem:pythag}), telescope the excess risk of the fitted network through
the three risks in \eqref{pf:eq:riskdef}:
\begin{align}
  \frac{\mathcal E^2_{\cch}(\ehat)}{T-T_0} \; &=\; \Lc(\ehat) - \Lc(\varepsilon^{\star}) \notag \\
   &=\; \underbrace{\Bigl[\Lc(\ehat) - 2\,\overline{\mathcal L}_{\mathcal D,\cch}(\ehat) + \Lc(\varepsilon^{\star})\Bigr]}_{\mathrm{I}_{\cch}} + 2\underbrace{\Bigl[\overline{\mathcal L}_{\mathcal D,\cch}(\ehat) - \widehat{\mathcal L}_{\mathcal D,\mathcal T,\mathcal Z,\cch}(\ehat)\Bigr]} _{\mathrm{II}_{\cch}} + 2\Bigl[\widehat{\mathcal L}_{\mathcal D,\mathcal T,\mathcal Z,\cch}(\ehat) - \Lc(\varepsilon^{\star})\Bigr] \notag \\
   &\le\; \mathrm{I}_{\cch} + 2\,\mathrm{II}_{\cch} + 2\Bigl[\widehat{\mathcal L}_{\mathcal D,\mathcal T,\mathcal Z,\cch}(\bar\varepsilon_{\cch}) - \Lc(\varepsilon^{\star})\Bigr]
  \label{pf:eq:excess-decomp}
\end{align}
where the inequality follows from the ERM property
$\widehat{\mathcal L}_{\mathcal D,\mathcal T,\mathcal Z,\cch}(\ehat) \le
\widehat{\mathcal L}_{\mathcal D,\mathcal T,\mathcal Z,\cch}(\bar\varepsilon_{\cch})$ --- valid
since $\bar\varepsilon_{\cch} \in \Ccl$ and $\ehat$ minimises
$\widehat{\mathcal L}_{\mathcal D,\mathcal T,\mathcal Z,\cch}$ over $\Ccl$
\eqref{pf:eq:erm}. Take expectations over
$(\mathcal D, \mathcal T, \mathcal Z)$. The term $\E\,\mathrm{I}_{\cch}$ is bounded by
\eqref{pf:eq:offsetfinal} and $\E\,\mathrm{II}_{\cch}$ by Lemma~\ref{pf:lem:mc}. For the last
bracket, the Monte Carlo unbiasedness \eqref{pf:eq:mc-unbiased} at the fixed function
$\bar\varepsilon_{\cch}$ followed by the Pythagoras identity (Lemma~\ref{pf:lem:pythag}) and the
approximation clause \eqref{eq:approx-c} gives
\begin{equation*}
  \E\Bigl[\widehat{\mathcal L}_{\mathcal D,\mathcal T,\mathcal Z,\cch}(\bar\varepsilon_{\cch})
   - \Lc(\varepsilon^{\star})\Bigr]
  \;=\; \Lc(\bar\varepsilon_{\cch}) - \Lc(\varepsilon^{\star})
  \;=\; \frac{\mathcal E^2_{\cch}(\bar\varepsilon_{\cch})}{T-T_0}
  \;\le\; \epsapp^2 ,
\end{equation*}
hence \eqref{pf:eq:oracle}. \end{proof}

\subsection{The unconditional estimator}
\label{app:uncond-reduction}

The marginal regression uses the responses $Y_i$, the same time--noise panel, and
the class $\Ucl$. We verify the premises of the preceding empirical-process
argument for this regression, retaining the constants $K_n,K_\star,\Lambda_n,C_V$
and $\Theta_n$ and replacing only the covering entropies by
$\mathbb H_q^{\uch}$.

\paragraph{Marginal losses and excess risk.}
The responses $Y_i$ are i.i.d.\ with density
$p_0(y)=\int p_0(y\mid x)\diff P_X(x)$. Integrating \eqref{eq:density-bounds}
over $P_X$ gives $C_l\le p_0\le C_u$ on $[-1,1]^{d_y}$. In
\eqref{pf:eq:lossdef}--\eqref{pf:eq:riskdef}, replace $v=(x,y_0)$ by $y_0$ and
omit the covariate argument to obtain $\ell_\varepsilon^{\uch}$,
$\widehat\ell_\varepsilon^{\uch}$ and the population, exact empirical, and Monte
Carlo empirical risks
$\Lu,\overline{\mathcal L}_{\mathcal D,\uch},
\widehat{\mathcal L}_{\mathcal D,\mathcal T,\mathcal Z,\uch}$.
The last risk is the objective in \eqref{eq:dsm-u}.

The marginal target is $\varepsilon^\star(y,t)=\E[Z\mid Y_t=y]$.
For each $t$, the residual $Z-\varepsilon^\star(Y_t,t)$ is orthogonal in $L^2$
to every square-integrable function of $Y_t$. Integrating this identity against
$\sigma_t^{-2}\diff t/(T-T_0)$ gives, for every $\varepsilon\in\Ucl$,
\begin{equation}
\label{pf:eq:pythag-u}
  \Lu(\varepsilon)-\Lu(\varepsilon^\star)
  =\frac{1}{T-T_0}\int_{T_0}^{T}\sigma_t^{-2}
    \E_{p_t}\|\varepsilon-\varepsilon^\star\|^2\diff t
  =\frac{\mathcal E_{\uch}^2(\varepsilon)}{T-T_0}.
\end{equation}
All integrals are finite: the class is bounded by $K_n$, while conditional
Jensen gives $\E_{p_t}\|\varepsilon^\star\|^2\le d_y$ and
$\Lu(\varepsilon^\star)\le d_y\bar w$. Tonelli therefore justifies the
integration. The Gaussian-mixture calculation in \eqref{pf:eq:tweedie1}, with
mixing density $p_0$, gives $\nabla_y\log p_t=-\sigma_t^{-1}\varepsilon^\star$;
thus, for $\hat\score=-\sigma_t^{-1}\ehat(\cdot,\cdot)$,
\begin{equation}
\label{pf:eq:E-is-score-u}
  \mathcal E_{\uch}^2(\ehat)
  =\int_{T_0}^{T}\sigma_t^{-2}\E_{p_t}\|\ehat-\varepsilon^\star\|^2\diff t
  =\int_{T_0}^{T}\E_{p_t}\|\hat\score-\nabla_y\log p_t\|^2\diff t.
\end{equation}

\paragraph{Uniform bounds and coverings.}
Write $\ell^{\uch}(\varepsilon,y_0)
:=\ell_\varepsilon^{\uch}(y_0)-\ell_{\varepsilon^\star}^{\uch}(y_0)$.
The bound $\|\varepsilon\|\le K_n$ in \eqref{eq:classNN-u} and the marginal
channel envelope \eqref{pf:eq:env-channel} are exactly the two inputs to the
factorisation estimates \eqref{pf:eq:excessenv}--\eqref{pf:eq:factor2} and
the Lipschitz estimate \eqref{pf:eq:liploss}. Evaluating those estimates at
$y_0$ gives
\begin{equation*}
  |\ell^{\uch}(\varepsilon,y_0)|\le B_n,\qquad
  |\ell_{\varepsilon_1}^{\uch}(y_0)-\ell_{\varepsilon_2}^{\uch}(y_0)|
  \le\Lambda_n\|\varepsilon_1-\varepsilon_2\|_\infty.
\end{equation*}
In the squared Cauchy--Schwarz estimate \eqref{pf:eq:varoffset-2}, the second
factor has the same uniform bound $C_V^2$. Averaging the first factor over
$Y_0\sim p_0$, using the noising law $Y_t\sim p_t$, and applying
\eqref{pf:eq:pythag-u} yields
\begin{equation*}
  \E_{Y_0\sim p_0}\ell^{\uch}(\varepsilon,Y_0)^2
  \le C_V^2\bigl(\Lu(\varepsilon)-\Lu(\varepsilon^\star)\bigr).
\end{equation*}
The output dimension in these bounds is $d_y$. The input dimension of $\Ucl$
is $d_y+1$, so Lemma~\ref{pf:lem:cover} gives internal covers
$\mathcal C_\delta^{\uch}$ with cardinality $\mathcal N_\delta^{\uch}$ and
$\log\mathcal N_\delta^{\uch}\le\mathbb H_{1/\delta}^{\uch}$.
The same lemma supplies separable measurable versions of the suprema below.

\paragraph{The two statistical terms.}
Define
\begin{equation*}
  \mathcal G_{\uch}(\varepsilon,y_0)
  :=\Lu(\varepsilon)-\Lu(\varepsilon^\star)
    -2\ell^{\uch}(\varepsilon,y_0),
  \qquad
  \mathrm I_{\uch}:=\frac1n\sum_{i=1}^n\mathcal G_{\uch}(\ehat,Y_i).
\end{equation*}
At a fixed covering centre, the excess loss has nonnegative mean, variance at
most $C_V^2$ times its mean, and centred range at most $2B_n$. These are the
premises of the Bernstein calculation \eqref{pf:eq:offsetprob}, which therefore
gives
\begin{equation*}
  \Prob\Bigl(\frac1n\sum_{i=1}^n
      \mathcal G_{\uch}(\varepsilon_\delta,Y_i)>u\Bigr)
  \le\exp(-nu/\Theta_n),\qquad u>0.
\end{equation*}
The Lipschitz constant of $\mathcal G_{\uch}$ is $3\Lambda_n$. The covering
step, union bound, and tail integration in
\eqref{pf:eq:Gcover}--\eqref{pf:eq:tailint} consequently give
$\E\mathrm I_{\uch}\le3\Lambda_n\delta+
\Theta_n(\log\mathcal N_\delta^{\uch}+1)/n$.
Taking $\delta=1/n$ yields
\begin{equation}
\label{pf:eq:offsetfinal-u}
  \E\mathrm I_{\uch}
  \le\frac{3\Lambda_n+\Theta_n(\mathbb H_n^{\uch}+1)}{n}
  =\mathcal S_n^{\uch}.
\end{equation}

For the Monte Carlo term, set
$\mathrm {II}_{\uch}:=\overline{\mathcal L}_{\mathcal D,\uch}(\ehat)
-\widehat{\mathcal L}_{\mathcal D,\mathcal T,\mathcal Z,\uch}(\ehat)$.
For $m=1$, the same loss envelope gives
$\mathrm {II}_{\uch}\le2(K_n^2+d_y)\bar w
\le4d_y^{3/2}(K_n^2+2)\bar w\le\mathcal S_1^{\mathrm{mc},\uch}$.
For $m\ge2$, the following truncation argument applies.
Use $h_\varepsilon^{\mathrm{tr},\uch}
:=h_\varepsilon^{\uch}\mathbf1\{\|z\|_\infty\le r\}$ and its averaged losses
$\ell_\varepsilon^{\mathrm{tr},\uch},
\widehat\ell_\varepsilon^{\mathrm{tr},\uch}$.
In the decomposition \eqref{pf:eq:ABC}, the empirical tail term is nonpositive,
and the omitted population tail is at most
$4d_y^{3/2}(K_n^2+2)\bar w\,e^{-r^2/4}$ by \eqref{pf:eq:A-bound}.
Both estimates are pointwise in the data and use only the class bound and
Gaussian noise moments, so they hold for the marginal losses.
The truncated integrand has the envelope $E_{T_0}(r)$ and the covering error
$b=4\sigma_{T_0}^{-2}(K_n+\sqrt{d_y}r)\delta_1$ of
\eqref{pf:eq:EMr}--\eqref{pf:eq:h-lip-mc}.
Conditionally on $\mathcal D$, each $Y_i$ is fixed and the panel summands are
i.i.d.\ across $j$. Hoeffding's inequality over
$\mathcal C_{\delta_1}^{\uch}$ gives, for $u>b$,
\begin{equation*}
  \Prob_{\mathcal T,\mathcal Z}\Bigl(
    \sup_{\varepsilon\in\Ucl}
    [\ell_\varepsilon^{\mathrm{tr},\uch}
      -\widehat\ell_\varepsilon^{\mathrm{tr},\uch}](Y_i)>u
    \;\Bigm|\;\mathcal D\Bigr)
  \le\mathcal N_{\delta_1}^{\uch}
    \exp\Bigl(-\frac{2m(u-b)^2}{E_{T_0}(r)^2}\Bigr).
\end{equation*}
Integrating this bound as in \eqref{pf:eq:B-tail}, then averaging over $i$ and
$\mathcal D$, bounds the truncated term by
$b+E_{T_0}(r)(\sqrt{\log\mathcal N_{\delta_1}^{\uch}}+1)/\sqrt{2m}$.
This conditioning and averaging also applies when the same panel is shared by
all observations. Taking $r=2\sqrt{\log m}$ and $\delta_1=1/m$ and combining
the three terms yields
\begin{equation}
\label{pf:eq:mc-final-u}
  \E\mathrm {II}_{\uch}\le\mathcal S_m^{\mathrm{mc},\uch},
\end{equation}
where $\mathcal S_m^{\mathrm{mc},\uch}$ is \eqref{pf:eq:Smc} with
$\mathbb H_m$ replaced by $\mathbb H_m^{\uch}$.

\begin{proposition}
\label{pf:prop:oracle-u}
Let Assumptions~\ref{asm:density} and~\ref{asm:class} hold, $0<T_0\le1\le T$,
$m\ge1$, and let $\ehat(\cdot,\cdot)$ be the Monte Carlo empirical risk minimiser
\eqref{eq:dsm-u}. Then, in expectation over $(\mathcal D,\mathcal T,\mathcal Z)$,
\begin{equation}
\label{pf:eq:oracle-u}
  \frac{\E[\mathcal E_{\uch}^2(\ehat)]}{T-T_0}
  \le2\epsapp^2+\mathcal S_n^{\uch}+2\mathcal S_m^{\mathrm{mc},\uch},
\end{equation}
with the statistical terms in \eqref{pf:eq:offsetfinal-u} and
\eqref{pf:eq:mc-final-u}. This is \eqref{eq:oracle-rate-u}.
\end{proposition}

\begin{proof}
Let $\bar\varepsilon_{\uch}\in\Ucl$ be the deterministic approximant in
\eqref{eq:approx-u}. The target $\varepsilon^\star$ is fixed, so
$\E\overline{\mathcal L}_{\mathcal D,\uch}(\varepsilon^\star)
=\Lu(\varepsilon^\star)$. Taking expectations in the risk decomposition
\eqref{pf:eq:excess-decomp}, with the marginal risks and the ERM property
\eqref{eq:dsm-u}, therefore gives
\begin{equation*}
  \frac{\E\mathcal E_{\uch}^2(\ehat)}{T-T_0}
  \le\E\mathrm I_{\uch}+2\E\mathrm {II}_{\uch}
    +2\E[\widehat{\mathcal L}_{\mathcal D,\mathcal T,\mathcal Z,\uch}
          (\bar\varepsilon_{\uch})-\Lu(\varepsilon^\star)].
\end{equation*}
The panel is independent of the data, and $\bar\varepsilon_{\uch}$ is fixed;
therefore the marginal form of the unbiasedness identity
\eqref{pf:eq:mc-unbiased}, followed by \eqref{pf:eq:pythag-u} and
\eqref{eq:approx-u}, bounds the expectation of the last bracket by
$\epsapp^2$. Inserting
\eqref{pf:eq:offsetfinal-u} and \eqref{pf:eq:mc-final-u} proves the claim.
\end{proof}

Lemma~\ref{pf:lem:cover} gives $\mathbb H_n^{\uch}\le\mathbb H_n$ and
$\mathbb H_m^{\uch}\le\mathbb H_m$, hence both statistical terms are bounded
by their conditional counterparts. The expected oracle errors combine by
linearity of expectation for the two fits using their shared panel.

\paragraph{Marginal regularity.}
The following lemma shows that the marginal density inherits the regularity constants in Assumptions~\ref{asm:density} and~\ref{asm:holder}.
\begin{lemma}
\label{pf:lem:marginal}
Let Assumptions~\ref{asm:density} and~\ref{asm:holder} hold and let
$p_0(y) := \int_{[-1,1]^{d_x}} p_0(y \mid x)\diff P_X(x)$ be the response marginal. Write
$\alpha = k + \gamma$ with $k := \lceil\alpha\rceil - 1 \in \mathbb N_0$ and
$\gamma := \alpha - k \in (0,1]$. Then:
\textup{(a)} $C_l \le p_0(y) \le C_u$ for every $y \in [-1,1]^{d_y}$;
\textup{(b)} for every multi-index $\kappa \in \mathbb N_0^{d_y}$ with $|\kappa| \le k$, the
partial derivative $\partial^{\kappa} p_0$ exists on $[-1,1]^{d_y}$ (one-sided at the
boundary), satisfies
\begin{equation}
\label{pf:eq:marginal-diff}
  \partial^{\kappa} p_0(y)
  \;=\; \int_{[-1,1]^{d_x}} \partial^{\kappa}_y\, p_0(y \mid x)\diff P_X(x),
  \qquad
  \bigl|\partial^{\kappa} p_0(y)\bigr| \;\le\; R_H ,
\end{equation}
and, for $|\kappa| = k$ and all $y, y' \in [-1,1]^{d_y}$,
\begin{equation}
\label{pf:eq:marginal-holder}
  \bigl|\partial^{\kappa} p_0(y) - \partial^{\kappa} p_0(y')\bigr|
  \;\le\; R_H\,\norm{y - y'}^{\gamma} .
\end{equation}
That is, $p_0 \in \mathcal H^{\alpha}([-1,1]^{d_y}, R_H)$: the same smoothness index and the
same radius as Assumption~\ref{asm:holder}.
\end{lemma}

\begin{proof}
Part \textup{(a)} follows by integrating \eqref{eq:density-bounds} over the
probability measure $P_X$. Assumption~\ref{asm:holder} gives, for
$|\kappa|\le k$,
\begin{equation}
\label{pf:eq:marginal-unif}
 \sup_{y\in[-1,1]^{d_y}}\sup_{x\in[-1,1]^{d_x}}
  |\partial_y^\kappa p_0(y\mid x)|\le R_H.
\end{equation}
These derivatives are jointly continuous and hence measurable.
To differentiate the marginal, use induction on $|\kappa|$. The case
$\kappa=0$ is its definition. If \eqref{pf:eq:marginal-diff} holds at
$|\kappa|<k$, the fundamental theorem of calculus gives, for
$y,y+he_j$ in the box,
\begin{equation}
\label{pf:eq:marginal-mvt}
 \frac{\partial^\kappa p_0(y+he_j)-\partial^\kappa p_0(y)}h
 =\int_0^1\!\int\partial_y^{\kappa+e_j}
     p_0(y+\theta he_j\mid x)\diff P_X(x)\diff\theta.
\end{equation}
The integrand is bounded by $R_H$ and converges pointwise as $h\to0$.
Dominated convergence proves \eqref{pf:eq:marginal-diff}, including one-sided
derivatives at the boundary. At $|\kappa|=k$, integrate the joint H\"older
bound over $P_X$ with the covariate fixed in each increment:
$\|(y,x)-(y',x)\|=\|y-y'\|$. This gives
\eqref{pf:eq:marginal-holder} with the same radius $R_H$.
\end{proof}

\begin{proof}[Proof of Lemma~\ref{thm:h-rate}]
By \eqref{pf:eq:E-is-score} and its marginal form \eqref{pf:eq:E-is-score-u}, the two
error functionals at the fitted networks are the time-integrated score errors under their
own reference laws, and the oracle displays
\eqref{eq:oracle-rate-c}--\eqref{eq:oracle-rate-u} are
Propositions~\ref{pf:prop:oracle} and~\ref{pf:prop:oracle-u}. Summing them, bounding
$\mathcal S^{\uch}_n \le \mathcal S_n$ and
$\mathcal S^{\mathrm{mc},\uch}_{m} \le \mathcal S^{\mathrm{mc}}_{m}$
($\mathbb H_n^{\uch}\le\mathbb H_n$ and
$\mathbb H_m^{\uch}\le\mathbb H_m$), and multiplying by $T - T_0 > 0$,
\begin{equation}
\label{pf:eq:sum-two}
  \E\,\mathcal E_{\uch}^2 + \E\,\mathcal E_{\cch}^2
  \;\le\; (T-T_0)\,\bigl[\,4\,\epsapp^2 \;+\; 2\,\mathcal S_n
   \;+\; 4\,\mathcal S^{\mathrm{mc}}_{m}\,\bigr] .
\end{equation}
Now insert the tuning $\calM = \lceil n^{1/(D+2\alpha)}\rceil$,
$T_0 \in [\calM^{-2\alpha}, 1]$, $T \le c_T\log n$,
$m \ge n^{(D+8\alpha)/(D+2\alpha)}$, with $T-T_0\le c_T\log n$. The lower bound
$T_0 \ge \calM^{-2\alpha}$ is used, through
$\sigma_{T_0}^{-2} \le \tfrac32\,T_0^{-1} \le \tfrac32\,\calM^{2\alpha}$
(Lemma~\ref{pf:lem:sigma}(b)) and
$\log(1/T_0) \le 2\alpha\log\calM$, for the estimates below. For sufficiently large $n$,
$\log\calM \le \log n$ --- valid because $\calM = \lceil n^{1/(D+2\alpha)}\rceil
\le n^{1/2} + 1 \le n$ once $n_{\mathrm{stat}} \ge 3$, since
$D + 2\alpha > 2$ --- and $\log(1\vee T) \le \log\log n + \log c_T \le C\log n$.

\noindent\textbf{Truncating the panel size.} To control the factors involving $\log m$, we first prove
\begin{equation}
\label{pf:eq:Smc-mono}
  \text{each of the three summands of \eqref{pf:eq:Smc} is nonincreasing in $m$ on
  $m \ge 3$,}
\end{equation}
and then truncate the panel size. The third summand is proportional to $1/m$. For the second, with
$L := \log m \ge 1$,
\begin{equation*}
  \frac{\diff}{\diff m}\,\frac{K_n + 2\sqrt{d_y L}}{m}
  \;=\; \frac{1}{m^2}\Bigl[\frac{\sqrt{d_y}}{\sqrt L} - K_n - 2\sqrt{d_y L}\Bigr]
  \;\le\; 0,
  \qquad\text{since } \frac{\sqrt{d_y}}{\sqrt L} \le \sqrt{d_y} \le 2\sqrt{d_y L}.
\end{equation*}
For the first, write it as $\sqrt2\,\sigma_{T_0}^{-2}\, g(L)\, m^{-1/2}$ with
$g(L) := (K_n^2 + 4d_y L)\bigl(\sqrt{A + BL} + 1\bigr)$, where
$A := C_{\mathcal N}\calM^{D}\log^{13}\!\calM\,\bigl(\log^4\calM + D\log\calM
+ \log(1\vee T)\bigr)
\ge 0$ and $B := C_{\mathcal N}\calM^{D}\log^{13}\!\calM > 0$ are the two coefficients of
$\mathbb H_m = A + B\log m$ (Lemma~\ref{pf:lem:cover}); then
$\tfrac{\diff}{\diff m}\bigl[g(L)\,m^{-1/2}\bigr]
= m^{-3/2}\bigl[g'(L) - \tfrac12 g(L)\bigr]$, and $g'(L) \le \tfrac12 g(L)$ for every
$L \ge 1$:
\begin{equation*}
  g'(L)
  \;=\; 4d_y\bigl(\sqrt{A+BL}+1\bigr)
   + \bigl(K_n^2 + 4d_y L\bigr)\,\frac{B}{2\sqrt{A+BL}}
  \;\le\; \frac{g(L)}{4} + \frac{g(L)}{4}
  \;=\; \frac{g(L)}{2}\,,
\end{equation*}
the first term because $16\, d_y \le K_n^2 \le K_n^2 + 4d_y L$ (the constants clause of
\eqref{eq:classNN}: $K_n^2 = C_5^2\log\calM \ge 16(D+2\alpha+2)\rho^2\log\calM
\ge 16\, d_y$ for $\calM \ge e$, since $D \ge d_y$ and $\rho \ge 1$), and the second
because
$\tfrac{B}{2\sqrt{A+BL}} \le \tfrac14\bigl(\sqrt{A+BL}+1\bigr)
\Leftrightarrow 2B \le A + BL + \sqrt{A+BL}$, which holds already from
$A \ge B\log^4\calM \ge B$ and $L \ge 1$. This proves \eqref{pf:eq:Smc-mono}.
Consequently, setting $m' := m \wedge n^4$,
\begin{equation*}
  \mathcal S^{\mathrm{mc}}_{m} \;\le\; \mathcal S^{\mathrm{mc}}_{m'},
  \qquad
  m' \;\ge\; n^{\frac{D+8\alpha}{D+2\alpha}}
  \quad\Bigl(\text{because }
  \tfrac{D+8\alpha}{D+2\alpha} = 1 + \tfrac{6\alpha}{D+2\alpha} \le 4\Bigr),
  \qquad
  \log m' \;\le\; 4\log n :
\end{equation*}
the truncated size satisfies the panel budget and $\log m'\le4\log n$. We bound
$\mathcal S^{\mathrm{mc}}_{m'}$ from here on. Multiplying the time-averaged quantities
by $T - T_0$ restores the window mass: $(T-T_0)\,\bar w = w$, and we abbreviate the Monte
Carlo weight envelope $A_{\calM,T} := (T-T_0)\,\sigma_{T_0}^{-2}$. Lemma~\ref{pf:lem:sigma}(b)
gives
\begin{equation*}
  w \;\le\; C_w\bigl(2\alpha\log\calM + c_T\log n\bigr) \;\le\; C\log n,
  \qquad
  A_{\calM,T} \;\le\; \tfrac32\,c_T\,\calM^{2\alpha}\log n
  \;\le\; C\,\calM^{2\alpha}\log n,
\end{equation*}
Write $r:=n^{1/(D+2\alpha)}$ and enlarge $n_{\mathrm{stat}}$ so that
$r\ge D+2\alpha+2$. Since $\calM=\lceil r\rceil\le r(1+r^{-1})$ and
$\log(1+u)\le u$,
\begin{align*}
  (D+2\alpha+2)\log\calM &\le (D+2\alpha+2)\bigl(\log r+r^{-1}\bigr) =\frac{D+2\alpha+2}{D+2\alpha}\log n +\frac{D+2\alpha+2}{r} \\
   &\le 3\log n+1.
\end{align*}
Therefore
$K_n^2=c_5^2\rho^2(D+2\alpha+2)\log\calM\le C\log n$
and $K_\star^2=25\rho^2$. The constants $C$ in these estimates depend
only on $\alpha,\rho,c_T$ and the dimension-free constants
$C_0,\dots,C_4,c_5,C_{\mathrm{app}},C_{\mathcal N}$ of
\eqref{eq:classNN}--\eqref{eq:approx}. Since $D\ge1$, $d_y\le D$, and $\log n\ge1$ for
$n\ge n_{\mathrm{stat}}$,
\begin{equation*}
  K_n^2+K_\star^2d_y \le C\log n+25\rho^2D\log n \le C D\log n, \qquad K_n^2+d_y\le C D\log n.
\end{equation*}
Hence
\begin{align*}
  (T-T_0)\,\Lambda_n &= 3\bigl(K_n^2 + d_y\bigr)^{1/2} w \le C\,D^{1/2}(\log n)^{3/2}, \\
  (T-T_0)\,\Theta_n &= 136\bigl(K_n^2 + K_\star^2 d_y\bigr) w \le C\,D\,(\log n)^{2},
\end{align*}
and
\begin{equation*}
  \mathbb H_n \le C\,\calM^{D}(\log n)^{17}
   \le Ce\,n^{\frac{D}{D+2\alpha}}(\log n)^{17},
\end{equation*}
where the preceding choice of $n_{\mathrm{stat}}$ gives $r\ge D$ and
\begin{equation*}
 \calM^D=\lceil r\rceil^D
 \le r^D(1+r^{-1})^D
 \le r^D e^{D/r}
 \le e\,r^D.
\end{equation*}
We also used, for the entropy bracket of Lemma~\ref{pf:lem:cover},
\begin{equation*}
 \log^4\calM + D\log\calM + \log n + \log(1\vee T) \;\le\; C(\log n)^4
 \qquad\text{for } n \ge 3 :
\end{equation*}
indeed $D\log\calM \le (D+2\alpha+2)\log\calM \le 3\log n + 1 \le 4\log n$ by the
display above, $\log\calM\le\log n$, and $\log(1\vee T)\le\log n$ (the $\log^4$ term dominates, with a dimension-free constant $C$).
Therefore
\begin{align*}
  (T-T_0)\,\mathcal S_n &=\; \frac{3\,(T-T_0)\Lambda_n + (T-T_0)\Theta_n\,(\mathbb H_n + 1)}{n} \le\; C\, D\; \frac{n^{\frac{D}{D+2\alpha}}(\log n)^{19}}{n} \\
   &=\; C\, D\; n^{-\frac{2\alpha}{D+2\alpha}}(\log n)^{19} .
\end{align*}
For the Monte Carlo term at the truncated size,
$\mathbb H_{m'} \le C\calM^D(\log n)^{13}\cdot(\log n)^4 =
C\calM^D(\log n)^{17}$ (using $\log m' \le 4\log n$ and, for the bracket,
$D\log\calM \le 4\log n$ as above), so the first summand of
$(T-T_0)\,\mathcal S^{\mathrm{mc}}_{m'}$ obeys
\begin{align*}
  \frac{2A_{\calM,T}(K_n^2 + 4d_y\log m')(\sqrt{\mathbb H_{m'}}+1)}{\sqrt{2m'}} &\le\; C\,\calM^{2\alpha}\log n\cdot D\log n\cdot \frac{\calM^{D/2}(\log n)^{17/2}}{\sqrt{m'}} \\
   &=\; C\,D\,\frac{\calM^{2\alpha + D/2}}{\sqrt{m'}}\,(\log n)^{21/2} \\
   &\le\; C\,D\,n^{\frac{4\alpha + D}{2(D+2\alpha)} - \frac{D+8\alpha}{2(D+2\alpha)}} (\log n)^{21/2} \\
   &=\; C\,D\,n^{-\frac{2\alpha}{D+2\alpha}}(\log n)^{21/2},
\end{align*}
using $\calM^{2\alpha+D/2} \le C n^{(4\alpha+D)/(2(D+2\alpha))}$ and
$m' \ge n^{(D+8\alpha)/(D+2\alpha)}$; and the second,
\begin{align*}
  \frac{4A_{\calM,T}(K_n + 2\sqrt{d_y\log m'}) + 4d_y^{3/2}(K_n^2+2)\,w}{m'} &\le\; C\,D\,\frac{n^{\frac{2\alpha}{D+2\alpha}}(\log n)^{3/2} + D^{3/2}(\log n)^{2}}{m'} \\
   &\le\; C\,D^{5/2}\,\frac{(\log n)^{2}}{n},
\end{align*}
since $m' \ge n^{(D+8\alpha)/(D+2\alpha)} = n\cdot n^{6\alpha/(D+2\alpha)} \ge
n\cdot n^{2\alpha/(D+2\alpha)}$ absorbs the $\calM^{2\alpha}$ factor; the bound uses $d_y\le D$ and $K_n^2\le C\log n$, with $C$ independent of $D$. Both Monte Carlo pieces are
therefore dominated by the bound on $(T-T_0)\,\mathcal S_n$: the first carries the same
powers of $n$ and $D$
with $(\log n)^{21/2} \le (\log n)^{19}$, and the second obeys
$D^{5/2}n^{-1}(\log n)^2 \le D\,n^{-2\alpha/(D+2\alpha)}(\log n)^{19}$ as soon as
$n^{D/(D+2\alpha)} \ge D^{3/2}$, i.e.\ for $n \ge n_{\mathrm{stat}}$. Finally
$(T-T_0)\,\epsapp^2 = C_{\mathrm{app}}\calM^{-2\alpha}(\log\calM)\,w \le
C\,n^{-\frac{2\alpha}{D+2\alpha}}(\log n)^{2}$. Collecting the four pieces in
\eqref{pf:eq:sum-two},
\begin{equation*}
  \E\,\mathcal E_{\uch}^2 + \E\,\mathcal E_{\cch}^2
  \;\le\; C\, D\; n^{-\frac{2\alpha}{D+2\alpha}}\,(\log n)^{19},
\end{equation*}
as claimed. 
\end{proof}

\section{Proof of the Distributional Guarantees}
\label{app:sketch:thm2}

\paragraph{Reference process and sampler.}
Fix a covariate value $x \in [-1,1]^{d_x}$. The reference is the conditional reverse process associated with $p_t(\cdot\mid x)$: in generation time
$\tau = T - t$,
\begin{equation}
\label{pf:eq:revsde}
  \diff Y_\tau
  = \Bigl[Y_\tau
   + 2\,\nabla_y\log p_{T-\tau}(Y_\tau \mid x)\Bigr]\diff\tau
  + \sqrt{2}\,\diff B_\tau,
  \qquad Y_{\tau=0} = \xi \sim p_T(\cdot\mid x),
\end{equation}
i.e.\ \eqref{eq:guided-sde-body} at $s = 1$, with $B$ a standard Brownian motion in
$\R^{d_y}$; here and throughout the proofs, $\xi$ denotes the reverse-time start
(the state at $\tau = 0$), the letter $Y_0$ being reserved for the data response;
by time reversal its time-$t$ law is the forward conditional response marginal,
$\operatorname{law}(Y_{T-t}) = p_t(\cdot\mid x)$ for every $t \in (0,T]$, and we write
$\bbP^{x}$ for its path law on the window $\tau \in [0, T-T_0]$. The sampler at the same
covariate is the continuous-time interpolation of the exponential integrator: with
$\tau_k = kh$ and $t_k := T - \tau_k$,
\begin{equation}
\label{pf:eq:interp}
  \diff \hat Y_\tau
  = \Bigl[\hat Y_\tau
    + 2\,\hat\score_{\mathrm{CFG},s}\bigl(\hat Y_{\tau_k}, t_k \bigm| x\bigr)\Bigr]\diff\tau
  + \sqrt{2}\,\diff B_\tau,
  \quad \tau \in [\tau_k, \tau_{k+1}),\quad
  \hat Y_{\tau=0} \sim \gamma_{d_y} :
\end{equation}
At grid times this interpolation agrees with the exponential integrator. Write $\bbQ^{s,x}$ for its path law and $\hat q_{s,n,K}(\cdot\mid x)=\operatorname{law}(\hat Y_{T-T_0})$. Condition on the fitted networks when comparing fixed-covariate path laws; the statistical error is averaged over training randomness below. The endpoint Girsanov bound controls the sampling error by the squared score difference along the reference process. This difference separates into estimation, discretisation, and guidance terms; the initialisation error is bounded separately. We average over the covariate and training data before comparing the score-error integrals with their Riemann sums. Lemma~\ref{lem:ratio} relates the conditional and marginal distributions, while Proposition~\ref{prop:pathlik} gives the change of measure between guidance scales.

\paragraph{Riemann comparison.}
The threshold $h_n$ in \eqref{eq:stepsize} is defined through the covariate-averaged error profiles
\begin{equation}
\label{eq:profiles-def}
  \bar\varphi_{\cch}(t) := \sigma_t^{-2}\,\E_{(X,Y_t)}\bigl\|\delta(Y_t,t\mid X)\bigr\|^2, \qquad \bar\varphi_{\uch}(t) := \sigma_t^{-2}\,\E_{p_t}\bigl\|\delta(Y_t,t)\bigr\|^2
\end{equation}
Their integrals are $\mathcal E^2_{\cch}$ and $\mathcal E^2_{\uch}$. Define the deterministic profiles $\Phi_{\cch}:=\E\bar\varphi_{\cch}$ and $\Phi_{\uch}:=\E\bar\varphi_{\uch}$. Tonelli's theorem gives $\int_{T_0}^T\Phi_{\cch}=\E\mathcal E^2_{\cch}$ and $\int_{T_0}^T\Phi_{\uch}=\E\mathcal E^2_{\uch}$. These profiles are continuous on $[T_0,T]$ by continuity of the networks and dominated convergence, using the output bound and Lemma~\ref{pf:lem:env}. Hence, for every $\epsilon>0$, there is a deterministic $\Delta_\epsilon>0$ such that their Riemann sums at $t_k=T-kh$ differ from their integrals by at most $\epsilon$ whenever $h\le\Delta_\epsilon$. Set $h_n:=\Delta_{\varepsilon_n^{\mathrm{grid}}}$ with $\varepsilon_n^{\mathrm{grid}}=n^{-2\alpha/(D+2\alpha)}(\log n)^{19}$. This comparison follows \cite{chang2026doobs}.

Throughout this appendix $m_t(y) := \E[Y_0 \mid Y_t = y]$ denotes the posterior mean of the
response given the noisy observation, and $m_t^{x}(y) := \E[Y_0 \mid Y_t = y,\, X = x]$ its
conditional analogue; under Assumption~\ref{asm:density}, $\norm{Y_0} \le \sqrt{d_y}$ almost
surely under $p_0$ and under every $p_0(\cdot\mid x)$, so
$\norm{m_t(y)},\, \norm{m_t^{x}(y)} \le \sqrt{d_y}$ for all $y$ and $x$. The next lemma collects
the derivative structure of the two forward scores and supplies the spatial Lipschitz constant
and the time regularity used by the discretisation step.

\begin{lemma}
\label{pf:lem:scorederiv}
Let Assumption~\ref{asm:density} hold and let $t \in (0,T]$. Then the response marginal $p_t$ is
strictly positive and $C^\infty$ on $\R^{d_y}$, and:
\begin{enumerate}[label=\textup{(\alph*)}, leftmargin=1.6em, itemsep=0.2em, topsep=0.2em]
\item $\nabla_y\log p_t(y) = \sigma_t^{-2}\bigl(\alpha_t\, m_t(y) - y\bigr)$, hence
$\norm{\nabla_y\log p_t(y)} \le \sigma_t^{-2}\bigl(\sqrt{d_y} + \norm{y}\bigr)$;
\item $\nabla_y^2\log p_t(y) = -\sigma_t^{-2} I_{d_y}
+ \alpha_t^2\sigma_t^{-4}\,\Cov(Y_0 \mid Y_t = y)$,
hence $\norm{\nabla_y^2\log p_t(y)}_{\mathrm{op}} \le \sigma_t^{-2} + d_y\,\sigma_t^{-4}
\le 2d_y\,\sigma_t^{-4}$;
\item the third derivative is the third posterior central moment,
$\nabla_y^3\log p_t(y) = \alpha_t^3\sigma_t^{-6}\,
\E\bigl[(Y_0 - m_t(y))^{\otimes 3} \,\big|\, Y_t = y\bigr]$ (a symmetric $3$-tensor), and its
contraction obeys $\norm{\nabla_y\Delta_y\log p_t(y)} \le 8\,d_y^{3/2}\sigma_t^{-6}$;
\item the map $t \mapsto \nabla_y\log p_t(y)$ is $C^1$ on $(0,T]$ for each $y$, with
\begin{equation}
\label{pf:eq:dtscore}
\partial_t \nabla_y\log p_t
= \nabla_y\log p_t + \bigl(\nabla_y^2\log p_t\bigr)y
+ \nabla_y\Delta_y\log p_t + 2\bigl(\nabla_y^2\log p_t\bigr)\nabla_y\log p_t\,,
\end{equation}
whence the pointwise bound
\begin{equation}
\label{pf:eq:dtscorebound}
\norm{\partial_t\nabla_y\log p_t(y)}
\;\le\; 14\, d_y\,\sigma_t^{-6}\bigl(\sqrt{d_y} + \norm{y}\bigr).
\end{equation}
\end{enumerate}
The same statements hold for each conditional marginal $p_t(\cdot\mid x)$,
$x \in [-1,1]^{d_x}$, with the posterior moments taken conditionally on
$(Y_t = y,\, X = x)$ and the same constants, uniformly in $x$
(Assumption~\ref{asm:density} bounds the conditional support identically for every $x$).
\end{lemma}

\begin{proof}
Write $\phi(y;\mu,\sigma^2I_{d_y})$ for the Gaussian density,
$\E_t[\cdot]=\E[\cdot\mid Y_t=y]$, $\bar y=m_t(y)$, and
$\mu_k(y)=\E_t[(Y_0-\bar y)^{\otimes k}]$.
The Gaussian-mixture representation is
\begin{equation}
\label{pf:eq:sd-mixture}
 p_t(y)=\int_{[-1,1]^{d_y}}
  \phi(y;\alpha_ty_0,\sigma_t^2I_{d_y})p_0(y_0)\diff y_0.
\end{equation}
Every mixed derivative of the kernel has the form
\begin{equation}
\label{pf:eq:sd-kernelderiv}
 \partial_t^j\partial_y^\beta\phi(y;\alpha_ty_0,\sigma_t^2I_{d_y})
 =Q_{j,\beta}(y,y_0,\alpha_t,\sigma_t^{-1})
   \phi(y;\alpha_ty_0,\sigma_t^2I_{d_y}),
\end{equation}
where $Q_{j,\beta}$ is a polynomial. On any compact
$\mathcal K\times[t_1,t_2]\subset\R^{d_y}\times(0,T]$,
$y_0$ is bounded and $\sigma_t\ge\sigma_{t_1}>0$, so
\begin{equation}
\label{pf:eq:sd-envelope}
 \sup_{(y,t)\in\mathcal K\times[t_1,t_2]}\sup_{y_0\in[-1,1]^{d_y}}
  |\partial_t^j\partial_y^\beta\phi(y;\alpha_ty_0,\sigma_t^2I_{d_y})|
 <\infty.
\end{equation}
This bound is integrable against $p_0(y_0)\diff y_0$ and justifies
differentiation under the integral to every order. Thus $p_t$ is smooth in
$(y,t)$ and positive, since the Gaussian kernel is strictly positive.
The same properties hold for $\log p_t$, and its mixed derivatives commute.
The posterior density is
$\pi_t(y_0\mid y)=\phi(y;\alpha_ty_0,\sigma_t^2I_{d_y})p_0(y_0)/p_t(y)$;
its support gives
\begin{equation}
\label{pf:eq:sd-mbound}
 |\bar y_i|\le1,\qquad\|\bar y\|\le\sqrt{d_y},\qquad
 |Y_{0,i}-\bar y_i|\le2\quad\text{a.s.}
\end{equation}

\noindent\textbf{Spatial derivatives.}
The marginal form of \eqref{pf:eq:tweedie1} gives
\begin{equation}
\label{pf:eq:sd-tweedie}
 \nabla_y\log p_t(y)=\sigma_t^{-2}(\alpha_tm_t(y)-y).
\end{equation}
Together with \eqref{pf:eq:sd-mbound}, this proves \textup{(a)}.
Differentiating the posterior density by the quotient rule gives
$\partial_{y_k}\pi_t(y_0\mid y)
=\alpha_t\sigma_t^{-2}(y_{0,k}-\bar y_k)\pi_t(y_0\mid y)$.
Consequently, for bounded measurable $f$,
\begin{equation}
\label{pf:eq:postweight}
 \partial_{y_k}\E_t[f(Y_0)]
 =\alpha_t\sigma_t^{-2}\Cov(f(Y_0),Y_{0,k}\mid Y_t=y).
\end{equation}
If $g(y,y_0)$ is $C^1$ in $y$, with $g$ and its derivative bounded on each
compact set in $y$ and the response box, differentiating its integrand also gives
\begin{equation}
\label{pf:eq:sd-postweight2}
 \partial_{y_k}\E_t[g(y,Y_0)]
 =\E_t[\partial_{y_k}g(y,Y_0)]
  +\alpha_t\sigma_t^{-2}\Cov(g(y,Y_0),Y_{0,k}\mid Y_t=y).
\end{equation}
Applying \eqref{pf:eq:postweight} coordinatewise to $f(Y_0)=Y_{0,i}$ yields
\begin{equation}
\label{pf:eq:sd-mgrad}
 \nabla_y m_t(y)=\alpha_t\sigma_t^{-2}\mu_2(y).
\end{equation}
Differentiating \eqref{pf:eq:sd-tweedie} therefore gives
\begin{equation}
\label{pf:eq:hess}
 \nabla_y^2\log p_t(y)
 =-\sigma_t^{-2}I_{d_y}
   +\alpha_t^2\sigma_t^{-4}\Cov(Y_0\mid Y_t=y).
\end{equation}
The covariance is positive semidefinite, and each diagonal entry is at most
$\E_tY_{0,i}^2\le1$. Hence
\begin{equation}
\label{pf:eq:covbound}
 \|\Cov(Y_0\mid Y_t=y)\|_{\mathrm{op}}
 \le\Tr\Cov(Y_0\mid Y_t=y)\le d_y.
\end{equation}
This proves \textup{(b)}, since $\alpha_t,\sigma_t\le1$ and $d_y\ge1$.

For \textup{(c)}, apply \eqref{pf:eq:sd-postweight2} to
$g(y,Y_0)=(Y_{0,i}-\bar y_i)(Y_{0,j}-\bar y_j)$.
The derivatives of the two centring factors have zero posterior mean because
$\E_t(Y_0-\bar y)=0$. The remaining covariance is the third central moment, so
\[
 \partial_{y_k}\mu_{2,ij}(y)
 =\alpha_t\sigma_t^{-2}\mu_{3,ijk}(y).
\]
Differentiating \eqref{pf:eq:hess} proves the third-derivative formula.
Contracting its last two indices gives
\[
 \nabla_y\Delta_y\log p_t(y)
 =\alpha_t^3\sigma_t^{-6}
   \E_t[(Y_0-\bar y)\|Y_0-\bar y\|^2].
\]
Since $\|Y_0-\bar y\|\le2\sqrt{d_y}$, the norm of this expression is at most
$8d_y^{3/2}\sigma_t^{-6}$, proving the contraction bound.

\noindent\textbf{Time derivative.}
Using $\dot\alpha_t=-\alpha_t$ and
$\frac{\diff}{\diff t}\sigma_t^2=2\alpha_t^2$, direct differentiation of the
Gaussian kernel gives
$\partial_t\phi=\nabla_y\cdot(y\phi)+\Delta_y\phi$.
Integrating this identity in \eqref{pf:eq:sd-mixture}, justified by
\eqref{pf:eq:sd-envelope}, yields
\begin{equation}
\label{pf:eq:fp}
 \partial_t p_t=\nabla_y\cdot(yp_t)+\Delta_y p_t
 \qquad\text{on }\R^{d_y}\times(0,T].
\end{equation}
Divide by $p_t>0$ to obtain
\begin{equation}
\label{pf:eq:sd-dtlogp}
 \partial_t\log p_t
 =d_y+y\cdot\nabla_y\log p_t+\Delta_y\log p_t
   +\|\nabla_y\log p_t\|^2.
\end{equation}
Taking its gradient and applying the product rule gives \eqref{pf:eq:dtscore}.
The derivatives are jointly continuous by \eqref{pf:eq:sd-envelope}, and
\textup{(a)}--\textup{(c)} give
\begin{align*}
 \|\partial_t\nabla_y\log p_t(y)\|
 &\le\|\nabla_y\log p_t\|
  +\|\nabla_y^2\log p_t\|_{\mathrm{op}}\|y\|
  +\|\nabla_y\Delta_y\log p_t\|
  +2\|\nabla_y^2\log p_t\|_{\mathrm{op}}\|\nabla_y\log p_t\|\\
 &\le14d_y\sigma_t^{-6}(\sqrt{d_y}+\|y\|),
\end{align*}
using $\sigma_t\le1$ and $d_y\ge1$. This proves \textup{(d)}.

For a fixed $x$, replace the mixing density by $p_0(\cdot\mid x)$.
Its support is the same box by Assumption~\ref{asm:density}; hence all
differentiation arguments, posterior identities, and bounds above apply,
with constants independent of $x$.
\end{proof}

Tweedie's identity \eqref{eq:score-eps} and conditional Jensen, applied to
$\E[Z\mid Y_t]$ and $\E[Z\mid Y_t,X]$ as in \eqref{pf:eq:starmoment}, give
\begin{equation}
\label{pf:eq:scoremoment}
  \E_{p_t}\norm{\nabla_y\log p_t}^2 \le \sigma_t^{-2}\,d_y,
  \qquad
  \sup_{x \in [-1,1]^{d_x}}\,
  \E_{p_t(\cdot\mid x)}\norm{\nabla_y\log p_t(\cdot\mid x)}^2 \le \sigma_t^{-2}\,d_y .
\end{equation}

The following guidance bounds will be used for discretisation and comparison
of path laws.

\begin{lemma}
\label{pf:lem:genv}
Let Assumption~\ref{asm:density} hold, $t \in (0,T]$, and $x \in [-1,1]^{d_x}$. Then:
\begin{enumerate}[label=\textup{(\alph*)}, leftmargin=1.6em, itemsep=0.2em, topsep=0.2em]
\item the guidance is the scaled difference of posterior means,
\begin{equation}
\label{pf:eq:genv}
  \guide_t(y,x)
  \;=\; \frac{\alpha_t}{\sigma_t^2}\,\bigl(m_t^{x}(y) - m_t(y)\bigr),
  \qquad
  \norm{\guide_t(y,x)} \;\le\; G(t) := \frac{2\,\alpha_t\sqrt{d_y}}{\sigma_t^{2}} ,
\end{equation}
for every $y \in \R^{d_y}$;
\item its spatial derivative is the difference of posterior covariances,
\begin{align}
  \nabla_y\guide_t(y,x) &= \frac{\alpha_t^2}{\sigma_t^4}\Bigl[\Cov\bigl(Y_0 \mid Y_t = y, X = x\bigr) - \Cov\bigl(Y_0 \mid Y_t = y\bigr)\Bigr], \notag \\
  \norm{\nabla_y\guide_t(y,x)}_{\mathrm{op}} \; &\le\; \frac{2\,d_y\,\alpha_t^{2}}{\sigma_t^{4}} ;
  \label{pf:eq:g-lip}
\end{align}
\item for every $0 < \bar T_0 \le T$ the exact OU identity
$\int_{\bar T_0}^{T}2\,\alpha_t^2\,\sigma_t^{-4}\diff t
= \sigma_{\bar T_0}^{-2} - \sigma_T^{-2}$ holds (from
$\tfrac{\diff}{\diff t}\sigma_t^2 = 2\alpha_t^2$), whence
\begin{equation}
\label{pf:eq:g-window}
  \int_{\bar T_0}^{T}2\,
  \sup_{y,\,x}\norm{\guide_t(y,x)}^2\,\diff t
  \;\le\; 4\,d_y\,\bigl(\sigma_{\bar T_0}^{-2} - \sigma_T^{-2}\bigr)
  \;\le\; 4\,d_y\,\sigma_{\bar T_0}^{-2} .
\end{equation}
\end{enumerate}
All bounds are deterministic, pointwise, and uniform in $x$.
\end{lemma}

\begin{proof}
Subtract the two score identities in Lemma~\ref{pf:lem:scorederiv}\textup{(a)}
to obtain \eqref{pf:eq:genv}. The posterior means have norm at most
$\sqrt{d_y}$ by \eqref{pf:eq:sd-mbound}, giving its bound.
Subtracting the two Hessian identities \eqref{pf:eq:hess} cancels
$-\sigma_t^{-2}I_{d_y}$ and gives the covariance difference in
\eqref{pf:eq:g-lip}; each covariance has operator norm at most $d_y$
by \eqref{pf:eq:covbound}.
Finally, $-\frac{\diff}{\diff t}\sigma_t^{-2}
=2\alpha_t^2\sigma_t^{-4}$. Integrating this equality and the squared
envelope $G(t)^2=4d_y\alpha_t^2\sigma_t^{-4}$ proves \textup{(c)}.
\end{proof}

\begin{lemma}
\label{pf:lem:genergy}
Under Assumption~\ref{asm:density}, for every window $0 < \bar T_0 \le 1 \le T$ and
every $x \in [-1,1]^{d_x}$, the energy \eqref{eq:Gamma-def} obeys
\begin{align}
  \Gamma_x^2(\bar T_0, T) &= 2\int_{\bar T_0}^{T} \E_{p_t(\cdot\mid x)}\norm{\guide_t(\cdot, x)}^2\diff t \;\le\; 4\,(1+\rho)\,d_y\int_{\bar T_0}^{T}\sigma_t^{-2}\diff t \notag \\
   &=\; 4\,(1+\rho)\,d_y\, w(\bar T_0,T) \;\le\; 4\,(1+\rho)\,C_w\, d_y\, \bigl(\log(1/\bar T_0) + T\bigr) .
  \label{pf:eq:genergy}
\end{align}
In particular the guidance energy $\Gamma_x^2=\Gamma_x^2(T_0,T)$ and its covariate
average satisfy \eqref{pf:eq:genergy}.
\end{lemma}

\begin{proof}
By the definition \eqref{eq:g-def} of the guidance and
$\norm{a - b}^2 \le 2\norm a^2 + 2\norm b^2$,
\begin{align*}
  \E_{p_t(\cdot\mid x)}\norm{\guide_t(\cdot,x)}^2 \; &\le\; 2\,\E_{p_t(\cdot\mid x)}\norm{\nabla_y\log p_t(\cdot\mid x)}^2 + 2\,\E_{p_t(\cdot\mid x)}\norm{\nabla_y\log p_t}^2 \\
   &\le\; 2\,\sigma_t^{-2}d_y + 2\,\rho\;\E_{p_t}\norm{\nabla_y\log p_t}^2 \;\le\; 2\,(1 + \rho)\,\sigma_t^{-2} d_y ,
\end{align*}
the second step by \eqref{pf:eq:scoremoment} for the first term and by the density-ratio
transfer $p_t(\cdot\mid x) \le \rho\, p_t$ of Lemma~\ref{lem:ratio} for the second --- the
integrand $\norm{\nabla_y\log p_t}^2$ is nonnegative, so the inequality between the densities
passes to the expectations --- again with \eqref{pf:eq:scoremoment}. Multiplying by
$2$ and integrating over $[\bar T_0, T]$,
$\Gamma_x^2(\bar T_0, T) \le 4(1+\rho)d_y\,w(\bar T_0,T)$; the final bound is
Lemma~\ref{pf:lem:sigma}(b), applied at the left endpoint $\bar T_0 \le 1$, with
$C_w = \tfrac32$. The bound is uniform in $x$ and therefore also holds after averaging over $X$. 
\end{proof}

\begin{lemma}
\label{pf:lem:init}
Under Assumption~\ref{asm:density}, for every
$T \ge \tfrac12\log 2$ and every $x \in [-1,1]^{d_x}$,
\begin{equation}
\label{pf:eq:init}
  \kl\bigl(p_T(\cdot\mid x)\,\big\|\,\gamma_{d_y}\bigr)
  \;\le\; d_y\,\alpha_T^2
  \;=\; d_y\, e^{-2T} .
\end{equation}
\end{lemma}

\begin{proof}
Conditionally on $Y_0 = y_0$ (and on $X = x$), $Y_T \sim \mathcal N(\alpha_T y_0, \sigma_T^2
I_{d_y})$, so by convexity of the Kullback--Leibler divergence in its first argument,
\begin{equation*}
  \kl\bigl(p_T(\cdot\mid x)\,\big\|\,\gamma_{d_y}\bigr)
  \;\le\; \E_{Y_0 \sim p_0(\cdot\mid x)}\,
    \kl\bigl(\mathcal N(\alpha_T Y_0, \sigma_T^2 I_{d_y})\,\big\|\,\mathcal N(0, I_{d_y})\bigr) .
\end{equation*}
The Gaussian formula gives, for fixed $y_0$ with $\norm{y_0}^2 \le d_y$,
\begin{align*}
  \kl\bigl(\mathcal N(\alpha_T y_0, \sigma_T^2 I)\,\big\|\,\mathcal N(0,I)\bigr) &=\; \tfrac12\Bigl(\alpha_T^2\norm{y_0}^2 - d_y\log\sigma_T^2 + d_y\,\sigma_T^2 - d_y\Bigr) \\
   &=\; \tfrac12\Bigl(\alpha_T^2\norm{y_0}^2 - d_y\log(1 - \alpha_T^2) - d_y\,\alpha_T^2\Bigr) \\
   &\le\; \tfrac12\bigl(d_y\,\alpha_T^2 + 2d_y\,\alpha_T^2 - d_y\,\alpha_T^2\bigr) =\; d_y\,\alpha_T^2 ,
\end{align*}
using $-\log(1-u) \le 2u$ for $u \in [0,\tfrac12]$, valid since
$\alpha_T^2 = e^{-2T} \le \tfrac12$ for $T \ge \tfrac12\log2$. The bound is uniform in
$x$. 
\end{proof}

\begin{proof}[Proof of Lemma~\ref{lem:early-stop}]
We prove the pointwise bound
\begin{equation}
\label{pf:eq:earlystop}
 \mathrm{TV}\bigl(p_{T_0}(\cdot\mid x),p_0(\cdot\mid x)\bigr)\;\le\;C_{\mathrm{es}}\sqrt{T_0}
 \qquad(x\in[-1,1]^{d_x}),
\end{equation}
with $C_{\mathrm{es}}$ depending only on $d_y$, $C_u$, and $R_H$; averaging
\eqref{pf:eq:earlystop} over $X\sim P_X$ then gives \eqref{eq:earlystop-body}.
Fix $x$ and write $p_0:=p_0(\cdot\mid x)$, supported on $K:=[-1,1]^{d_y}$ with
$0<C_l\le p_0\le C_u$ and, by Assumption~\ref{asm:holder} with $\alpha\ge1$,
$\sqrt{d_y}R_H$-Lipschitz on $K$. Let $Y_0\sim p_0$ and $\xi\sim\mathcal N(0,I_{d_y})$ be
independent, so that, with $\alpha_{T_0}=e^{-T_0}$ and $\sigma_{T_0}^2=1-e^{-2T_0}$,
$p_{T_0}(\cdot\mid x)=\mathrm{Law}(\alpha_{T_0}Y_0+\sigma_{T_0}\xi)$ and
$p_0=\mathrm{Law}(Y_0)$. The triangle inequality for total variation gives
\begin{align*}
 \mathrm{TV}(p_{T_0},p_0)
 \;\le\;\underbrace{\mathrm{TV}\bigl(\mathrm{Law}(\alpha_{T_0}Y_0+\sigma_{T_0}\xi),
   \mathrm{Law}(Y_0+\sigma_{T_0}\xi)\bigr)}_{=:A_1}
 +\underbrace{\mathrm{TV}\bigl(\mathrm{Law}(Y_0+\sigma_{T_0}\xi),\mathrm{Law}(Y_0)\bigr)}_{=:A_2}.
\end{align*}

\noindent\textbf{Contraction term $A_1$.} Conditioning on $Y_0$ and using
$\mathrm{TV}\bigl(\mathcal N(\mu_1,\sigma^2 I),\mathcal N(\mu_2,\sigma^2 I)\bigr)\le
\norm{\mu_1-\mu_2}/(2\sigma)$,
\begin{align*}
 A_1
 \;\le\;\E\Bigl[\frac{\norm{(1-\alpha_{T_0})Y_0}}{2\sigma_{T_0}}\Bigr]
 \;=\;\frac{1-\alpha_{T_0}}{2\sigma_{T_0}}\,\E\norm{Y_0}
 \;\le\;\frac{T_0}{2\sqrt{T_0}}\,\sqrt{d_y}
 \;=\;\tfrac12\sqrt{d_y}\,\sqrt{T_0},
\end{align*}
using $1-\alpha_{T_0}=1-e^{-T_0}\le T_0$, $\sigma_{T_0}^2=1-e^{-2T_0}\ge T_0$ for
$T_0\le\tfrac14$, and $\E\norm{Y_0}\le\sqrt{d_y}$ (as $\norm{Y_0}_\infty\le1$).

\noindent\textbf{Smoothing term $A_2$.} With $\phi_\sigma$ the $\mathcal N(0,\sigma^2I_{d_y})$
density, $A_2=\tfrac12\norm{p_0*\phi_{\sigma_{T_0}}-p_0}_{L^1}$, and by convexity of the
absolute value together with $\int\phi_{\sigma_{T_0}}=1$ and Tonelli,
\begin{align*}
 \norm{p_0*\phi_{\sigma_{T_0}}-p_0}_{L^1}
 \;\le\;\int\phi_{\sigma_{T_0}}(u)\,\omega(u)\,\diff u,
 \qquad
 \omega(u):=\int_{\R^{d_y}}\bigl|p_0(w-u)-p_0(w)\bigr|\,\diff w.
\end{align*}
Split $\R^{d_y}$ according to whether $w$ and $w-u$ lie in $K$. When both lie in $K$,
$|p_0(w-u)-p_0(w)|\le \sqrt{d_y}R_H\norm u$ and the set has measure at most $|K|=2^{d_y}$. When
exactly one lies in $K$, $|p_0(w-u)-p_0(w)|\le C_u$; the two such sets are
$K\setminus(K+u)$ and $(K+u)\setminus K$, each of measure at most
$2^{d_y-1}\norm u_1\le 2^{d_y-1}\sqrt{d_y}\,\norm u$, since translating the box
$K=[-1,1]^{d_y}$ by $u$ changes its volume by
$2^{d_y}-\prod_{i}(2-|u_i|)_+\le 2^{d_y-1}\sum_i|u_i|$. When neither lies in $K$ the
integrand vanishes. Hence
\begin{align*}
 \omega(u)\;\le\;2^{d_y}\sqrt{d_y}R_H\norm u+2^{d_y}C_u\sqrt{d_y}\,\norm u
 \;=\;C'\norm u,
 \qquad C':=2^{d_y}\sqrt{d_y}\bigl(R_H+C_u\bigr),
\end{align*}
and therefore, using $\int\phi_{\sigma_{T_0}}(u)\norm u\,\diff u=\sigma_{T_0}\E\norm\xi\le
\sigma_{T_0}\sqrt{d_y}$ and $\sigma_{T_0}^2\le 2T_0$,
\begin{align*}
 A_2\;=\;\tfrac12\norm{p_0*\phi_{\sigma_{T_0}}-p_0}_{L^1}
 \;\le\;\tfrac12 C'\sqrt{d_y}\,\sigma_{T_0}
 \;\le\;\tfrac{1}{\sqrt2}\,C'\sqrt{d_y}\,\sqrt{T_0}.
\end{align*}

Combining the two terms establishes \eqref{pf:eq:earlystop} with
$C_{\mathrm{es}}:=\tfrac12\sqrt{d_y}+\tfrac{1}{\sqrt2}\,2^{d_y}d_y\bigl(R_H+C_u\bigr)$,
uniformly in $x$.
\end{proof}

\begin{lemma}
\label{pf:lem:girsanov}
Let $\pi_0$ be a probability measure and let $\mathbf z,\mathbf z'$ solve on
$[0,\mathcal T]$, from the common initial law $\pi_0$, SDEs with progressively
measurable drifts $b,b'$ and the same scalar diffusion $\varsigma(\tau)>0$.
Assume the two SDEs are nonexplosive and unique in law. Write
$\bbP,\bbP'$ for their path laws and $\pi_{\mathcal T},\pi'_{\mathcal T}$ for their
terminal marginals. If
\begin{equation}
\label{pf:eq:novikov}
 \E_{\bbP}\exp\left\{
 \frac12\int_0^{\mathcal T}
 \frac{\|b(\tau,\mathbf z)-b'(\tau,\mathbf z)\|^2}
 {\varsigma^2(\tau)}\diff\tau\right\}<\infty,
\end{equation}
then Girsanov's formula gives
\begin{equation}
\label{pf:eq:girsanov-density}
  \frac{\diff\bbP'}{\diff\bbP} =\exp\Biggl\{-\int_0^{\mathcal T} \frac{[b(\tau,\mathbf z)-b'(\tau,\mathbf z)]^\top} {\varsigma(\tau)}\diff B_\tau -\frac12\int_0^{\mathcal T} \frac{\|b(\tau,\mathbf z)-b'(\tau,\mathbf z)\|^2} {\varsigma^2(\tau)}\diff\tau\Biggr\},
\end{equation}
and the path-law identity
\begin{equation}
\label{pf:eq:girsanov}
 \kl(\bbP\|\bbP')
 =\E_{\bbP}\int_0^{\mathcal T}
 \frac{\|b(\tau,\mathbf z)-b'(\tau,\mathbf z)\|^2}
 {2\varsigma^2(\tau)}\diff\tau,
\end{equation}
and $\kl(\pi_{\mathcal T}\|\pi'_{\mathcal T})$ is no larger by data
processing. For the exact and frozen-score drifts used below, it suffices instead
that there is a finite $C$ such that, for almost every
$\tau\in[0,\mathcal T]$,
\begin{equation}
\label{pf:eq:girsanov-second-moment}
 \E_{\bbP}
 \frac{\|b(\tau,\mathbf z)-b'(\tau,\mathbf z)\|^2}
 {\varsigma^2(\tau)}\le C,
\end{equation}
to obtain the endpoint inequality
\begin{equation}
\label{pf:eq:endpoint-entropy}
 \kl(\pi_{\mathcal T}\|\pi'_{\mathcal T})
 \le\E_{\bbP}\int_0^{\mathcal T}
 \frac{\|b(\tau,\mathbf z)-b'(\tau,\mathbf z)\|^2}
 {2\varsigma^2(\tau)}\diff\tau.
\end{equation}
\end{lemma}
\begin{proof}
The Novikov clause follows from Girsanov's theorem~\cite[Ch.~III]{protter2005stochastic} and data processing. We justify the
second clause for the drifts used here, extending the endpoint argument of
\cite[Prop.~D.1]{oko2023diffusion} to the frozen-score sampler.
Fix the networks and the covariate. The exact drifts are globally Lipschitz with
linear growth on $[T_0,T]$ by Lemma~\ref{pf:lem:scorederiv}\textup{(a),(b)},
and the fitted scores are bounded by Assumption~\ref{asm:class}.
Thus both processes and their stopped drift changes have pathwise unique,
nonexplosive solutions; a frozen-score equation is solved successively on its
grid cells. With $\varsigma=\sqrt2$, put
$u=(b-b')/\sqrt2$, $A_v=\int_0^v\|u_\tau\|^2\diff\tau$ and
$\eta_N=\inf\{v:A_v\ge N\}\wedge\mathcal T$.
The stopped exponential
\begin{equation*}
 Z_N=\exp\left\{-\int_0^{\eta_N}u_\tau^\top\diff B_\tau
                  -\tfrac12 A_{\eta_N}\right\}
\end{equation*}
satisfies Novikov since $A_{\eta_N}\le N$. Under
$\bbP'_N:=Z_N\bbP$, the initial law is unchanged and the drift is $b'$ up to
$\eta_N$, then $b$. Moreover,
$\kl(\bbP\|\bbP'_N)=\tfrac12\E_{\bbP}A_{\eta_N}$,
since the stopped stochastic integral has mean zero.
Couple this mixed process and the process with law $\bbP'$ using the same
initial state and Brownian motion. Pathwise uniqueness makes them coincide
until $\eta_N$, so
$\mathrm{TV}(\bbP'_N,\bbP')\le\bbP'(\eta_N<\mathcal T)\to0$:
linear growth and bounded fitted scores imply $A_{\mathcal T}<\infty$ along
every continuous path on the compact window.
Data processing, lower semicontinuity of relative entropy and monotone
convergence now give \eqref{pf:eq:endpoint-entropy}.
\end{proof}

\begin{lemma}
\label{pf:lem:increment}
Let Assumption~\ref{asm:density} hold, fix $x \in [-1,1]^{d_x}$, and
let $Y$ be the exact conditional reverse \eqref{pf:eq:revsde}, so
$\operatorname{law}(Y_{T-t}) = p_t(\cdot\mid x)$. Then
$\E\norm{Y_{T-t}}^2 = \alpha_t^2\,\E\bigl[\norm{Y_0}^2 \mid X = x\bigr] + \sigma_t^2 d_y
\le d_y$ for all $t$, and for $T_0 \le t \le t_k \le T$ with $t_k - t \le h$,
\begin{equation}
\label{pf:eq:increment}
  \E\bigl\|Y_{T-t} - Y_{T-t_k}\bigr\|^2 \;\le\; 4\, d_y\, h ,
\end{equation}
both uniformly in $x$.
\end{lemma}

\begin{proof}
The second-moment formula follows from \eqref{eq:ou-forward} and
$\E[\|Y_0\|^2\mid X=x]\le d_y$.
By time reversal, the increment has the law of $Y_{t_k}-Y_t$ under the
conditional forward process. Its Gaussian transition is
$Y_{t_k}=e^{-(t_k-t)}Y_t+\xi$, where $\xi$ is centred, independent of
$Y_t$, and has covariance $(1-e^{-2(t_k-t)})I_{d_y}$. Thus
\begin{align*}
 \E\|Y_{t_k}-Y_t\|^2
 &=(1-e^{-(t_k-t)})^2\E\|Y_t\|^2
    +(1-e^{-2(t_k-t)})d_y\\
 &\le2d_y(1-e^{-(t_k-t)})\le4d_yh.
\end{align*}
The bounds are uniform in $x$.
\end{proof}

The next lemma gives Lipschitz continuity of the fitted family in the scale.
Combined with \eqref{eq:cfg-scale-lip}, it ensures that the expected total-variation
error in \eqref{eq:dial-rate} is continuous on the compact interval $\mathcal S$.

\begin{lemma}
\label{pf:lem:qlip}
Fix the trained networks and $x \in [-1,1]^{d_x}$, and let
$\bbQ^{s,x}$ be the sampler path law of \eqref{pf:eq:interp}, with terminal law
$\hat q_{s,n,K}(\cdot\mid x)$. Then, for all $s, s' \in \mathcal S$, the two samplers share
the initial law $\gamma_{d_y}$ and
\begin{equation}
\label{pf:eq:qlip-kl}
  \kl\bigl(\hat q_{s',n,K}(\cdot\mid x)\,\big\|\,\hat q_{s,n,K}(\cdot\mid x)\bigr)
  \;\le\; 4\,(s-s')^2\,K_n^2\,\sigma_{T_0}^{-2}\,(T-T_0);
\end{equation}
whence, by Pinsker, the fitted total-variation bound \eqref{eq:cfg-fitted-lip} of
Lemma~\ref{lem:scale-lip} holds.
Consequently $s \mapsto \E_X\,\mathrm{TV}\bigl(\hat q_{s,n,K}(\cdot\mid X),
\bar q_{s,X}\bigr)$ is Lipschitz on $\mathcal S$ with constant
$\sqrt2\,K_n\sigma_{T_0}^{-1}\sqrt{T-T_0} + \rho^{s_{\max}-1}\sqrt{\log\rho/2}$,
hence continuous on the compact scale interval.
\end{lemma}

\begin{proof}
By linearity in the scale in \eqref{eq:cfg-drift}, the two fitted drifts satisfy
\[
 b_{s'}-b_s
 =-2(s'-s)\sigma_{t_k}^{-1}
    [\ehat(\hat Y_{\tau_k},t_k\mid x)-\ehat(\hat Y_{\tau_k},t_k)],
 \qquad \tau\in[\tau_k,\tau_{k+1}).
\]
The class bound and $\sigma_{t_k}\ge\sigma_{T_0}$ imply
$\|b_{s'}-b_s\|\le4|s-s'|K_n\sigma_{T_0}^{-1}$.
Both processes are uniquely defined and nonexplosive by solving the linear
SDE on successive cells, conditional on each grid state. The common diffusion
is $\sqrt2$, so \eqref{pf:eq:girsanov-second-moment} holds with
$C=8(s-s')^2K_n^2\sigma_{T_0}^{-2}$.
The processes share their initial law; the endpoint bound
\eqref{pf:eq:endpoint-entropy} therefore gives
\begin{equation*}
 \kl(\hat q_{s',n,K}(\cdot\mid x)\|\hat q_{s,n,K}(\cdot\mid x))
 \le\frac14\E_{\bbQ^{s',x}}\int_0^{T-T_0}\|b_{s'}-b_s\|^2\diff\tau
 \le4(s-s')^2K_n^2\sigma_{T_0}^{-2}(T-T_0).
\end{equation*}
This is \eqref{pf:eq:qlip-kl}, and Pinsker gives
\eqref{eq:cfg-fitted-lip}. Finally, the triangle inequality gives
\begin{align*}
 &\bigl|\mathrm{TV}(\hat q_{s,n,K}(\cdot\mid x),\bar q_{s,x})
       -\mathrm{TV}(\hat q_{s',n,K}(\cdot\mid x),\bar q_{s',x})\bigr|\\
 \le{}&\mathrm{TV}(\hat q_{s,n,K}(\cdot\mid x),\hat q_{s',n,K}(\cdot\mid x))
        +\mathrm{TV}(\bar q_{s,x},\bar q_{s',x}).
\end{align*}
Insert \eqref{eq:cfg-fitted-lip} and \eqref{eq:cfg-scale-lip} and average over
$X$ to obtain the stated Lipschitz constant. Continuity and attainment of the
supremum follow on the compact interval $\mathcal S$.
\end{proof}

\begin{proof}[Proof of Lemma~\ref{lem:energy-budgets} and Theorem~\ref{thm:tv}]
\noindent\textbf{Parameter choice.}
Use the tuning in \eqref{eq:tuning}.
Choose $C_K\ge c_T/c_6$ and
\begin{equation*}
 K\ge\left\lceil C_K L_{\max}^2d_y^3
 n^{8\alpha/(D+2\alpha)}\log^2n\right\rceil,
\end{equation*}
increasing $K$ further if needed to meet $h\le h_n$. This lower bound enforces
$h\le h_{\mathrm{rate}}$; since
$h_{\mathrm{rate}}=O(n^{-8\alpha/(D+2\alpha)})$ is of smaller order than
$\sigma_{T_0}^{4}/(24L_{\max} d_y)=\Theta\bigl(n^{-4\alpha/(D+2\alpha)}/(L_{\max} d_y)\bigr)$
(as $\sigma_{T_0}^{2}\asymp T_0=\calM^{-2\alpha}$), for all sufficiently large $n$
it also enforces $h\le\sigma_{T_0}^{4}/(24L_{\max} d_y)$ and $h\le1/4$. Here $h_n$ is
the deterministic threshold for the Riemann sums defined after \eqref{eq:profiles-def}.

Fix the trained networks, fix $x \in [-1,1]^{d_x}$, and let $\bbP^{x}, \bbQ^{s,x}$ be the path
laws of \eqref{pf:eq:revsde} and \eqref{pf:eq:interp} on the window $\tau \in [0, T - T_0]$.
Covariate and training expectations are taken before comparing the deterministic error profiles with their Riemann sums.

\noindent\textbf{Girsanov energy and the drift gap, fixed $x$.}
On $\tau\in[0,T-T_0]$, let
$r,s\in\mathcal S$ and put $v_0:=\sigma_{T_0}^2\in(0,1)$. Write $\bbP^{r,x}$ for the exact
scale-$r$ reverse process started at the true marginal $p_T(\cdot\mid x)$, terminal law
$\bar q_{r,x}$ (so $\bar q_{1,x}=p_{T_0}(\cdot\mid x)$); let $\widetilde\bbQ^{s,x}$ be the
frozen-score sampler with the same initial law $p_T(\cdot\mid x)$, terminal law
$\widetilde q_{s,x}$; and let $\bbQ^{s,x}$ be the sampler as actually run, started at
$\gamma_{d_y}$, terminal law $\hat q_{s,n,K}(\cdot\mid x)$. Along a reference path
$Y\sim\bbP^{r,x}$ define the drift gap
\begin{equation}
\label{pf:eq:cell-gap}
 D_{\tau}^{r\to s}
 :=\hat\score_{\mathrm{CFG},s}\bigl(Y_{\tau_k},t_k\mid x\bigr)
   -\score^{\star}_{\mathrm{CFG},r}\bigl(Y_\tau,t\mid x\bigr),
 \qquad \tau\in[\tau_k,\tau_{k+1}),\quad t=T-\tau ,
\end{equation}
the fitted CFG score frozen at the grid state minus the exact reference score at the
current state.
The posterior-mean score formula and the guidance envelope give, for every
$t\in[T_0,T]$ and $r\ge1$,
\begin{align}
  \bigl\|\score^{\star}_{\mathrm{CFG},r}(y,t\mid x)\bigr\| &=\bigl\|\nabla\log p_t(y\mid x) +(r-1)\guide_t(y,x)\bigr\| \le v_0^{-1}\bigl(\|y\|+\sqrt{d_y}\bigr) +2(r-1)v_0^{-1}\sqrt{d_y} \notag \\
   &=v_0^{-1}\bigl(\|y\|+L_r\sqrt{d_y}\bigr),
  \label{pf:eq:cell-exact-growth} \\
  \bigl\|\hat\score_{\mathrm{CFG},s}(z,t_k\mid x)\bigr\| &\le L_sK_n v_0^{-1/2}=:H_s .
  \label{pf:eq:cell-fitted-bound}
\end{align}
Here the first bound is Lemma~\ref{pf:lem:scorederiv}\textup{(a)} together with
$\sup_{y,x}\|\guide_t(y,x)\|\le2\sqrt{d_y}\,\sigma_t^{-2}\le2\sqrt{d_y}\,v_0^{-1}$
(Lemma~\ref{pf:lem:genv}\textup{(a)}), and the second is the output bound $K_n$ of
Assumption~\ref{asm:class}. The exact reference drift
$b_r(y,t)=y+2\score^{\star}_{\mathrm{CFG},r}(y,t\mid x)$ has linear growth in $y$ by
\eqref{pf:eq:cell-exact-growth}, so, started from the finite-second-moment law
$p_T(\cdot\mid x)$, the reference marginals have a uniformly bounded second moment on the
compact window: $M_r:=\sup_{t\in[T_0,T]}\E_{\bbP^{r,x}}\|Y_{T-t}\|^2<\infty$ (finite at $t=T$
and propagated by a standard Gronwall moment estimate; for $r=1$, $Y_{T-t}\sim p_t(\cdot\mid x)$
and this is Lemma~\ref{pf:lem:increment}). Since $L_r\le L_{\max}$ and the initial
second moment is at most $d_y$, the same Gronwall estimate is uniform over
$r\in\mathcal S$ and $x$. Hence, by $\|a-b\|^2\le2\|a\|^2+2\|b\|^2$ with
\eqref{pf:eq:cell-exact-growth}--\eqref{pf:eq:cell-fitted-bound},
\begin{equation}
\label{pf:eq:cell-second-moment}
 \sup_{\tau\in[0,T-T_0]}\E_{\bbP^{r,x}}\bigl\|D_{\tau}^{r\to s}\bigr\|^2
 \;\le\; 2H_s^2+4v_0^{-2}\bigl(M_r+L_r^2d_y\bigr)
 \;=:\;C_\Delta^{r,s}\;<\;\infty .
\end{equation}
The exact reference drift is globally Lipschitz in $y$ on the window
(Lemma~\ref{pf:lem:scorederiv}\textup{(b)}), and the frozen-score sampler drift is the
current state plus a vector that is fixed, on each cell, by the grid state; both SDEs are
therefore nonexplosive and unique in law. The two drifts differ by $2D_{\tau}^{r\to s}$
and the common diffusion is $\sqrt2$, so the second-moment integrand is
$\|2D_\tau^{r\to s}\|^2/\varsigma^2=2\|D_\tau^{r\to s}\|^2$, and \eqref{pf:eq:cell-second-moment}
gives the second-moment condition \eqref{pf:eq:girsanov-second-moment} with
$C=2C_\Delta^{r,s}<\infty$.
Since $\bbP^{r,x}$ and $\widetilde\bbQ^{s,x}$ share the initial law $p_T(\cdot\mid x)$, the
endpoint clause of Lemma~\ref{pf:lem:girsanov} applies on the whole window at
once and, with the Girsanov
integrand $\|2D_\tau^{r\to s}\|^2/(2\cdot2)=\|D_\tau^{r\to s}\|^2$, bounds the terminal
relative entropy of the comparison sampler:
\begin{equation}
\label{pf:eq:girsanov-energy}
 \kl\bigl(\bar q_{r,x}\,\big\|\,\widetilde q_{s,x}\bigr)
 \;\le\; \E_{\bbP^{r,x}}\!\int_{T_0}^{T}\bigl\|D_{T-t}^{r\to s}\bigr\|^2\,\diff t .
\end{equation}
For the initialisation error, the map from an initial law to the
sampler's terminal law is a Markov kernel, so total variation contracts under it, and by
Lemma~\ref{pf:lem:init} and Pinsker
\begin{equation}
\label{pf:eq:init-tv}
 \mathrm{TV}\bigl(\widetilde q_{s,x},\hat q_{s,n,K}(\cdot\mid x)\bigr)
 \;\le\;\mathrm{TV}\bigl(p_T(\cdot\mid x),\gamma_{d_y}\bigr)
 \;\le\;\sqrt{\tfrac12\,\kl\bigl(p_T(\cdot\mid x)\|\gamma_{d_y}\bigr)}
 \;\le\;\sqrt{\tfrac12\, d_y e^{-2T}} .
\end{equation}

Specialise \eqref{pf:eq:girsanov-energy} to $r=1$, writing $\bbP^{x}:=\bbP^{1,x}$ for the
exact conditional reverse process (so $\bar q_{1,x}=p_{T_0}(\cdot\mid x)$), and abbreviating
the drift gap \eqref{pf:eq:cell-gap} at $r=1$ as
\begin{equation}
\label{pf:eq:Delta-def}
  \Delta_\tau :=
  \hat\score_{\mathrm{CFG},s}\bigl(Y_{\tau_k},t_k\mid x\bigr)
   -\nabla_y\log p_t\bigl(Y_\tau\mid x\bigr),
  \quad \tau\in[\tau_k,\tau_{k+1}),\quad t=T-\tau .
\end{equation}
Then \eqref{pf:eq:girsanov-energy} reads
$\kl(p_{T_0}(\cdot\mid x)\|\widetilde q_{s,x})\le\int_{T_0}^{T}\E_{\bbP^{x}}\|\Delta_{T-t}\|^2\diff t$;
combining it with the initialisation bound \eqref{pf:eq:init-tv} (whose entropy clause uses
Lemma~\ref{pf:lem:init}, applicable since $T=c_T\log n\ge\log2\ge\tfrac12\log2$ for $n\ge2$,
$c_T\ge1$) through the triangle inequality for total variation and Pinsker applied
to each terminal entropy gives the two-part bound
\begin{equation}
\label{pf:eq:masterpath}
  \mathrm{TV}\bigl(\hat q_{s,n,K}(\cdot\mid x),p_{T_0}(\cdot\mid x)\bigr) \le\sqrt{\tfrac12\,\kl\bigl(p_{T_0}(\cdot\mid x)\,\big\|\,\widetilde q_{s,x}\bigr)} +\sqrt{\tfrac12\,\kl\bigl(p_T(\cdot\mid x)\,\big\|\,\gamma_{d_y}\bigr)} ,
\end{equation}
Insert the exact CFG score identity \eqref{eq:cfg-star} at the frozen and at the current
point and split $\Delta_\tau$ into three parts,
\begin{align}
  \Delta_\tau \; &=\; \underbrace{\bigl[\hat\score_{\mathrm{CFG},s} - \score^{\star}_{\mathrm{CFG},s}\bigr] \bigl(Y_{\tau_k}, t_k \bigm| x\bigr)}_{\text{statistical}} + \underbrace{\score^{\star}_{\mathrm{CFG},s}\bigl(Y_{\tau_k}, t_k \bigm| x\bigr) - \score^{\star}_{\mathrm{CFG},s}\bigl(Y_\tau, t \bigm| x\bigr)} _{\text{discretisation}} \notag \\
  &\quad + \underbrace{(s-1)\,\guide_t\bigl(Y_\tau, x\bigr)} _{\text{guidance bias}} ,
  \label{pf:eq:threesplit}
\end{align}
so that $\norm{\Delta}^2 \le 3
\bigl(\norm{\text{stat}}^2 + \norm{\text{disc}}^2 + (s-1)^2\norm{\guide_t(Y_\tau,x)}^2\bigr)$.

\noindent\textbf{Guidance bias, fixed $x$.}
Along the reference path, $\operatorname{law}(Y_\tau) = p_t(\cdot\mid x)$, so
\begin{equation*}
  \int_{T_0}^{T}3\,(s-1)^2\,
   \E_{p_t(\cdot\mid x)}\norm{\guide_t(\cdot,x)}^2\,\diff t
  \;=\; \frac32\,(s-1)^2\,\Gamma_x^2 ,
\end{equation*}
finite and bounded, uniformly in $x$, by Lemma~\ref{pf:lem:genergy}.

\noindent\textbf{Statistical error under the true marginals, averaged over the covariate.}
By the CFG error identity \eqref{eq:cfg-eps-error} in score units, at the frozen point
(whose law, given the covariate, is $p_{t_k}(\cdot\mid x)$),
\begin{align*}
  \norm{\text{stat}}^2 &=\; \sigma_{t_k}^{-2}\bigl\|(1-s)\,\delta(Y_{\tau_k}, t_k) + s\,\delta(Y_{\tau_k}, t_k\mid x)\bigr\|^2 \\
   &\le\; 2(1-s)^2\,\sigma_{t_k}^{-2}\norm{\delta(Y_{\tau_k}, t_k)}^2 + 2s^2\,\sigma_{t_k}^{-2}\norm{\delta(Y_{\tau_k}, t_k\mid x)}^2 ,
\end{align*}
and taking the expectation under $\bbP^{x}$ and then over $X\sim P_X$: the unconditional
residual is independent of $x$ once training is fixed, so Tonelli and the mixture identity
$p_t=\int p_t(\cdot\mid x)\diff P_X(x)$ give exactly
\begin{equation*}
  \E_X\E_{p_{t_k}(\cdot\mid X)} \sigma_{t_k}^{-2}\|\delta(Y,t_k)\|^2 =\int\sigma_{t_k}^{-2}\|\delta(y,t_k)\|^2 \left[\int p_{t_k}(y\mid x)\diff P_X(x)\right]\diff y =\bar\varphi_{\uch}(t_k).
\end{equation*}
The conditional residual produces $\bar\varphi_{\cch}(t_k)$ by definition. Hence
\begin{equation*}
  \E_X\,\E_{\bbP^{X}}\norm{\text{stat}}^2
  \;\le\; 2\,(1-s)^2\,\bar\varphi_{\uch}(t_k)
     + 2s^2\,\bar\varphi_{\cch}(t_k)
\end{equation*}
in the notation of \eqref{eq:profiles-def}. Take the training expectation
and integrate over the cells. The grid points $t_k=T-kh$ are the right
endpoints of the forward-time cells, and $h\le h_n$ gives the Riemann
comparison for the deterministic profiles $\Phi_{\uch},\Phi_{\cch}$ defined
after \eqref{eq:profiles-def}. Therefore
\begin{align}
 \E\E_X\int_{T_0}^T3\E_{\bbP^X}\|\mathrm{stat}\|^2\diff t
 &\le6h\sum_{k=0}^{K-1}
     [(1-s)^2\Phi_{\uch}(t_k)+s^2\Phi_{\cch}(t_k)]\notag\\
 &\le6(1-s)^2\E\mathcal E_{\uch}^2+6s^2\E\mathcal E_{\cch}^2
      +6L_s^2\varepsilon_n^{\mathrm{grid}},
 \label{pf:eq:statKL}
\end{align}
where $(1-s)^2+s^2\le L_s^2$.

\noindent\textbf{Discretisation under the true path, fixed $x$.}
The exact CFG score has, by Lemma~\ref{pf:lem:scorederiv}(b) applied to both marginals
$p_t$ and $p_t(\cdot\mid x)$ (same constants, uniformly in $x$), the spatial Jacobian bound
\begin{align}
  \bigl\|\nabla_y \score^{\star}_{\mathrm{CFG},s}(y, t \mid x) \bigr\|_{\mathrm{op}} \; &\le\; |1-s|\;\norm{\nabla_y^2\log p_t}_{\mathrm{op}} + |s|\,\norm{\nabla_y^2\log p_t(\cdot\mid x)}_{\mathrm{op}} \notag \\
   &\le\; 2\,L_s\, d_y\,\sigma_t^{-4} \;=:\; G_s(t),
  \label{pf:eq:driftjac}
\end{align}
in particular $\sup_{t\in[T_0,T]} G_s(t) \le 2L_s d_y\,\sigma_{T_0}^{-4}$,
\begin{equation}
\label{pf:eq:lip}
  \bigl\|\score^{\star}_{\mathrm{CFG},s}(y,t\mid x) - \score^{\star}_{\mathrm{CFG},s}(y',t\mid x)\bigr\| \;\le\; 2\,L_s\, d_y\,\sigma_{T_0}^{-4}\,\norm{y - y'}, \qquad t \in [T_0, T],
\end{equation}
and Lemma~\ref{pf:lem:scorederiv}(d) gives
\begin{equation*}
 \norm{\partial_t\score^{\star}_{\mathrm{CFG},s}(y,t\mid x)}
 \le14\,L_s d_y\,\sigma_t^{-6}(\sqrt{d_y}+\norm y).
\end{equation*}
Splitting the discretisation error in \eqref{pf:eq:threesplit} into spatial and temporal increments (at the frozen time $t_k$, then in
time at the current point; $\sigma_{t_k} \ge \sigma_t$ since $t_k \ge t$), and using
$(a+b)^2 \le 2a^2 + 2b^2$,
\begin{equation*}
  \norm{\text{disc}}^2
  \;\le\; 2\,G_s(t)^2\,\norm{Y_{\tau} - Y_{\tau_k}}^2
   \;+\; C L_s^2 d_y^2\,\sigma_t^{-12}
     \bigl(\sqrt{d_y} + \norm{Y_\tau}\bigr)^2 h^2 .
\end{equation*}
Take expectations under $\bbP^{x}$: Lemma~\ref{pf:lem:increment} gives
$\E\norm{Y_\tau - Y_{\tau_k}}^2 \le 4 d_y h$ and
$\E(\sqrt{d_y} + \norm{Y_\tau})^2 \le 4d_y$, uniformly in $x$.
Lemma~\ref{pf:lem:sigma}(a), integrated over $(T_0,1)$ and $(1,T)$, gives
\begin{equation}
\label{pf:eq:sigmaints}
  \int_{T_0}^{T}\sigma_t^{-8}\diff t
   \le C\bigl(\sigma_{T_0}^{-6}+T\bigr),
  \qquad
  \int_{T_0}^{T}\sigma_t^{-12}\diff t
   \le C\bigl(\sigma_{T_0}^{-10}+T\bigr)
\end{equation}
for a numerical constant $C>0$. Integrating the preceding discretisation
bound and using $h\le\sigma_{T_0}^4/(L_s d_y)$ from \eqref{eq:stepsize} to absorb
one factor of $h\sigma_{T_0}^{-4}$ in the temporal term yields
\begin{equation}
\label{pf:eq:discKL}
  \int_{T_0}^{T}3\,\E_{\bbP^{x}}\norm{\text{disc}}^2\,\diff t
  \le C_{\mathrm{num}} L_s^2d_y^3\sigma_{T_0}^{-6}(1+T)h,
\end{equation}
for a sufficiently large numerical constant $C_{\mathrm{num}}\ge6$, uniformly in $x$.

\noindent\textbf{Energy budget and total variation.}
Collecting the Girsanov energy \eqref{pf:eq:girsanov-energy} at $r=1$, the initialisation
entropy (Lemma~\ref{pf:lem:init}), the bias bound above, and the discretisation
\eqref{pf:eq:discKL} for each $x$, integrating over $X \sim P_X$, and taking the expectation
over the training randomness $(\mathcal D, \mathcal T, \mathcal Z)$ --- the initialisation,
bias and discretisation bounds are deterministic, so only the statistical block is affected
--- and inserting \eqref{pf:eq:statKL}, which already carries both averages, bounds the
Girsanov energy $\int_{T_0}^{T}\E_{\bbP^{x}}\|\Delta_{T-t}\|^2\diff t$ of
\eqref{pf:eq:masterpath} by the right-hand side of
\eqref{eq:master-budget} with $C_\diamond=C_{\mathrm{num}}$; the initialisation entropy is bounded by $d_ye^{-2T}$
(Lemma~\ref{pf:lem:init}). The two-part pointwise bound \eqref{pf:eq:masterpath} and
two applications of Jensen's inequality
($\E_X\sqrt{\,\cdot\,} \le \sqrt{\E_X(\cdot)}$, then
$\E\sqrt{\,\cdot\,} \le \sqrt{\E(\cdot)}$ over the sample), applied to the sampling
entropy, then give \eqref{eq:mainTV}.

\noindent\textbf{Substitution of the tuning parameters.}
Under \eqref{eq:tuning}, the initialisation term satisfies
$d_y e^{-2T}\le d_y n^{-2\alpha/(D+2\alpha)}$ since $c_T\ge1$.
The statistical terms, including the deterministic grid defect, are
$\le C\,D\,n^{-2\alpha/(D+2\alpha)}(\log n)^{19}$ by
Lemma~\ref{thm:h-rate} ($L_s^2 \le (2s_{\max})^2$ absorbed into $C$); the
discretisation term is bounded by $C n^{-2\alpha/(D+2\alpha)}$, since
\[
  \sigma_{T_0}^{-6}\le C n^{6\alpha/(D+2\alpha)},
  \qquad 1+T\le C\log n,
  \qquad
  L_s^2d_y^3h\le c_6 n^{-8\alpha/(D+2\alpha)}/\log n,
\]
by Lemma~\ref{pf:lem:sigma}(b) and \eqref{eq:tuning}; and on the window
$|s-1| \le \gamma_n = n^{-\alpha/(D+2\alpha)}(1+\log\rho)^{-1/2}$ the bias
obeys, by the information identity in \eqref{eq:Gamma-def},
\begin{equation*}
  (s-1)^2\,\E_X\Gamma_X^2
  \;\le\; \frac{n^{-\frac{2\alpha}{D+2\alpha}}}{1+\log\rho}
   \cdot2\log\rho
  \;\le\;2n^{-\frac{2\alpha}{D+2\alpha}} .
\end{equation*}
Hence $\E\,\E_X\,\int_{T_0}^{T}\E_{\bbP^{X}}\|\Delta_{T-t}\|^2\diff t
\le C\,D\,n^{-2\alpha/(D+2\alpha)}(\log n)^{19}$, and both terms of the two-part bound
\eqref{eq:mainTV} --- the sampling term and the initialisation term
$\sqrt{\tfrac12 d_ye^{-2T}}\le\sqrt{\tfrac12 d_yn^{-2\alpha/(D+2\alpha)}}$ --- are of the
displayed order. Thus, uniformly over
$s\in\mathcal S\cap[1,1+\gamma_n]$,
\begin{equation}
\label{pf:eq:rate-pT0}
 \E\E_X\mathrm{TV}\bigl(\hat q_{s,n,K}(\cdot\mid X),p_{T_0}(\cdot\mid X)\bigr)
 \;\le\; C\,D^{1/2}n^{-\frac{\alpha}{D+2\alpha}}(\log n)^{10}.
\end{equation}
This is the bound against the early-stopped law; the same computation, keeping for a fixed
$s$ the bias term $(s-1)^2\E_X\Gamma_X^2$ explicit inside the sampling entropy and using
$\sqrt{a+b}\le\sqrt a+\sqrt b$ under the factor $\sqrt{\tfrac12}$, adds to
\eqref{pf:eq:rate-pT0} the summand $\sqrt{C_\diamond/2}\,(s-1)(\E_X\Gamma_X^2)^{1/2}$.

\noindent\textbf{Passage to the data law.} Under the tuning \eqref{eq:tuning},
$T_0=\calM^{-2\alpha}\le n^{-2\alpha/(D+2\alpha)}\le\tfrac14$ for $n$ beyond the fixed
threshold, so Lemma~\ref{lem:early-stop} --- which uses Assumption~\ref{asm:holder} with
$\alpha\ge1$ --- gives the early-stopping bound
\begin{equation}
\label{pf:eq:earlystop-tuned}
 \E_X\mathrm{TV}\bigl(p_{T_0}(\cdot\mid X),p_0(\cdot\mid X)\bigr)
 \;\le\;C_{\mathrm{es}}\sqrt{T_0}\;=\;C_{\mathrm{es}}\,\calM^{-\alpha}
 \;\le\;C_{\mathrm{es}}\,n^{-\frac{\alpha}{D+2\alpha}},
\end{equation}
The triangle
inequality for total variation gives, for every $s\in\mathcal S$,
\begin{align}
  \E\E_X\mathrm{TV}\bigl(\hat q_{s,n,K}(\cdot\mid X),p_0(\cdot\mid X)\bigr) &\le\E\E_X\mathrm{TV}\bigl(\hat q_{s,n,K}(\cdot\mid X),p_{T_0}(\cdot\mid X)\bigr) \notag \\
  &\quad +\E_X\mathrm{TV}\bigl(p_{T_0}(\cdot\mid X),p_0(\cdot\mid X)\bigr).
  \label{pf:eq:tri-p0}
\end{align}
Inserting \eqref{pf:eq:rate-pT0} and \eqref{pf:eq:earlystop-tuned} into
\eqref{pf:eq:tri-p0} and absorbing $C_{\mathrm{es}}$ into $C$ yields \eqref{eq:rateTV},
uniformly over
$s\in\mathcal S\cap[1,1+\gamma_n]$; inserting instead the fixed-$s$ bound
(the right-hand side of \eqref{pf:eq:rate-pT0} plus
$\sqrt{C_\diamond/2}\,(s-1)(\E_X\Gamma_X^2)^{1/2}$) together with
\eqref{pf:eq:earlystop-tuned} yields \eqref{eq:biasTV}, with bias constant $\sqrt{C_\diamond/2}$. The
deterministic threshold $n_0$ of the statement absorbs exactly:
$n\ge n_{\mathrm{stat}}$ (Lemma~\ref{thm:h-rate}), $\log n\ge1$,
$T=c_T\log n\ge\tfrac12\log2$ (Lemma~\ref{pf:lem:init}), $\calM\ge e$
(Assumption~\ref{asm:class}), and the step caps $h\le\tfrac14$ and
$h\le\sigma_{T_0}^4/(24L_{\max}d_y)$, both enforced for large $n$ by the stated lower bound on
$K$ --- since $h_{\mathrm{rate}}=O(n^{-8\alpha/(D+2\alpha)})$ is of smaller order than
$\sigma_{T_0}^4/(24L_{\max}d_y)=\Theta(n^{-4\alpha/(D+2\alpha)}/(L_{\max}d_y))$ \eqref{eq:tuning}.

\end{proof}

\section{Proofs for \S\ref{sec:tradeoff}}
\label{app:tradeoff}

We first establish a total-variation transfer for bounded statistics, then prove the path-likelihood identities, the feature-spread response, and the learned-sampler bounds.

\paragraph{Measurability.}
Covariate-indexed path quantities --- $a(x)$, $e_x(s)$,
$\Dv_{\Phi,x}(s)$, $\E_X\Dv_\Phi(\bar q_{s,X})$, $\E_X\mathrm{TV}(\cdot,\cdot)$ --- are
integrated over $x$ throughout. For fixed $s$, the drift of \eqref{eq:guided-sde-body} is jointly Borel in
$(x,y,t)$ and, for each $x$, globally Lipschitz in $y$ on the window with a constant
uniform in $x$ (Lemma~\ref{pf:lem:scorederiv}\textup{(b)},
Lemma~\ref{pf:lem:genv}\textup{(b)}); the solution therefore exists strongly, is the
almost-sure limit of Picard iterates whose laws are jointly measurable in $x$, and
$x\mapsto\bbP^{s,x}(A)$ is Borel for every path event $A$, i.e.\
$(\bbP^{s,x})_{x}$ is a Borel kernel. The product family
$(\bbP^{s,x}\otimes\bbP^{s,x})_x$ used for the two-copy expectations is then also a
Borel kernel: $x\mapsto(\bbP^{s,x}\otimes\bbP^{s,x})(A^{(1)}\times A^{(2)})
=\bbP^{s,x}(A^{(1)})\,\bbP^{s,x}(A^{(2)})$ is Borel on measurable rectangles, and
the collection of product events for which measurability in $x$ holds is a
$\lambda$-system containing this generating $\pi$-system, hence all of the product
$\sigma$-algebra. Thus the covariate averages below are measurable. Throughout, $\mathrm{TV}(P,Q):=\sup_A|P(A)-Q(A)|$ is the
total-variation distance (half the $L^1$ norm of the densities when they exist).

\subsection{A transfer lemma for bounded statistics}
\label{app:tradeoff:objtv}

The following lemma bounds differences of bounded statistics and feature spreads by total variation. 
\begin{lemma}
\label{pf:lem:objtv}
Let $P,Q$ be probability measures on a common measurable space
$(\Omega,\mathcal A)$.
\begin{enumerate}[label=\textup{(\roman*)}, leftmargin=1.9em, itemsep=0.2em,
topsep=0.2em]
\item For every measurable $f:\Omega\to[0,B]$,
\begin{equation}
\label{pf:eq:objtv}
 \Bigl|\int f\,\diff P-\int f\,\diff Q\Bigr|
 \;\le\;B\,\mathrm{TV}(P,Q).
\end{equation}
\item If $P,Q$ are laws on $\R^{d_y}$ and $\Phi$ is a feature map as in
Definition~\ref{def:instruments}\textup{(b)}, then
$\mathrm{TV}(P\otimes P,\,Q\otimes Q)\le2\,\mathrm{TV}(P,Q)$ and
\begin{equation}
\label{pf:eq:div-tv}
 \bigl|\Dv_\Phi(P)-\Dv_\Phi(Q)\bigr|
 \;\le\;4\,B_\Phi^2\,\mathrm{TV}(P,Q).
\end{equation}
\end{enumerate}
\end{lemma}

\begin{proof}
The Hahn--Jordan decomposition of $\eta=P-Q$ has
$\eta^+(\Omega)=\eta^-(\Omega)=\mathrm{TV}(P,Q)$. Since $0\le f\le B$,
both $\int f\,\diff\eta^+$ and $\int f\,\diff\eta^-$ lie in
$[0,B\,\mathrm{TV}(P,Q)]$, proving \eqref{pf:eq:objtv}.
For a Borel set $A$ with sections $A_{y'}$, Fubini gives
\begin{equation*}
 |(P\otimes P)(A)-(Q\otimes P)(A)|
 =\Bigl|\int[P(A_{y'})-Q(A_{y'})]\,P(\diff y')\Bigr|
 \le\mathrm{TV}(P,Q).
\end{equation*}
Applying the same argument to the second coordinate and using the triangle
inequality gives $\mathrm{TV}(P\otimes P,Q\otimes Q)\le2\mathrm{TV}(P,Q)$.
Part~\textup{(i)} applied to
$H(y,y')=\tfrac12\|\Phi(y)-\Phi(y')\|^2\in[0,2B_\Phi^2]$ on the product
space then proves \eqref{pf:eq:div-tv}.
\end{proof}

\subsection{Proof of Propositions~\ref{prop:pathlik} and~\ref{prop:guidance-cost} and Lemma~\ref{lem:scale-lip}}
\label{app:tradeoff:family}

\begin{proof}[Proof of Propositions~\ref{prop:pathlik} and~\ref{prop:guidance-cost} and Lemma~\ref{lem:scale-lip}]
Fix $x\in[-1,1]^{d_x}$ and write $\xi:=Y_{\tau=0}$ for the
reverse-time initial state; we use the density ratio $r_t(\cdot,x)$ and
guidance field $\guide_t(\cdot,x)$ of \eqref{eq:family-defs}. For every $t>0$,
Lemma~\ref{pf:lem:scorederiv} makes $p_t(\cdot\mid x)$ and $p_t$ strictly positive and
smooth, while Lemma~\ref{lem:ratio} gives $\rho^{-1}\le r_t(\cdot,x)\le\rho$.

\paragraph{The density-ratio drift at every scale.}
Subtracting \eqref{pf:eq:sd-dtlogp} for the conditional and marginal densities gives
\begin{equation*}
 \partial_t\log r_t
 =\Delta\log r_t+
 \bigl(y+\nabla\log p_t(\cdot\mid x)+\nabla\log p_t\bigr)^\top\guide_t.
\end{equation*}
Let $\mathcal A_{s',\tau}$ be the generator of \eqref{eq:guided-sde-body} at
scale $s'$. Since $\nabla\log r_t=\guide_t$ and $t=T-\tau$, this identity implies
\begin{equation*}
 (\partial_\tau+\mathcal A_{s',\tau})\log r_{T-\tau}
 =(2s'-1)\|\guide_{T-\tau}\|^2.
\end{equation*}
The positivity and $C^{1,2}$ regularity from Lemma~\ref{pf:lem:scorederiv}
allow It\^o's formula to be applied to $\log r_{T-\tau}(Y_\tau,x)$, yielding
\eqref{eq:log-r-ito}. Its stochastic integral is square integrable on the window
by the uniform guidance bound in Lemma~\ref{pf:lem:genv}\textup{(a)}.

\paragraph{Exact pairwise likelihood ratio and one-sided domination.}
For $v\le T-T_0$, use $Q_v,R_v$ from Proposition~\ref{prop:pathlik} and put
\begin{equation*}
 M_v^{s'}:=\sqrt2\int_0^v
 \guide_{T-\tau}(Y_\tau,x)^\top\diff B_\tau^{s'}.
\end{equation*}
The guidance envelope in Lemma~\ref{pf:lem:genv}\textup{(c)} gives, pathwise,
\begin{equation}
\label{pf:eq:cfg-Q-cap}
 0\le Q_v\le Q_{T-T_0}
 \le2d_y\bigl(\sigma_{T_0}^{-2}-\sigma_T^{-2}\bigr)<\infty.
\end{equation}
The quadratic variation of $M_v^{s'}$ is therefore bounded almost surely,
\begin{equation*}
 \langle M^{s'}\rangle_v
 =2\int_0^v\|\guide_{T-\tau}(Y_\tau,x)\|^2\diff\tau
 =2\,Q_v\le4d_y\sigma_{T_0}^{-2},
\end{equation*}
so $M_v^{s'}$ is a square-integrable true martingale with
$\E_{\bbP^{s',x}}M_v^{s'}=0$, and integrating \eqref{eq:log-r-ito} from $0$ to $v$
gives the boundary identity
\begin{equation}
\label{pf:eq:cfg-boundary}
 \log R_v=(2s'-1)Q_v+M_v^{s'}.
\end{equation}

Fix $s,s'\in\mathbb R$. The two exact drifts of \eqref{eq:guided-sde-body} differ by
$b_s-b_{s'}=2(s-s')\,\guide_{T-\tau}(\cdot,x)$, and the diffusion coefficient is $\sqrt2$, so
the Brownian shift under $\bbP^{s',x}$ is
$\theta_\tau=(b_s-b_{s'})/\sqrt2=\sqrt2(s-s')\,\guide_{T-\tau}(Y_\tau,x)$. By
\eqref{pf:eq:cfg-Q-cap},
\begin{equation*}
 \frac12\int_0^v\|\theta_\tau\|^2\diff\tau
 =(s-s')^2Q_v
 \le2(s-s')^2d_y\sigma_{T_0}^{-2}
\end{equation*}
deterministically; hence the Novikov condition \eqref{pf:eq:novikov} holds.
Both SDEs are nonexplosive and unique in law: by
Lemma~\ref{pf:lem:scorederiv}\textup{(b)} and Lemma~\ref{pf:lem:genv}\textup{(b)}, on
this window
$\|\nabla_y\score^{\star}_{\mathrm{CFG},q}\|_{\mathrm{op}}
\le2L_qd_y\sigma_{T_0}^{-4}$ for each fixed $q\in\mathbb R$, so every exact-scale
drift is globally Lipschitz in $y$, uniformly on the window. Girsanov's formula in Lemma~\ref{pf:lem:girsanov} and
\eqref{pf:eq:cfg-boundary} give
\begin{equation*}
\log\left.\frac{\diff\bbP^{s,x}}{\diff\bbP^{s',x}}\right|_{\mathcal F_v}
 =(s-s')M_v^{s'}-(s-s')^2Q_v
 =(s-s')\log R_v-(s-s')(s+s'-1)Q_v.
\end{equation*}
This is \eqref{eq:cfg-rn}. If $s\ge s'\ge\tfrac12$, both factors
$s-s'$ and $s+s'-1$ are nonnegative; since $Q_v\ge0$ and
$R_v\le\rho^2$, \eqref{eq:cfg-one-sided} follows. In particular, for $s\ge1$
and every nonnegative $\mathcal F_v$-measurable $F$,
\begin{equation*}
\E_{\bbP^{s,x}}F =\E_{\bbP^{1,x}}\left[ \left.\frac{\diff\bbP^{s,x}}{\diff\bbP^{1,x}} \right|_{\mathcal F_v}F\right] \le\rho^{2(s-1)}\E_{\bbP^{1,x}}F,
\end{equation*}
which is \eqref{eq:cfg-transfer}. Taking $v=T-T_0$ gives the same inequality
directly for every nonnegative
full-path measurable functional.

\paragraph{Pairwise KL and the information identity.}
Take expectations under $\bbP^{s',x}$ in \eqref{pf:eq:cfg-boundary} at $v=T-T_0$:
Tonelli (nonnegative integrand) identifies
$\E_{\bbP^{s',x}}Q_{T-T_0}=e_x(s')$ with \eqref{eq:family-defs}, and
$\E_{\bbP^{s',x}}M^{s'}_{T-T_0}=0$ since $M^{s'}$ is a mean-zero martingale, so
\begin{equation}
\label{pf:eq:cfg-logR-mean}
 \E_{\bbP^{s',x}}\log R_{T-T_0}=(2s'-1)\,e_x(s').
\end{equation}
The density in \eqref{eq:cfg-rn} is strictly positive. Taking its negative
logarithm under $\bbP^{s',x}$ and using \eqref{pf:eq:cfg-logR-mean} gives
\begin{equation*}
 \kl(\bbP^{s',x}\|\bbP^{s,x})
 =-(s-s')(2s'-1)e_x(s')+(s-s')(s+s'-1)e_x(s')
 =(s-s')^2e_x(s').
\end{equation*}
Under $\bbP^{1,x}$, $Y_\tau$ has density $p_{T-\tau}(\cdot\mid x)$;
the substitution $t=T-\tau$ in \eqref{eq:family-defs} therefore gives
$e_x(1)=a(x)$. This proves the two special cases of \eqref{eq:cfg-fidelity}.
Applying \eqref{eq:cfg-transfer} to $Q_{T-T_0}$ also gives
$e_x(s)\le\rho^{2(s-1)}a(x)$ for $s\ge1$.

It remains to identify $a(x)$ with dissipated information. Recall
$I_x(t)=\E_{p_t(\cdot\mid x)}\log r_t(\cdot,x)$ from \eqref{eq:Gamma-def}.
Lemma~\ref{lem:ratio} gives $|\log r_t(\cdot,x)|\le\log\rho$ on $[T_0,T]$,
so these expectations are finite. Under $\bbP^{1,x}$, the initial and terminal
states have densities $p_T(\cdot\mid x)$ and $p_{T_0}(\cdot\mid x)$, respectively,
by time reversal in Section~\ref{sec:method:sampling}. Applying
\eqref{pf:eq:cfg-logR-mean} with $s'=1$, using $e_x(1)=a(x)$ proved above and
the definition of $R_v$ in Proposition~\ref{prop:pathlik}, gives
\begin{equation*}
 a(x)=\E_{\bbP^{1,x}}\log R_{T-T_0}=I_x(T_0)-I_x(T).
\end{equation*}
Finally, $I_x(T)\ge0$ and $I_x(T_0)\le\log\rho$, so
$0\le a(x)\le I_x(T_0)\le\log\rho$.
This proves \eqref{eq:cfg-fidelity}--\eqref{eq:cfg-information}.

\paragraph{Terminal and feature-spread bounds.}
Fix $s\in\mathcal S$.
Evaluation at the terminal time is a measurable map on path space, and
$\bar q_{1,x}=p_{T_0}(\cdot\mid x)$. Data processing, Pinsker's inequality, and the
exact identity \eqref{eq:cfg-fidelity} therefore give, since $s\ge1$,
\begin{align*}
\mathrm{TV}\bigl(\bar q_{s,x},p_{T_0}(\cdot\mid x)\bigr)
 &\le\mathrm{TV}\bigl(\bbP^{1,x},\bbP^{s,x}\bigr)
 \le\sqrt{\tfrac12\,\kl(\bbP^{1,x}\|\bbP^{s,x})}\\
 &=\sqrt{\tfrac12\,(s-1)^2a(x)}
 =(s-1)\sqrt{a(x)/2}\,,
\end{align*}
the first display of \eqref{eq:cfg-feature-price}. Inserting this into the
feature-spread transfer \eqref{pf:eq:div-tv} of
Lemma~\ref{pf:lem:objtv}\textup{(ii)} with $(P,Q)=\bigl(\bar q_{s,x},\,p_{T_0}(\cdot\mid x)\bigr)$,
\begin{align*}
\bigl|\Dv_{\Phi,x}(s)-\Dv_{\Phi,x}(1)\bigr|
 &\le4B_\Phi^2\,\mathrm{TV}\bigl(\bar q_{s,x},p_{T_0}(\cdot\mid x)\bigr)\\
 &\le4B_\Phi^2\,(s-1)\sqrt{a(x)/2}
 =2\sqrt2\,B_\Phi^2\,(s-1)\sqrt{a(x)}\,,
\end{align*}
This is the second display of
\eqref{eq:cfg-feature-price}.

For $s,s'\in\mathcal S$, interchange the roles of $s$ and $s'$ in the first line of
\eqref{eq:cfg-fidelity} --- proved above for every real pair --- and combine it with the energy bound $e_x(s)\le\rho^{2(s-1)}a(x)$ of the same display and the
information bound $a(x)\le\log\rho$ of \eqref{eq:cfg-information}:
\begin{align*}
\kl(\bbP^{s,x}\|\bbP^{s',x})
 &=(s'-s)^2\,e_x(s)
 =(s-s')^2\,e_x(s)\\
 &\le(s-s')^2\,\rho^{2(s-1)}a(x)
 \le(s-s')^2\,\rho^{2(s_{\max}-1)}\log\rho\,,
\end{align*}
using $s\le s_{\max}$ in the last step. Data processing and Pinsker yield
\begin{equation*}
\mathrm{TV}(\bar q_{s,x},\bar q_{s',x}) \;\le\;\sqrt{\tfrac12\,\kl(\bbP^{s,x}\|\bbP^{s',x})} \;\le\;\rho^{s_{\max}-1}\sqrt{\frac{\log\rho}{2}}\;|s-s'|\,,
\end{equation*}
which is \eqref{eq:cfg-scale-lip}. This establishes the exact-score claims of
Propositions~\ref{prop:pathlik} and~\ref{prop:guidance-cost} and the population part of
Lemma~\ref{lem:scale-lip}; the remaining fitted-family bound \eqref{eq:cfg-fitted-lip} of
Lemma~\ref{lem:scale-lip}, which uses the output cap $K_n$ of Assumption~\ref{asm:class}, is proved separately as Lemma~\ref{pf:lem:qlip}. \end{proof}

\subsection{Proof of Theorem~\ref{thm:responses} and Proposition~\ref{prop:learned-response}}
\label{app:tradeoff:responses}

Fix $x$ and abbreviate the full-path energy and
boundary variables of Proposition~\ref{prop:pathlik} by
\begin{equation*}
 Q:=Q_{T-T_0},\qquad R:=R_{T-T_0},\qquad M^s:=M^s_{T-T_0},
\end{equation*}
recalling from its proof that, $\bbP^{s,x}$-a.s., $\log R=(2s-1)Q+M^s$
\eqref{pf:eq:cfg-boundary}, that $\rho^{-2}\le R\le\rho^{2}$ --- so
$|\log R|\le2\log\rho$, by Lemma~\ref{lem:ratio} --- and that
$0\le Q\le Q_{\max}:=2d_y\bigl(\sigma_{T_0}^{-2}-\sigma_T^{-2}\bigr)$ pathwise
\eqref{pf:eq:cfg-Q-cap}. Moreover $M^s$ is a square-integrable martingale with
quadratic variation $\langle M^s\rangle=2Q$ \eqref{pf:eq:cfg-Q-cap}, so
$\E_{\bbP^{s,x}}M^s=0$ and, by It\^o's isometry and $\E_{\bbP^{s,x}}Q=e_x(s)$,
\begin{equation}
\label{pf:eq:Msq}
 \E_{\bbP^{s,x}}\bigl(M^s\bigr)^2
 =\E_{\bbP^{s,x}}\langle M^s\rangle
 =2\,\E_{\bbP^{s,x}}Q
 =2\,e_x(s).
\end{equation}
\paragraph{The feature-spread response.}

Fix $x$ and let
$\bigl(\Omega^{(2)},\mathcal F^{(2)}\bigr)$ be the product of two copies of the
path space on $[0,T-T_0]$, write
$\bbP^{s,x}\otimes\bbP^{s,x}$ for the product law (independent initial states
$\xi^{(1)},\xi^{(2)}\sim p_T(\cdot\mid x)$ and independent driving noises), and index the path functionals of Proposition~\ref{prop:pathlik} by the copy: $Q^{(i)},R^{(i)},\Lambda_s^{(i)}$, where
$\Lambda_s^{(i)}:=\bigl(R^{(i)}\bigr)^{s-1}\exp\{-s(s-1)Q^{(i)}\}$ is the
copy-$i$ density \eqref{eq:cfg-rn} at the pair $(s,1)$, $v=T-T_0$. On the
product space define the copy-$i$ boundary variable
\begin{equation*}
 M^{s,(i)}\;:=\;\log R^{(i)}-(2s-1)\,Q^{(i)} ,
\end{equation*}
a measurable function of copy $i$ alone; by the boundary identity
\eqref{pf:eq:cfg-boundary}, under $\bbP^{s,x}$ it coincides almost surely with
the terminal value of the guidance martingale of that copy, so its law under
the $i$-th marginal of $\bbP^{s,x}\otimes\bbP^{s,x}$ is the law of
$M^s_{T-T_0}$ under $\bbP^{s,x}$; in particular
\begin{equation}
\label{pf:eq:dcurve-moments}
\E_{\bbP^{s,x}\otimes\bbP^{s,x}}M^{s,(i)}=0,\qquad
 \E_{\bbP^{s,x}\otimes\bbP^{s,x}}\bigl(M^{s,(i)}\bigr)^2=2\,e_x(s),\quad \E_{\bbP^{s,x}\otimes\bbP^{s,x}}Q^{(i)}=e_x(s),
\end{equation}
by \eqref{pf:eq:Msq}, the definition of $e_x(s)$, and Tonelli, applied to each copy.

\begin{lemma}
\label{pf:lem:dcurve}
Let Assumption~\ref{asm:density} hold, fix $x$, and let
$\Psi:\Omega^{(2)}\to[0,B_\Psi]$ be measurable and bounded. Then
$u_x^{\Psi}(s):=\E_{\bbP^{s,x}\otimes\bbP^{s,x}}\Psi$ is $C^2$ on
$\mathbb R$, with the exact representations
\begin{align}
\bigl(u_x^{\Psi}\bigr)'(s) &=\E_{\bbP^{s,x}\otimes\bbP^{s,x}} \Bigl[\Psi\,\bigl(M^{s,(1)}+M^{s,(2)}\bigr)\Bigr],\quad \bigl(u_x^{\Psi}\bigr)''(s) =\E_{\bbP^{s,x}\otimes\bbP^{s,x}} \Bigl[\Psi\,W^{s}\Bigr],\notag\\
W^{s}&:=\bigl(M^{s,(1)}+M^{s,(2)}\bigr)^2-2\bigl(Q^{(1)}+Q^{(2)}\bigr),
\label{pf:eq:dcurve-derivs}
\end{align}
the multipliers being centred,
$\E_{\bbP^{s,x}\otimes\bbP^{s,x}}\bigl[M^{s,(1)}+M^{s,(2)}\bigr]
=\E_{\bbP^{s,x}\otimes\bbP^{s,x}}W^{s}=0$, so both derivatives are
covariances. For every $s\in\mathcal S=[1,s_{\max}]$, the bounds
\begin{equation}
\label{pf:eq:dcurve-bounds}
\bigl|\bigl(u_x^{\Psi}\bigr)'(s)\bigr|
 \le B_\Psi\sqrt{e_x(s)}
 \le B_\Psi\,\rho^{s-1}\sqrt{a(x)},\quad \bigl|\bigl(u_x^{\Psi}\bigr)''(s)\bigr|
 \le4B_\Psi\,e_x(s)
 \le4B_\Psi\,\rho^{2(s-1)}a(x)
\end{equation}
hold. If $(x,\omega^{(1)},\omega^{(2)})\mapsto\Psi_x(\omega^{(1)},\omega^{(2)})$ is jointly measurable with a common bound
$B_\Psi$, then $s\mapsto\E_Xu_X^{\Psi}(s)$ is $C^2$ on $\mathbb R$ with
derivatives $\E_X(u_X^{\Psi})'$ and $\E_X(u_X^{\Psi})''$.
\end{lemma}

\begin{proof}
Proposition~\ref{prop:pathlik} and Fubini give the product density
\begin{equation}
\label{pf:eq:dcurve-product}
 \frac{\diff(\bbP^{s,x}\otimes\bbP^{s,x})}
 {\diff(\bbP^{1,x}\otimes\bbP^{1,x})}
 =\Pi_s:=\Lambda_s^{(1)}\Lambda_s^{(2)}.
\end{equation}
Hence $u_x^\Psi(s)=\E_{\bbP^{1,x}\otimes\bbP^{1,x}}[\Pi_s\Psi]$.
Differentiating the explicit density in \eqref{eq:cfg-rn} yields
\begin{equation}
\label{pf:eq:dcurve-tilt}
 \partial_s\Pi_s=\Pi_s(M^{s,(1)}+M^{s,(2)}),\qquad
 \partial_s^2\Pi_s=\Pi_sW^s.
\end{equation}
On every compact scale interval, these two derivatives and $\Pi_s$ are
continuous in $s$ and uniformly bounded over paths and $x$: their explicit
formulas involve only $\log R^{(i)}$ and $Q^{(i)}$, whose deterministic bounds
were established in \eqref{pf:eq:cfg-Q-cap} and Lemma~\ref{lem:ratio}.
Since $\Psi$ is bounded, dominated convergence applied to
\eqref{pf:eq:dcurve-product}--\eqref{pf:eq:dcurve-tilt} gives
\eqref{pf:eq:dcurve-derivs}. The same bounds,
together with the Borel kernels established above, permit both derivatives
to pass through $\E_X$ and give the claimed $C^2$ regularity of the average.

By independence and \eqref{pf:eq:dcurve-moments},
$\E(M^{s,(1)}+M^{s,(2)})=0$,
$\E(M^{s,(1)}+M^{s,(2)})^2=4e_x(s)$, and $\E W^s=0$.
Thus both derivatives are covariances. Subtracting $B_\Psi/2$ from $\Psi$
and applying Cauchy--Schwarz and the triangle inequality gives
\begin{align*}
 |(u_x^\Psi)'(s)|
 &\le\frac{B_\Psi}{2}\bigl[\E(M^{s,(1)}+M^{s,(2)})^2\bigr]^{1/2}
 =B_\Psi\sqrt{e_x(s)},\\
 |(u_x^\Psi)''(s)|
 &\le\frac{B_\Psi}{2}\E|W^s|
 \le\frac{B_\Psi}{2}\bigl[\E(M^{s,(1)}+M^{s,(2)})^2
                         +2\E(Q^{(1)}+Q^{(2)})\bigr]
 =4B_\Psi e_x(s).
\end{align*}
The remaining inequalities in \eqref{pf:eq:dcurve-bounds} follow from
$e_x(s)\le\rho^{2(s-1)}a(x)$ in \eqref{eq:cfg-fidelity}.
\end{proof}

\begin{proof}[Proof of Theorem~\ref{thm:responses} and Proposition~\ref{prop:learned-response}]
Apply Lemma~\ref{pf:lem:dcurve} to $\Psi=H$.
The feature bound gives $0\le H\le2B_\Phi^2$; the two terminal states are
independent with law $\bar q_{s,x}$, so
$u_x^H(s)=\Dv_{\Phi,x}(s)$ by \eqref{eq:feature-spread}.
The lemma therefore gives $\Dv_{\Phi,x}\in C^2(\mathbb R)$ and the covariance
identities \eqref{eq:div-response}. The fundamental theorem of calculus gives
\eqref{eq:div-integral}, while substituting
$M^{s,(i)}=\log R^{(i)}-(2s-1)Q^{(i)}$ into the first covariance gives
\eqref{eq:div-decomp}. All terms are integrable by the bounds on $H$, $\log R$
and $Q$.

The bound on $H$ is uniform in $x$, so the last clause of
Lemma~\ref{pf:lem:dcurve} gives
$\bar d_n'=\E_X\Dv_{\Phi,X}'$ and $\bar d_n''=\E_X\Dv_{\Phi,X}''$.
Evaluating the first derivative at $s=1$ proves \eqref{eq:div-slope}.
The pointwise bound \eqref{eq:cfg-feature-price}, averaged over $X$, gives
\begin{equation*}
 |\mathcal D_n(s)|
 \le\E_X|\Dv_{\Phi,X}(s)-\Dv_{\Phi,X}(1)|
 \le2\sqrt2 B_\Phi^2(s-1)\E_X\sqrt{a(X)},
\end{equation*}
which is \eqref{eq:div-cap}. Since $\mathcal D_n(1)=0$, integrating
$\bar d_n'=\E_X\Dv_{\Phi,X}'$ gives \eqref{eq:div-avg-integral}.
The compact-scale bounds in Lemma~\ref{pf:lem:dcurve} justify the integration.
The learned-sampler conclusion \eqref{eq:bridge-divhat} is proved in
Lemma~\ref{pf:lem:budgets} below.
\end{proof}

\begin{lemma}
\label{pf:lem:budgets}
Let Assumption~\ref{asm:density} hold. For every Borel
$G:\mathbb R^{d_y}\to[0,B_G]$, every feature map $\Phi$ of
Definition~\ref{def:instruments}\textup{(b)}, and every $s\in\mathcal S$,
\begin{equation}
\label{eq:bridge-stat}
\Bigl|\E_X\!\int G\,\diff\bar q_{s,X} -\E_X\!\int G\,\diff\bar q_{1,X}\Bigr| \le B_G\,\E_X\sqrt{A_X(s)/2} =B_G\,(s-1)\,\E_X\sqrt{a(X)/2}
\end{equation}
and
\begin{equation}
\label{eq:bridge-div}
\E_X\bigl|\Dv_\Phi(\bar q_{s,X})-\Dv_\Phi(\bar q_{1,X})\bigr| \le2\sqrt2\,B_\Phi^2\,(s-1)\,\E_X\sqrt{a(X)}\,.
\end{equation}
If additionally Assumption~\ref{asm:class} and the tuning of
Theorem~\ref{thm:tv} hold with $n\ge n_0$, then for every fixed
$s\in\mathcal S$,
\begin{equation}
\label{eq:bridge-biasTV}
\E\E_X\mathrm{TV}\bigl(\hat q_{s,n,K}(\cdot\mid X),p_{T_0}(\cdot\mid X)\bigr) \le R_n+(s-1)\,\E_X\sqrt{a(X)/2},
\end{equation}
which replaces the bias constant
$\sqrt{C_\diamond}\,(\E_Xa(X))^{1/2}$ of \eqref{eq:biasTV} by
$\E_X\sqrt{a(X)/2}\le(\E_Xa(X)/2)^{1/2}$. Consequently the learned sampler's
feature spread is controlled relative to the population CFG law at the same
scale: the transfer bound
\eqref{eq:bridge-divhat} of Proposition~\ref{prop:learned-response} holds for every fixed
$s\in\mathcal S$ and every feature map $\Phi$.
\end{lemma}

\begin{proof}
The definitions \eqref{eq:Gamma-def} and \eqref{eq:family-defs} give
$\Gamma_x^2=2a(x)$, while \eqref{eq:cfg-fidelity} gives
$A_x(s)=(s-1)^2a(x)$. These identities prove \eqref{eq:bridge-identity}.
By Lemma~\ref{pf:lem:objtv}\textup{(i)} and the terminal TV bound
\eqref{eq:cfg-feature-price},
$|\int G\,\diff\bar q_{s,x}-\int G\,\diff\bar q_{1,x}|
\le B_G(s-1)\sqrt{a(x)/2}$. Averaging this pointwise bound and applying
the triangle inequality to the covariate integral proves \eqref{eq:bridge-stat}.
Similarly, \eqref{eq:bridge-div} is the second inequality in
\eqref{eq:cfg-feature-price} averaged over $X$.

The triangle inequality through $\bar q_{s,x}$, averaged over the data and
$X$, combines \eqref{eq:dial-rate} and \eqref{eq:cfg-feature-price} to give
\eqref{eq:bridge-biasTV}. Since $\Gamma_x^2=2a(x)$, Jensen's inequality
shows that its bias coefficient improves over \eqref{eq:biasTV} by at least
$\sqrt{2C_\diamond}$.

The conditional-baseline terms in
$\widehat{\mathcal D}_n(s)-\mathcal D_n(s)$ cancel. Jensen's inequality and
Lemma~\ref{pf:lem:objtv}\textup{(ii)} therefore give
\begin{equation*}
 \E|\widehat{\mathcal D}_n(s)-\mathcal D_n(s)|
 \le\E\E_X|\Dv_\Phi(\hat q_{s,n,K}(\cdot\mid X))
                  -\Dv_\Phi(\bar q_{s,X})|
 \le4B_\Phi^2R_n.
\end{equation*}
Applying \eqref{eq:dial-rate-bound} proves \eqref{eq:bridge-divhat}.
Together with \eqref{eq:div-avg-integral}, it also bounds the error in
approximating the accumulated covariance by the learned feature-spread change.
\end{proof}

\subsection{Proof of Theorem~\ref{thm:dial}}
\label{app:tradeoff:dial}

\begin{proof}[Proof of Theorem~\ref{thm:dial}]
Condition on the fitted networks, fix $x$ and $s\in\mathcal S$, and use
$\bbP^{s,x}$ as the exact reference. Its terminal law is
$\bar q_{s,x}$. Apply the Girsanov-energy bound \eqref{pf:eq:girsanov-energy} with $r=s$;
the second-moment verification \eqref{pf:eq:cell-second-moment} of the proof of Theorem~\ref{thm:tv} was uniform over $r,s\in\mathcal S$. Because
the population and fitted drifts use the same scale, the drift gap is
$D^{s\to s}_\tau=\mathrm{stat}_\tau+\mathrm{disc}_\tau$, and the Girsanov
energy of \eqref{pf:eq:masterpath} at reference scale $s$ satisfies
\begin{align}
\int_{T_0}^{T}\E_{\bbP^{s,x}}\|D^{s\to s}_{T-t}\|^2\diff t
 &=\int_{T_0}^{T}\E_{\bbP^{s,x}}
   \|\mathrm{stat}_{T-t}+\mathrm{disc}_{T-t}\|^2\diff t\notag\\
 &\le2\rho^{2(s-1)}\int_{T_0}^{T}\E_{\bbP^{1,x}}
   [\|\mathrm{stat}_{T-t}\|^2+\|\mathrm{disc}_{T-t}\|^2]\diff t.
\label{pf:eq:dial-path}
\end{align}
The inequality is Proposition~\ref{prop:pathlik}, applied to
the nonnegative path functional in brackets.

Taking the training and covariate expectations in \eqref{pf:eq:dial-path},
then applying \eqref{pf:eq:statKL} and \eqref{pf:eq:discKL}, gives coefficients
$4$ and $2C_{\mathrm{num}}/3$ for the statistical and discretisation terms,
respectively: both cited bounds estimate three times the corresponding error
energy. Since $C_\diamond=C_{\mathrm{num}}\ge6$, both coefficients are bounded
by $C_\diamond$. Using $s\le s_{\max}$ and $L_s\le L_{\max}$ therefore gives
\eqref{eq:dial-budget}, uniformly over $s\in\mathcal S$.
The Riemann threshold is the same $h_n$ from \eqref{eq:stepsize}, since the
training-averaged score-error profiles do not depend on $s$.

The triangle inequality, \eqref{pf:eq:girsanov-energy} with $r=s$, and
\eqref{pf:eq:init-tv} give the same two-part terminal bound as in
\eqref{pf:eq:masterpath}. Jensen's inequality in the covariate and training
averages, followed by \eqref{eq:dial-budget}, gives
\begin{equation*}
 \E\E_X\mathrm{TV}(\hat q_{s,n,K}(\cdot\mid X),\bar q_{s,X})
 \le\sqrt{\mathsf B_n/2}+\sqrt{d_ye^{-2T}/2}.
\end{equation*}
The Lipschitz bounds in Lemmas~\ref{pf:lem:qlip} and~\ref{lem:scale-lip}
are uniform in the training realisation, so the left-hand side is continuous
in $s$. Its supremum on the compact interval $\mathcal S$ is attained and
satisfies the same bound.
Under \eqref{eq:tuning}, the score bound \eqref{eq:tuned-rate},
\eqref{pf:eq:discKL}, and $L_{\max}\le2s_{\max}$ give
\begin{equation*}
 \mathsf B_n\le C\rho^{2(s_{\max}-1)}s_{\max}^2D
 n^{-\frac{2\alpha}{D+2\alpha}}(\log n)^{19}.
\end{equation*}
Taking square roots and using the choice of $T$ in \eqref{eq:tuning}
proves \eqref{eq:dial-rate-bound}.
\end{proof}

\end{document}